\documentclass[11pt]{article}

\usepackage{mathrsfs}
\usepackage[T1]{fontenc}
\usepackage{lmodern}
\usepackage[margin=1in]{geometry}
\usepackage{amsmath,amssymb,amsthm,mathtools}
\usepackage{enumitem}
\usepackage{microtype}
\usepackage{xurl}
\usepackage[hidelinks,pdfusetitle,hypertexnames=false]{hyperref}
\hypersetup{pdfauthor={Pedro Poitevin}}

\newtheorem{theorem}{Theorem}[section]
\newtheorem{proposition}[theorem]{Proposition}
\newtheorem{lemma}[theorem]{Lemma}
\newtheorem{corollary}[theorem]{Corollary}
\theoremstyle{definition}
\newtheorem{definition}[theorem]{Definition}
\newtheorem{example}[theorem]{Example}

\theoremstyle{remark}

\numberwithin{equation}{section}
\setlist[enumerate]{topsep=3pt,itemsep=0pt,parsep=0pt,partopsep=0pt}
\newcommand{\M}{\mathfrak M}
\newcommand{\frakA}{\mathfrak A}
\newcommand{\frakH}{\mathfrak H}
\newcommand{\HH}{\widehat{\mathfrak H}}
\newcommand{\Bvalue}[1]{[\![#1]\!]}
\newcommand{\dcl}{\operatorname{dcl}}
\newcommand{\acl}{\operatorname{acl}}
\newcommand{\Aut}{\operatorname{Aut}}
\newcommand{\tp}{\operatorname{tp}}
\newcommand{\supp}{\operatorname{supp}}
\newcommand{\CE}{\mathbb E}
\newcommand{\nd}{\mathrel{\downarrow}^{\mathrm{nd}}}

\newcommand{\oc}{\operatorname{oc}}
\newcommand{\R}{\mathbb R}

\newcommand{\T}{T_K}
\DeclareMathOperator{\essran}{ess\,ran}
\theoremstyle{definition}
\newtheorem*{definition*}{Definition}
\setlist[enumerate]{label=\textup{(\roman*)},leftmargin=*}

\title{Independence and canonical bases in atomless Nakano lattices}
\author{Pedro Poitevin\thanks{Mathematics Department, Salem State University,
Salem, MA 01970, USA. Email: \href{mailto:ppoitevin@salemstate.edu}{\texttt{ppoitevin@salemstate.edu}}.}}

\date{December 2, 2026}

\begin{document}
\maketitle

\begin{abstract}
\noindent
We study atomless Nakano lattices with a named modular. The exponent
\(p\) has essential range \([r,s]\), where \(1\leq r\leq s<\infty\).
Over arbitrary small real sets we describe definable closure in terms
of \(p\) and ratios of parameters. We characterize nondividing of finite
tuples by equality of band projections and of joint conditional
distributions of ratios, and construct the unique nonforking extensions
of their types. Conditional slices of rational linear forms give
countable real canonical bases.
Over a single nonzero positive element \(a\), the least definably closed
real nonforking bases form a Boolean algebra isomorphic to the measure
algebra of the distribution of \(p\) under \(a^p\,d\mu\). When \(r<s\),
a nonalgebraic one-type over \(a\) can have an atomless elementary model
as its least such base. We prove weak elimination of metric imaginaries
and show that full elimination fails.
\end{abstract}

\section{Introduction}
\label{sec:intro}

Nakano lattices generalize \(L^p\)-spaces by allowing the exponent \(p\) to vary.
Over an atomless localizable measure algebra \((\frakA,\mu)\), the lattice
\(L^{p(\cdot)}(\frakA,\mu)\) consists of the \(f\in L^0(\frakA)\) for which
\(\Theta(f)=\int |f|^p\,d\mu<\infty\), with the Luxemburg norm of the modular
\(\Theta\). We assume that \(p\) has essential range \(K=[r,s]\), where \(1\leq r\leq s<\infty\).

We work in a sufficiently saturated and strongly homogeneous model \(\M\) of
the theory of these lattices in the language with a named modular \cite{Poi06,Ben09}.
We follow \cite{BBHU08Author} for types, definable closure and dividing, with
the conventions of Section~\ref{sec:nakano-measure-algebras}.

How large can the least definably closed real nonforking base of a type over
one nonzero positive element \(a\) be? In an \(L^p\)-lattice the only possibilities
are \(\{0\}\) and \(\R a\), since \(\dcl(a)=\R a\) \cite[Fact~3.11]{BBH11Author}.
For \(r<s\), take \(K\times[0,1]\) with normalized Lebesgue measure, \(p(t,z)=t\)
and \(a=1\). In Example~\ref{ex:diffuse-positive-base} we show that the indicator
of \(K\times[0,1/2]\) has nonalgebraic type over \(a\) and that its least such
base is the atomless elementary submodel consisting of all functions of \(t\) alone.

\subsection{Definable closure}
For a small real parameter set \(A\), the norm-closed vector sublattice \(X_A\)
generated by \(A\) lies in \(\dcl(A)\). Already for \(A=\{a\}\) the inclusion
is strict if \(p\) is not essentially constant on the support of \(a\).

\begin{example}[An exponent cut]\label{ex:exponent-cut}
Let \(a\) be positive and suppose that both \(\Bvalue{p>\alpha}\)
and its complement meet the support of \(a\) in nonzero elements. Then
\begin{equation}\label{eq:motivating-cut}
 a\chi_{\Bvalue{p>\alpha}}\in\dcl(a)\setminus X_a,
 \qquad X_a=\R a.
\end{equation}
Indeed, an automorphism fixing \(a\) acts on the support of \(a\) by a
Boolean automorphism preserving \(p\) (Lemma~\ref{lem:support-transport}),
so it fixes \(a\chi_{\Bvalue{p>\alpha}}\), which is not a multiple of \(a\).
\end{example}

For \(a\in(X_A)_+\setminus\{0\}\), put \(e_a=\supp(a)\) and write
\(\mathcal H_A^a\) for the \(\sigma\)-subalgebra on \(e_a\) generated
by \(p\) and the ratios \(b/a\), \(b\in A\). By Theorem~\ref{thm:dcl},
a vector \(f\) in the principal band of \(a\) belongs to \(\dcl(A)\)
if and only if \(f/a\) is \(\mathcal H_A^a\)-measurable. Every vector
definable over \(A\) lies in the band generated by \(A\), and every
finite tuple in this band lies in the principal band of some
\(a\in(X_A)_+\) (Lemma~\ref{lem:principal-band-for-tuple}).

\subsection{Nondividing and conditional distributions}
\label{subsec:intro-nondividing}

\begin{example}[A weighted Bernoulli distribution]\label{ex:weighted-bernoulli}
For a nonzero positive element \(a\), let \(\nu_a\) be the finite
measure \(a^p\,d\mu\) on \(e_a\), of total mass \(\Theta(a)\).
For an element \(E\leq e_a\), the component \(u=a\chi_E\)
has ratio \(u/a=\chi_E\) on \(e_a\). Since \(a/a=1\) on \(e_a\), the algebra
\(\mathcal H_{\{a\}}^a\) is the \(\sigma\)-subalgebra \(\sigma_{e_a}(p)\)
generated by \(p\) on \(e_a\). The conditional
distribution of \(u/a\) given \(p\) under \(\nu_a\) is Bernoulli, with
mass at \(1\) equal to
\[
 q_E=\CE_{\nu_a}(\chi_E\mid\sigma_{e_a}(p)).
\]
At constant exponent, \(q_E=\nu_a(E)/\Theta(a)\) is the proportion
of the modular of \(a\) carried by \(E\). In general \(q_E\) can vary
with \(p\), as in~\eqref{eq:weighted-components}.
\end{example}

Let \(P_A\) be the band projection onto \(X_A^{\perp\perp}\), acting
coordinatewise on tuples. For \(0\ne a\in(X_A)_+\), a tuple \(\bar u\)
in the principal band of \(a\) and \(C\supseteq A\), let
\(\Lambda_C^a(\bar u)\) be the joint conditional distribution of
\(\bar u/a\) over \(\mathcal H_C^a\) under \(\nu_a\), given by
\[
 \Lambda_C^a(\bar u)(L)
 =\CE_{\nu_a}\bigl(L(\bar u/a)\mid\mathcal H_C^a\bigr)
\]
for bounded Borel functions \(L\).

\begin{theorem}[Nondividing in atomless Nakano lattices]\label{thm:intro-main}
Let \(A\subseteq B\) be arbitrary small real parameter sets, let
\(\bar v\) be a finite tuple, and put \(\bar u=P_A\bar v\).
Then \(\tp(\bar v/B)\) does not divide over \(A\) if and only if
\[
 P_B\bar v=P_A\bar v
 \quad\text{and}\quad
 \Lambda_B^a(\bar u)
 =\Lambda_A^a(\bar u),
\]
where, if \(\bar u\ne0\), \(a\in(X_A)_+\setminus\{0\}\) is any element
whose principal band contains \(\bar u\), and the second condition is
omitted if \(\bar u=0\). Every complete real finite-tuple type over \(A\)
has a unique nondividing extension to \(B\).
\end{theorem}

In Theorem~\ref{thm:finite-nondividing} we allow \(a\) to be any
nonzero positive element of \(\dcl(A)\) whose principal band contains
\(\bar u\). The first condition says that \(P_A^\perp\bar v\) is
disjoint from \(X_B\).
The second says that, under \(\nu_a\), the \(\sigma\)-subalgebra generated
by \(\mathcal H_A^a\) and \(\bar u/a\) is conditionally independent of
\(\mathcal H_B^a\) over \(\mathcal H_A^a\)
(Proposition~\ref{prop:distribution-independence}). Nondividing and
nonforking agree in this stable theory (Lemma~\ref{lem:nf-nd}), so the
uniqueness assertion gives stationarity.

With the notation of Theorem~\ref{thm:intro-main}, let \(\tau\)
be a rational linear form and \(0<t<1\) rational. The conditional
slice of \(\tau(\bar v)\) over \(A\) at level \(t\) is \(a\) times
the lower conditional quantile of \(\tau(\bar u)/a\) over
\(\mathcal H_A^a\) at that level, and is zero if \(\bar u=0\).
As \(\tau\) and \(t\) vary, these slices form
a countable real canonical base for \(\tp(\bar v/A)\), and their
definable closure is the least definably closed subset of \(\dcl(A)\)
over which the type does not fork
(Theorem~\ref{thm:real-canonical-bases} and
Corollary~\ref{cor:minimal-real-base}).

For \(A=\{a\}\) with \(a\) nonzero and positive, let \(E\) be the
set of exponents at which the conditional probability that
\((P_A\bar v)/a\ne0\) is positive. Then the least base is
\(\dcl(a\chi_{\Bvalue{p\in E}})\) (Proposition~\ref{prop:positive-base-regions}).
In the product of Example~\ref{ex:diffuse-positive-base}, fix a measurable
\(E\subseteq K\) and take \(f_E=\chi_{E\times[0,1/2]}\). Given \(p\), the
probability that \(f_E\ne0\) is \(\tfrac12\chi_E(p)\). Thus the least base
of \(\tp(f_E/a)\) consists of the functions of \(t\) that vanish off \(E\).
As \(E\) varies, these bases, ordered by inclusion, form a Boolean algebra
isomorphic to the Lebesgue measure algebra of \(K\).

The theory has weak elimination of metric imaginaries but not full elimination, even with
infinite real codes (Theorem~\ref{thm:weak-ei} and
Proposition~\ref{prop:no-full-ei}).

\subsection{Relation to earlier work}
The theory of atomless Nakano lattices admits quantifier elimination in the
language with a named modular \cite[Theorem~3.9.4]{Poi06}. Ben Yaacov
proved that the modular is definable in the Banach-lattice language and
that the theory is stable for bounded exponents, including the endpoint
\(1\) \cite[Theorem~3.1, Corollaries~3.2 and~4.15]{Ben09}.

For atomless \(L^p\)-lattices, Ben Yaacov, Berenstein and Henson described
types and nondividing by conditional distributions and obtained canonical
bases from conditional quantiles \cite[Sections~3--6]{BBH11Author}.
They credit Pomper \cite{Pom00} with the characterization of types
in the band generated by a closed sublattice
\cite[Proposition~3.7]{BBH11Author}. When the exponent varies, it
contributes both to definable closure and to the conditioning algebra. The band generated by the parameters may have no
weak unit (Example~\ref{ex:local}), which is why the conditional
distributions are taken under finite measures on the supports of
individual positive elements.

We use Fremlin's \(L^0(\frakA)\) and integral
\cite[364A--364P, 365A--365D]{Fremlin3_2012}. Section~\ref{sec:conditioning}
constructs the conditional expectations and relative free products we
need on finite measure algebras (compare \cite[365R]{Fremlin3_2012}
and \cite[458N--458O]{Fremlin4_2013}). Ben
Yaacov's criterion for weak elimination of metric imaginaries is
\cite[Fact~1.6]{Ben18}; he discusses the distinction between weak and full
elimination, and treats uniform canonical bases in constant-exponent
\(L^p\)-lattices, in \cite[Introduction and Corollary~3.19]{Ben12}.

\subsection{Outline of the proofs}\label{subsec:outline}
We use the relative free product of a finite measure algebra with itself
over \(\mathcal H_A^a\) twice. In Section~\ref{sec:dcl} the two
embeddings agree on \(A\), hence on every \(f\in\dcl(A)\), so the two
copies of \(f/a\) agree. This happens only if \(f/a\) is
\(\mathcal H_A^a\)-measurable. In Section~\ref{sec:extensions} we take
the projection \(P_A\bar v\) from one copy and the parameters in \(B\)
from the other, and by conditional independence the conditional
distribution of the projection over \(B\) is then the original one over \(A\).

By Theorem~\ref{thm:types-and-conditional-distributions}, this
distribution determines the type of the projection over \(B\). The remaining part
of the tuple is realized disjointly from \(B\). The resulting extensions
give a global \(A\)-invariant type, and stability gives the uniqueness
assertion of Theorem~\ref{thm:intro-main} in Section~\ref{sec:nondividing}.
Corollary~\ref{cor:symmetric-nondividing} gives a symmetric formulation
for arbitrary small sets.

\paragraph{Lean verification.}
The \href{https://github.com/poitevin/conditional-kernels-lean/releases/tag/v0.1.1}{Lean companion v0.1.1}~\cite{PoiKernelsLean2026}
includes a formal proof of Theorem~\ref{thm:intro-main}. Its proof guide
links each numbered result and example to the corresponding Lean declarations.

\section{Nakano lattices over measure algebras}
\label{sec:nakano-measure-algebras}

To condition on ratios \(u/a\), which need not have finite modular even
when \(u\) and \(a\) do, we take their level sets in the measure algebra
itself. For example, on the support of a positive \(a\), the element on
which \(u/a>t\) is the restriction of the support of \((u-ta)^+\) to that
support.

\subsection{Measure algebras and localizability}
\label{subsec:measure-algebras}
A \emph{measure algebra} \((\frakA,\mu)\) is a Dedekind \(\sigma\)-complete
Boolean algebra with a countably additive, strictly positive measure
\(\mu:\frakA\to[0,\infty]\) \cite[321A]{Fremlin3_2012}. It is
\emph{localizable} if \(\frakA\) is Dedekind complete and \(\mu\) is
semifinite \cite[322A]{Fremlin3_2012}. We use completeness to take the
join of the supports of an arbitrary family of parameters, and
semifiniteness to find an element of finite positive measure below each
nonzero element.

A subalgebra of \(\frakA\) is \emph{order-closed} if it contains the
supremum in \(\frakA\) of each of its subsets, and a
\emph{\(\sigma\)-subalgebra} if it contains the suprema of its countable
subsets \cite[313E]{Fremlin3_2012}. In a localizable measure algebra the
order-closed subalgebras are the \emph{closed subalgebras} of
\cite[323H--323J]{Fremlin3_2012}, and we use that name. For a subalgebra
of \(\frakA|e\), the top and complements are taken relative to \(e\).

\subsection{\texorpdfstring{The space \(L^0(\frakA)\) and the Nakano modular}{The space L0 and the Nakano modular}}
\label{subsec:algebra-nakano}
For a Dedekind \(\sigma\)-complete Boolean algebra \(\frakA\), Fremlin defines
\(L^0(\frakA)\) by cuts \cite[364A]{Fremlin3_2012}: an element \(f\) is a
decreasing family \(\alpha\mapsto\Bvalue{f>\alpha}\) in \(\frakA\)
satisfying
\[
 \Bvalue{f>\alpha}
 =\bigvee_{\substack{q\in\mathbb Q\\q>\alpha}}\Bvalue{f>q},
 \qquad
 \bigwedge_{q\in\mathbb Q}\Bvalue{f>q}=0,\qquad
 \bigvee_{q\in\mathbb Q}\Bvalue{f>q}=1,
\]
and \(f\leq g\) if and only if
\(\Bvalue{f>q}\leq\Bvalue{g>q}\) for every \(q\in\mathbb Q\).
For a finite or countable tuple \(\bar f\), these cuts determine
the Boolean value \(\Bvalue{\bar f\in E}\) of every Borel set \(E\)
by countable Boolean operations (Lemma~\ref{lem:joint-borel-values}).
In particular, a Borel function \(h\) defines \(h(\bar f)\) by the cuts
\(\Bvalue{\bar f\in\{h>q\}}\). This gives the lattice and algebra
operations, including multiplication \cite[364D--364H]{Fremlin3_2012}.
An assertion about the values of the tuple holds almost everywhere if
its Boolean value is \(1\). Thus \(f_j\to f\) almost everywhere means
\[
 \bigwedge_n\bigvee_{j\geq n}\Bvalue{|f_j-f|>\varepsilon}=0
 \qquad(\varepsilon\in\mathbb Q,\ \varepsilon>0).
\]

Put
\(\supp(f)=\Bvalue{|f|>0}\) and \(\supp(\bar f)=\bigvee_i\supp(f_i)\).
For \(e\in\frakA\), \(\chi_e\) is the element of \(L^0(\frakA)\) equal to
one on \(e\) and zero on its complement, and restriction to \(e\) is
multiplication by \(\chi_e\). Boolean operations below \(e\) have top \(e\),
and elements of \(L^0(\frakA|e)\) are extended by zero to elements of
\(L^0(\frakA)\). A quotient \(f/g\) is set to zero off \(\supp(g)\).

For a measure algebra \((\frakA,\mu)\), the integral of a positive element is
\[
 \int F\,d\mu
 :=\int_0^\infty\mu\Bvalue{F>t}\,dt
 \quad(F\in L^0(\frakA)_+),
\]
a value in \([0,\infty]\). Then
\(L^1(\frakA,\mu)=\{F:\int|F|\,d\mu<\infty\}\), and the integral of
\(F\in L^1\) is the difference of the integrals of its positive and negative
parts. Monotone convergence follows by taking increasing joins of the
level cuts \cite[365A--365D]{Fremlin3_2012}. For \(c\in\frakA\) and a
tuple \(\bar f\), put \(\rho_c(E)=\mu(c\wedge\Bvalue{\bar f\in E})\).
This is a measure on the space of values, and
\[
 \int_c h(\bar f)\,d\mu=\int h\,d\rho_c
\]
for every nonnegative Borel \(h\), first for simple functions and then
by monotone convergence. Applied to the joint values of a sequence,
its limit and an integrable majorant, this also gives dominated
convergence.

\begin{definition}[Nakano lattice over a measure algebra]
\label{def:nakano-algebra}
Let \((\frakA,\mu)\) be a measure algebra and
\(K=[r,s]\), with \(1\leq r\leq s<\infty\).
Let \(p\in L^0(\frakA)\) satisfy \(\Bvalue{p\in K}=1\).
Define \(|f|^p\) by applying the finite-variable Borel calculus to
\((f,p)\) and the function \((t,q)\mapsto|t|^q\) on \(\R\times K\).
Put
\[
 \Theta_p(f)=\int|f|^p\,d\mu,\qquad
 L^{p(\cdot)}(\frakA,\mu)
 =\{f\in L^0(\frakA):\Theta_p(f)<\infty\}.
\]
On this set, use the inherited vector-lattice operations and the
Luxemburg norm
\[
 \|f\|_{p(\cdot)}
 =\inf\{t>0:\Theta_p(f/t)\leq1\}.
\]
\end{definition}

\begin{proposition}[Completeness for the Luxemburg norm]
\label{prop:nakano-representation}
For every measure algebra and exponent as in
Definition~\ref{def:nakano-algebra}, \(L^{p(\cdot)}(\frakA,\mu)\)
is a Banach lattice.
\end{proposition}
\begin{proof}
The modular is convex and increases with \(|f|\). For \(t>0\),
\(\Theta_p(tf)\) lies between \(\min(t^r,t^s)\Theta_p(f)\) and
\(\max(t^r,t^s)\Theta_p(f)\). Thus the elements of finite modular form
an order ideal. For a nonzero element of this ideal the modular of \(tf\)
increases continuously from zero to infinity, by the same bounds applied
to successive dilations. Consequently the Luxemburg functional is
positive on nonzero elements and has unit ball \(\{\Theta_p\leq1\}\).
Homogeneity follows by rescaling, the triangle inequality by convexity
of this ball, and monotonicity of the norm by solidity.

Suppose \((w_n)\) is increasing, \(w_n\geq0\) and \(\|w_n\|\leq1\). Put
\(d_q=\bigvee_n\Bvalue{w_n>q}\). Then \(d_q=\bigvee_{u>q}d_u\) for
rational indices, and \(d_q=1\) for \(q<0\). For every integer \(m\geq1\),
\[
 \mu(d_m)=\sup_n\mu\Bvalue{w_n>m}\leq m^{-r},
\]
so \(\bigwedge_m d_m=0\). These cuts define the supremum \(w\) in
\(L^0(\frakA)\). Since \(w_n^p\uparrow w^p\), monotone convergence
gives \(\Theta_p(w)\leq1\).

Now let \(\sum_j\|f_j\|<\infty\). Applying the preceding assertion,
after rescaling, to the partial sums of the positive and negative parts
separately gives two suprema whose difference is an element \(f\) of the
lattice. For each \(n\), the same argument bounds the norm of
\(\sup_{k>n}\sum_{j=n+1}^k|f_j|\) by \(\sum_{j>n}\|f_j\|\).
This supremum dominates \(|f-\sum_{j\leq n}f_j|\), proving convergence
in norm and hence completeness.
\end{proof}

The essential range of an exponent over a measure algebra is
\[
 \essran(p)=
 \{q\in K:\Bvalue{|p-q|<\varepsilon}\ne0
                   \text{ for every }\varepsilon>0\}.
\]
By second countability, its complement in \(K\) is a countable union of
relatively open sets of Boolean value zero, so
\(\Bvalue{p\in\essran(p)}=1\).
If \(h\in L^\infty(\frakA)\) and \(|h|\leq C\), then
\(\Theta_p(hf)\leq\max(C^r,C^s)\Theta_p(f)\), so
\(L^{p(\cdot)}(\frakA,\mu)\) is an \(L^\infty(\frakA)\)-module.
Theorem~\ref{thm:dcl} describes definable closure with such coefficients.

\subsection{Comparison with function lattices}
\label{subsec:representations}
Given a measure space \((\Omega,\Sigma,m)\), take the quotient
\(\frakA=\Sigma/\mathcal N_m\) by its ideal of null sets and put
\(\mu([E])=m(E)\).
Sending a measurable real function \(f^\sharp\) to the cuts
\([\{f^\sharp>q\}]\) identifies measurable functions modulo null sets
with \(L^0(\frakA)\) \cite[364I]{Fremlin3_2012}. Indeed, measurable sets
chosen in the classes of a family of rational cuts satisfy the countably
many cut identities outside a single null set, so taking the supremum of the corresponding rationals recovers a
measurable function there. Joint Borel evaluation agrees with taking
inverse images modulo null sets by uniqueness in
Lemma~\ref{lem:joint-borel-values}. In particular, the essential range of a measurable
exponent \(p^\sharp\) agrees with that of its image \(p\), and
\[
 \Theta_p(f)=\int_\Omega |f^\sharp(\omega)|^{p^\sharp(\omega)}\,dm(\omega)
\]
by equality of the measures of the level sets. Applying this also to
\(f/t\) gives a modular-preserving lattice isometry onto the usual
Nakano function lattice.

\subsection{Model-theoretic setting}
\label{subsec:types}
The many-ball Banach-lattice signature has one sort \(B_n\) for each
positive integer \(n\), interpreted as the closed ball of radius \(n\)
about zero with metric \(d_n(f,g)=\|f-g\|\) and diameter bound \(2n\).
Its function symbols are
the zero constants \(0_n\), the inclusions \(B_n\to B_m\) for \(n\le m\),
multiplication by \(q\in\mathbb Q\) from \(B_n\) to \(B_m\) when
\(|q|n\le m\), addition, infimum and supremum from \(B_n^2\) to
\(B_{2n}\), and absolute value from \(B_n\) to \(B_n\). It has a unary
norm predicate on each \(B_n\).

The modular signature extends the Banach-lattice signature by a unary
predicate symbol \(\Theta_n\) on each \(B_n\), interpreted as the
restriction of the modular to that ball. Fix an integer \(k_0\ge 2^s\) and put
\(M_n=k_0^{\lceil\log_2 n\rceil}\). For \(f\in B_n\) and
\(j=\lceil\log_2 n\rceil\), we have \(2^{-j}f\in B_1\), so
\(\Theta(2^{-j}f)\le 1\), and iterating \(\Theta(2f)\le k_0\Theta(f)\)
gives the bound \(M_n\) for \(\Theta_n\).
With the max metric on products, the unscaled Lipschitz bounds are
\(0\) for zero, \(1\) for inclusions, absolute value and the norm,
\(|q|\) for scalar multiplication, \(2\) for the binary operations, and
\(M_{2n}/n\) for \(\Theta_n\), by convexity and the bound on \(B_{2n}\).
The normalized atomic values are \(d_n(f,g)/(2n)\), \(\|f\|/n\), and
\(\Theta_n(f)/M_n\). We write the metric and predicates in unscaled units.

Formulas, definable predicates, types and elementary submodels are as in
\cite{BBHU08Author}. The formulas of the \emph{modular language} are built
from the metrics, norm predicates and modular predicates applied to terms.

Let \(\T\) be the complete theory, in the modular language, of atomless
Nakano lattices whose exponent has essential range \(K\).
Elementarity of this class and completeness of its theory follow from
\cite[Facts~2.5 and~2.7]{Ben09}.
Quantifier elimination in the modular language, and elementarity of the corresponding embeddings, are proved in \cite[Proposition~3.9.2 and Theorem~3.9.4]{Poi06}; in
particular, a modular-preserving lattice isometry between models of
\(\T\) is elementary.
Ben Yaacov's translation \cite[\S2.1, Lemma~2.10, and Theorem~A.9]{Ben09}
gives the equivalent unit-ball formulation. The modular is uniformly
definable in the Banach-lattice language \cite[Theorem~3.1 and
Corollary~3.2]{Ben09}, so tuples with the same complete type in that
language have the same complete type in the modular language.

The theory of the Banach-lattice reduct is model complete
\cite[Theorem~3.3]{Ben09}. For \(r<s\) it does not have quantifier
elimination \cite[p.~22]{Ben09}: in the Banach-lattice language the
quantifier-free type over the empty set of a positive element is determined
by its norm, whereas the modulars of its multiples distinguish positive
elements of equal norm supported where \(p\) takes different values. At
constant exponent \(p_0\), the formula \(\Theta(f)=\|f\|^{p_0}\) gives a
quantifier-free definition in the Banach-lattice language.

Each model may be taken on a strictly localizable space
\cite[\S1.2]{Ben09}. Its measure algebra is localizable
\cite[211G, 211L(d)]{Fremlin2} \cite[322B(e)]{Fremlin3_2012}, so
Section~\ref{subsec:representations} gives the description below.
For the converse, needed in Section~\ref{sec:dcl}, we show in
Section~\ref{subsec:algebra-models} that an atomless localizable
measure algebra with \(\essran(p)=K\) gives a model of \(\T\).

Fix a set-sized, sufficiently saturated and strongly homogeneous monster
\(\M\models\T\) with atomless localizable measure algebra
\((\frakA,\mu)\) and exponent \(p\) of essential range \(K\). Thus
\begin{equation}\label{eq:ambient-modular}
 \M=L^{p(\cdot)}(\frakA,\mu),\qquad
 \Theta(f)=\int |f|^p\,d\mu,\qquad
 \|f\|=\inf\{t>0:\Theta(f/t)\leq1\}.
\end{equation}

A parameter set is \emph{small} if its cardinality is below the
saturation cardinal; \emph{real} parameters are elements of \(\M\).
We write \(\tp(\bar v/A)\) for the complete type of a finite tuple over
\(A\), \(S_n(A)\) for the space of these types in a fixed product of \(n\)
ball sorts, and \(\bar v\equiv_A\bar w\) when the types agree. In the
modular language the quantifier-free type is determined by the norms and
modulars of lattice terms in the tuple and the parameters, and by
quantifier elimination it determines the complete type. Lemma~\ref{lem:modular-types} shows that the modulars alone suffice.

By homogeneity, the definable closure \(\dcl(A)\)
\cite[Sections~8 and~10]{BBHU08Author} is the set of elements fixed by
every automorphism of \(\M\) fixing \(A\) pointwise
\cite[Exercise~10.7]{BBHU08Author}. It is norm closed and contained in
every elementary submodel containing \(A\).
The compactness, saturation and strong homogeneity conventions are those of
\cite[\S\S5,7]{BBHU08Author}. The saturation cardinal \(\kappa\) is uncountable and satisfies
\(\mu^{\aleph_0}<\kappa\) for every cardinal \(\mu<\kappa\), as
\(\kappa=(2^\theta)^+\) does for every infinite cardinal \(\theta\). A
complete metric space with a dense subset of cardinality \(\mu\) has at
most \(\mu^{\aleph_0}\) elements, so, the language being countable, the
elementary submodels given by downward L\"owenheim--Skolem
\cite[Proposition~7.3]{BBHU08Author} for small sets are small, as are their
metric imaginary expansions, and so are the real and imaginary closures of
small sets. Elementary submodels are complete metric structures.

\subsection{Dividing and stability}
\label{subsec:dividing-stability}
A sequence \((B_i)_{i<\omega}\) of enumerated parameter sets is
\emph{\(A\)-indiscernible} if any two increasing finite subsequences of the
same length have the same type over \(A\). A partial type \(q(x,B)\)
\emph{divides} over \(A\) if, for some such sequence with \(B_0=B\), the
union \(\bigcup_{i<\omega}q(x,B_i)\) is inconsistent. We write
\(\bar v\nd_A B\) when \(\tp(\bar v/B)\) does not divide over \(A\), and
\(X\nd_A Z\) when \(\tp(X/AZ)\) does not divide over \(A\),
where juxtaposition of parameter sets denotes union.
The enumerations and the tuple on the left may be small infinite tuples
\cite[Definition~14.11]{BBHU08Author}.

Stability of formulas and theories is as in
\cite[Definitions~7.1 and~8.2]{BU10Author}. Ben Yaacov proved stability of
the theory of Nakano lattices with bounded exponent, including \(r=1\)
\cite[Corollary~4.15]{Ben09}, and \(\T\) is a completion of that theory.
Nonforking is defined in Section~\ref{subsec:stable-nonforking}, where
Lemma~\ref{lem:nf-nd} shows that a complete finite-tuple type does not fork
over \(A\) if and only if it does not divide over \(A\). A type is
\emph{stationary} if it has a unique nonforking extension to every larger
small parameter set.

\subsection{Modular estimates and \texorpdfstring{\(\sigma\)}{sigma}-finite supports}
\label{subsec:modular-convergence}
For a positive element \(a\), a vector \(b\) and \(t\in\R\), \(\supp(a)\wedge\Bvalue{b/a>t}=\supp(a)\wedge\Bvalue{b-ta>0}\), and the right side is unchanged when \(a\) and \(b\) are multiplied by the same positive real number.

For \(w\in L^0(\frakA)_+\), let \(w\mu\) be the measure
\(c\mapsto\int_cw\,d\mu\). Then \(\int F\,d(w\mu)=\int Fw\,d\mu\) in
\([0,\infty]\) for every \(F\in L^0(\frakA)_+\), first for indicators,
then for simple elements and by monotone convergence. The same
approximation gives additivity of the integral over disjoint elements of
\(\frakA\).

For \(0<t\leq1\), and for \(t\geq1\), respectively,
\begin{equation}\label{eq:scaling}
 t^s\Theta(f)\leq\Theta(tf)\leq t^r\Theta(f),
 \qquad
 t^r\Theta(f)\leq\Theta(tf)\leq t^s\Theta(f),
\end{equation}
since \(|tf|^p=t^p|f|^p\). For \(f\ne0\), the function
\(t\mapsto\Theta(tf)\) is continuous on bounded positive intervals by
dominated convergence, and by~\eqref{eq:scaling} it increases strictly from \(0\) to \(\infty\), taking the value one at \(t=1/\|f\|\). Hence
\(\Theta(f)\) lies between \(\min(\|f\|^r,\|f\|^s)\) and
\(\max(\|f\|^r,\|f\|^s)\), and convergence to zero in norm and in modular
are equivalent. For example, if \(f_N\) is the truncation of \(f\) to
\([-N,N]\), then \(|f-f_N|^p\leq|f|^p\) and \(f_N\to f\) almost everywhere, so dominated convergence gives \(\Theta(f-f_N)\to0\), hence
\(\|f-f_N\|\to0\). The same holds for \(f\chi_{e_j}\) when the elements
\(e_j\) increase to \(\supp(f)\). For \(\varepsilon>0\),
\begin{equation}\label{eq:finite-cuts}
 \mu\Bvalue{|f|>\varepsilon}
 \leq\frac{\Theta(f)}{\min(\varepsilon^r,\varepsilon^s)}<\infty,
\end{equation}
so every vector has \(\sigma\)-finite support.
Restriction commutes with variable powers, and
\begin{equation}\label{eq:modular-splitting}
 \Theta(f)=\Theta(\chi_e f)+\Theta(\chi_{e^c}f)
 \qquad(e\in\frakA).
\end{equation}

For a nonzero positive element \(a\), put \(e_a=\supp(a)\) and
\(\nu_a(c)=\Theta(a\chi_c)=\int_c a^p\,d\mu\) for \(c\leq e_a\). This is a
finite measure on \(\frakA|e_a\) of mass \(\Theta(a)\), with strictly
positive density \(a^p\), and \(\Theta(f)=\int|f/a|^p\,d\nu_a\) for every
\(f\) in the principal band of \(a\). In Section~\ref{sec:conditional-distributions}
we apply the results of Section~\ref{sec:conditioning} to
\((\frakA|e_a,\nu_a)\), conditioning on the exponent and the ratios
of the parameters to \(a\).

\subsection{Lattice terms and complete types}
Formal lattice terms are built from \(0\), addition, multiplication by
signed dyadic rationals, the lattice operations and absolute value. Put
\(\mathbb D=\{m2^{-k}:m\geq1,\ k\geq0\}\).

\begin{lemma}[Positive homogeneity of lattice terms]\label{lem:term-evaluation}
For a formal lattice term \(t(\bar x,\bar y)\) there is a continuous
function \(T_t:\R^{n+m}\to\R\), obtained by the same pointwise
operations, such that
\[
 t(\bar u,\bar b)=T_t(\bar u,\bar b),\qquad
 T_t(\lambda z,\lambda y)=\lambda T_t(z,y)\quad(\lambda>0).
\]
The first identity is an equality in \(L^0(\frakA)\) obtained by Borel
evaluation. The Borel function \(\varphi_t((z,q),y)=|T_t(z,y)|^q\)
takes values in \([0,\infty)\) and satisfies
\(\varphi_t((\lambda z,q),\lambda y)=\lambda^q\varphi_t((z,q),y)\).
For tuples \(\bar u,\bar b\) in \(\M\), \(\varphi_t((\bar u,p),\bar b)\) is integrable.
\end{lemma}

\begin{lemma}[Complete types from modulars of lattice terms]\label{lem:modular-types}
Let \(A\subseteq\M\), and let \(\bar u,\bar v\) be finite tuples
in the same bounded sorts. If
\[
 \Theta(t(\bar u,\bar b))=\Theta(t(\bar v,\bar b))
 \quad\text{for every formal lattice term }t
 \text{ and every finite }\bar b\subseteq A,
\]
then \(\bar u\equiv_A\bar v\).
For every vector \(h\), its norm is recovered by
\begin{equation}\label{eq:dyadic-norm}
 \|h\|=\left(\sup\{\lambda\in\mathbb D:
                         \Theta(\lambda h)\leq1\}\right)^{-1},
\end{equation}
where the inverse of \(+\infty\) is zero.
\end{lemma}

The proofs are in Appendix~\ref{sec:borel-evaluation}.

\section{Conditioning in finite measure algebras}
\label{sec:conditioning}

For nondividing we need to know when a conditional distribution
remains the same on enlarging the conditioning algebra
(Section~\ref{subsec:conditional-independence}). The quantiles and the
subalgebra they generate (Sections~\ref{subsec:conditional-quantiles}
and~\ref{subsec:distribution-algebra}) can be left until
Section~\ref{sec:canonical-bases}, where we use them to find the least
real definably closed base over which a type does not fork.

Throughout, \((\mathscr C,\nu)\) is a finite measure algebra with unit
\(e\) and \(\nu(e)>0\), and \(\mathcal H'\subseteq\mathcal H\) are closed
subalgebras. In a finite measure algebra the \(\sigma\)-subalgebras are closed, since such an algebra is ccc \cite[322F, 316F(b), 323H]{Fremlin3_2012}. An element of \(L^0(\mathscr C)\) is
\emph{\(\mathcal H\)-measurable} if its cuts belong to \(\mathcal H\), that
is, if it belongs to \(L^0(\mathcal H)\). For a tuple \(Z\) in
\(L^0(\mathscr C)\), \(\sigma(\mathcal H',Z)\) is the closed subalgebra
generated by \(\mathcal H'\) and the cuts of the coordinates of \(Z\).

We take conditional expectations only of bounded elements. The ratios
whose distributions we consider, and their powers, may be unbounded, and
for those powers we compare integrals over every element of the
conditioning algebra.

\subsection{Conditional expectation}

\begin{definition}[Conditional expectation]\label{def:conditional-expectation}
For \(F\in L^\infty(\mathscr C)\), the \emph{conditional expectation}
\(\CE_\nu(F\mid\mathcal H)\) is the bounded \(\mathcal H\)-measurable
element \(G\) satisfying
\[
 \int_cG\,d\nu=\int_cF\,d\nu\qquad(c\in\mathcal H).
\]
\end{definition}

For \(0\leq F\leq M\) the measure \(c\mapsto\int_c F\,d\nu\) on
\(\mathcal H\) is bounded by \(M\nu\) and therefore continuous for
the measure metric, so by the Radon--Nikod\'ym theorem for measure
algebras \cite[365E(a)]{Fremlin3_2012} it has a density \(G\) on
\(\mathcal H\). Integrating over \(\Bvalue{G<0}\) and \(\Bvalue{G>M}\)
gives \(0\leq G\leq M\). For signed \(F\) subtract the densities
for \(F^+\) and \(F^-\), both between zero and \(\|F\|_\infty\).
We omit \(\nu\) when it is fixed.

\begin{lemma}[Rules for conditional expectation]\label{lem:ce-properties}
Let \(F\in L^\infty(\mathscr C)\).
\begin{enumerate}
\item \(\CE(F\mid\mathcal H)\) is unique. The map \(F\mapsto\CE(F\mid\mathcal H)\)
      is linear, preserves order, and fixes the \(\mathcal H\)-measurable
      bounded elements. Moreover,
      \(|\CE(F\mid\mathcal H)|\le\|F\|_\infty\).
\item If \(\psi\in L^\infty(\mathcal H)\), then
      \(\CE(\psi F\mid\mathcal H)=\psi\,\CE(F\mid\mathcal H)\).
\item \(\CE(\CE(F\mid\mathcal H)\mid\mathcal H')=\CE(F\mid\mathcal H')\).
\item If \(F_j\uparrow F\) or \(F_j\downarrow F\) and the \(F_j\) are
      uniformly bounded, then \(\CE(F_j\mid\mathcal H)\) increases or
      decreases, respectively, to \(\CE(F\mid\mathcal H)\).
\end{enumerate}
\end{lemma}
\begin{proof}
If the integrals of two \(\mathcal H\)-measurable bounded elements over
every \(c\in\mathcal H\) are ordered, then taking for \(c\) the element
on which the order is reversed shows that this element has measure zero.
This gives uniqueness and order preservation. The other assertions in (i) follow from the defining
identity and the bound above. For (ii), first take \(\psi=\chi_d\) and
integrate over \(c\wedge d\), then approximate \(\psi\) uniformly by simple
elements. Restricting the defining identity to \(c\in\mathcal H'\) gives (iii). In (iv)
the expectations are monotone by (i), and bounded convergence on each
\(c\in\mathcal H\) identifies their limit.
\end{proof}

\begin{proposition}[Change of measure and transport]\label{prop:ce-change-transport}
\leavevmode
\begin{enumerate}
\item Let \(g\in L^0(\mathcal H)\) satisfy
      \(\Bvalue{g>0}=e\) and \(\int g\,d\nu<\infty\). Then
      \(\CE_{g\nu}(F\mid\mathcal H)=\CE_\nu(F\mid\mathcal H)\) for every
      bounded \(F\).
\item Let \(j:(\mathscr C,\nu)\to(\mathscr C^*,\nu^*)\) be a
      measure-preserving Boolean isomorphism. Write \(j\) also for the
      induced map on \(L^0\), given by transport of cuts. Then \(j\mathcal H\)
      is a closed subalgebra of \(\mathscr C^*\), and
      \(\CE_{\nu^*}(jF\mid j\mathcal H)=j\,\CE_\nu(F\mid\mathcal H)\) for
      every bounded \(F\).
\end{enumerate}
\end{proposition}
\begin{proof}
Put \(G=\CE_\nu(F\mid\mathcal H)\).

(i) For \(c\in\mathcal H\),
Lemma~\ref{lem:ce-properties}(ii) gives
\[
 \int_c (g\wedge m)G\,d\nu=\int_c (g\wedge m)F\,d\nu.
\]
Both integrands are dominated in absolute value by \(g\|F\|_\infty\).
Passing to the limit gives the defining identity for \(g\nu\).

(ii) The isomorphism \(j\) preserves joins, so \(j\mathcal H\) is
closed. The cuts of \(jG\) belong to \(j\mathcal H\). Since \(j\)
preserves measure, it preserves integrals over each \(c\in\mathscr C\) and its image \(jc\),
first for simple elements and then by uniform approximation for bounded
elements. Thus
\[
 \int_{jc}jG\,d\nu^*=\int_cG\,d\nu=\int_cF\,d\nu=\int_{jc}jF\,d\nu^*
 \qquad(c\in\mathcal H).
\]
These identities determine the expectation onto \(j\mathcal H\).
\end{proof}

\subsection{Conditional distributions}

\begin{definition}[Conditional distribution of a tuple]\label{def:abstract-distribution}
For an \(n\)-tuple \(Z\) in \(L^0(\mathscr C)\), the \emph{conditional
distribution} of \(Z\) over \(\mathcal H\) is the map
\[
 \Lambda(Z\mid\mathcal H)(L)=\CE_\nu\bigl(L(Z)\mid\mathcal H\bigr)
\]
from bounded Borel functions \(L\) on \(\R^n\) to
\(L^\infty(\mathcal H)\). On indicators it is characterized by
\begin{equation}\label{eq:abstract-distribution-integrals}
 \int_c\Lambda(Z\mid\mathcal H)(1_D)\,d\nu=\nu\bigl(c\wedge\Bvalue{Z\in D}\bigr)
 \qquad(c\in\mathcal H,\ D\in\mathcal B(\R^n)).
\end{equation}
\end{definition}

Two conditional distributions over \(\mathcal H\) are equal if they agree on the indicators of the rational orthants \(\prod_i(-\infty,x_i]\), \(x\in\mathbb Q^n\). Indeed, for each \(c\in\mathcal H\)
the right side of~\eqref{eq:abstract-distribution-integrals} is a finite
Borel measure in \(D\), determined by its values on these orthants, whose
increasing union gives its total mass. Uniqueness of conditional expectations then gives equality on all indicators, and approximation by simple functions gives it on all bounded Borel functions.

\begin{lemma}[Conditional expectations with measurable arguments]\label{lem:measurable-arguments}
Let \(Z\) and \(Z'\) be \(n\)-tuples with
\(\Lambda(Z\mid\mathcal H)=\Lambda(Z'\mid\mathcal H)\), let \(\zeta\) be an
\(m\)-tuple in \(L^0(\mathcal H)\), and let
\(L:\R^m\times\R^n\to[0,\infty)\) be Borel. Then
\[
 \int_cL(\zeta,Z)\,d\nu=\int_cL(\zeta,Z')\,d\nu\in[0,\infty]
 \qquad(c\in\mathcal H).
\]
The equality of integrals also holds for signed Borel \(L\) when
the integrals are finite. For bounded Borel \(L\) of either sign,
\(\zeta\) and \(\Lambda(Z\mid\mathcal H)\) therefore determine
\(\CE(L(\zeta,Z)\mid\mathcal H)\).
\end{lemma}
\begin{proof}
For \(L=1_C\otimes1_D\), the integral over \(c\) is the integral of
\(\Lambda(Z\mid\mathcal H)(1_D)\) over the element
\(c\wedge\Bvalue{\zeta\in C}\) of \(\mathcal H\),
by~\eqref{eq:abstract-distribution-integrals}. Hence, for each \(c\), the
maps \(W\mapsto\nu(c\wedge\Bvalue{(\zeta,Z)\in W})\) and
\(W\mapsto\nu(c\wedge\Bvalue{(\zeta,Z')\in W})\) are finite Borel measures
on \(\R^{m+n}\) that agree on rectangles, and so they are equal. Linearity
extends the equality to simple functions, monotone convergence to
nonnegative Borel functions, and decomposition into positive and negative
parts to the signed case.
\end{proof}

\subsection{Measurability of the exponent}

Let \(P\in L^0(\mathscr C)\) take values in \(K=[r,s]\). When \(P\) is the exponent and \(\nu=\nu_a\),
the integral of \(\lambda^P\) over \(c\in\mathcal H\) is the modular
\(\Theta(\lambda a\chi_c)\), so modulars determine the conditional
expectations \(\CE(\lambda^P\mid\mathcal H)\).

\begin{proposition}[Measurability of the exponent from two conditional moments]\label{prop:single-power}
Let \(Y\in L^0(\mathcal H)\). If
\[
 \CE(2^P\mid\mathcal H)=2^Y\qquad\text{and}\qquad\CE(4^P\mid\mathcal H)=4^Y,
\]
then \(P=Y\). In particular \(P\) is \(\mathcal H\)-measurable. Conversely,
if \(P\) is \(\mathcal H\)-measurable, then \(\CE(\lambda^P\mid\mathcal H)=\lambda^P\)
for every \(\lambda>0\).
\end{proposition}
\begin{proof}
Since \(2^P\) is bounded, so is its conditional expectation \(2^Y\).
Expanding the square and taking out the \(\mathcal H\)-measurable factor
\(2^Y\) by Lemma~\ref{lem:ce-properties}(ii) gives
\[
 \CE\bigl((2^P-2^Y)^2\mid\mathcal H\bigr)
 =\CE(4^P\mid\mathcal H)-2\cdot2^Y\CE(2^P\mid\mathcal H)+4^Y
 =4^Y-2\cdot4^Y+4^Y=0 .
\]
Hence \((2^P-2^Y)^2\) has integral zero and vanishes, and \(P=Y\) because
\(x\mapsto2^x\) is injective. The converse is
Lemma~\ref{lem:ce-properties}(i).
\end{proof}

\subsection{Conditional quantiles}
\label{subsec:conditional-quantiles}

Let \(Z\in L^0(\mathscr C)\). For rational \(x\), its \emph{conditional
distribution function} is
\[
 F(x)=\CE(\chi_{\Bvalue{Z\leq x}}\mid\mathcal H)
     =\Lambda(Z\mid\mathcal H)(1_{(-\infty,x]}).
\]
It increases with \(x\), and Lemma~\ref{lem:ce-properties}(iv), applied to
the indicators of \(\Bvalue{Z\leq y}\) as \(y\downarrow x\) and as
\(y\to\pm\infty\), gives \(F(x)=\inf_{y\in\mathbb Q,\,y>x}F(y)\),
\(F(n)\uparrow1\) and \(F(-n)\downarrow0\).

\begin{lemma}[Conditional quantiles]\label{lem:quantiles}
For \(0<t<1\), the rational cuts
\begin{equation}\label{eq:lower-quantile}
 \Bvalue{Q_t(Z)>x}=\Bvalue{F(x)<t}\qquad(x\in\mathbb Q)
\end{equation}
define an element \(Q_t(Z)=Q_t(Z\mid\mathcal H)\) of \(L^0(\mathcal H)\),
the \emph{lower conditional quantile} at \(t\).
Set \(\delta_t=\min(t,1-t)\). For \(h,q\in L^0(\mathcal H)\) with \(\Bvalue{h>0}=e\)
and \(q\geq1\), and for \(c\in\mathcal H\),
\begin{equation}\label{eq:quantile-scaling-moment}
 Q_t(Z/h)=Q_t(Z)/h,\qquad
 \int_c |Q_t(Z)|^q\,d\nu\leq\delta_t^{-1}\int_c |Z|^q\,d\nu.
\end{equation}
The quantiles at rational levels determine \(F\): for rational \(x\) and
\(0\leq v<1\),
\begin{equation}\label{eq:quantile-recovery}
 \Bvalue{F(x)>v}
 =\bigvee_{t\in\mathbb Q\cap(v,1)}\Bvalue{Q_t(Z)\leq x}.
\end{equation}
The quantiles are unchanged when \(\nu\) is replaced by \(g\nu\) as in
Proposition~\ref{prop:ce-change-transport}(i). For an isomorphism \(j\)
as in part \textup{(ii)}, we have
\(jQ_t(Z\mid\mathcal H)=Q_t(jZ\mid j\mathcal H)\).
\end{lemma}
\begin{proof}
The cuts~\eqref{eq:lower-quantile} satisfy the conditions of
Section~\ref{subsec:algebra-nakano}: they decrease in \(x\), the cut at
\(x\) is the join of the cuts at rational \(y>x\) because
\(F(x)=\inf_{y>x}F(y)\), and the limits of \(F\) at \(\pm\infty\) give
join \(e\) and meet \(0\). The recovery formula follows by taking the join
of the elements \(\Bvalue{F(x)\geq t}\) over rational \(t>v\).
For the change of measure and the isomorphism, apply
Proposition~\ref{prop:ce-change-transport} to the conditional expectation
defining \(F(x)\) and then use the cuts in~\eqref{eq:lower-quantile}.

For \(Y\in L^0(\mathcal H)\),
\[
 \Bvalue{Q_t(Z)\leq Y}
 =\Bvalue{\CE(\chi_{\Bvalue{Z\leq Y}}\mid\mathcal H)\geq t}.
\]
If \(Y\) takes countably many rational values, this follows
from~\eqref{eq:lower-quantile} on each element \(\Bvalue{Y=y}\) of
\(\mathcal H\). For general \(Y\), the elements
\(2^{-j}(\lfloor2^jY\rfloor+1)\) decrease to \(Y\), and both sides are
the meets of the corresponding sides for these elements, by
Lemma~\ref{lem:ce-properties}(iv). With \(Y=hx\) for rational \(x\), this
identity gives the scaling formula.

Put \(Q=Q_t(Z)\). The identity with \(Y=Q\) gives
\(\CE(\chi_{\Bvalue{Z\leq Q}}\mid\mathcal H)\geq t\), and with the
elements \(2^{-j}(\lceil2^jQ\rceil-1)\), which lie strictly below \(Q\)
and increase to it, it gives
\(\CE(\chi_{\Bvalue{Z<Q}}\mid\mathcal H)\leq t\).
On \(\Bvalue{Q>0}\) we have \(|Z|^q\geq |Q|^q\chi_{\Bvalue{Z\geq Q}}\),
and the conditional expectation of this indicator is at least \(1-t\).
Multiplying by \(|Q|^q\wedge M\in L^\infty(\mathcal H)\), integrating over
\(c\wedge\Bvalue{Q>0}\) and letting \(M\to\infty\) shows that the integral
of \(|Z|^q\) over that element is at least \(1-t\) times the integral of
\(|Q|^q\). On \(c\wedge\Bvalue{Q<0}\), the inequality
\(|Z|^q\geq|Q|^q\chi_{\Bvalue{Z\leq Q}}\) gives the same bound with
factor \(t\). Adding the two bounds proves~\eqref{eq:quantile-scaling-moment}.
\end{proof}

\begin{lemma}[Supports of the conditional quantiles]\label{lem:quantile-support}
Let \(Z=(Z_1,\ldots,Z_n)\) be a tuple in \(L^0(\mathscr C)\), put
\(C=\bigvee_i\Bvalue{Z_i\ne0}\), and put \(U=\CE(\chi_C\mid\mathcal H)\). Then
\[
 \bigvee_{i=1}^n\ \bigvee_{t\in\mathbb Q\cap(0,1)}
     \supp\bigl(Q_t(Z_i\mid\mathcal H)\bigr)
   =\Bvalue{U>0},
\]
and this element is the least \(d\in\mathcal H\) with \(C\le d\).
\end{lemma}
\begin{proof}
Let \(S\) be the join of the quantile supports on the left. To identify
\(S\), consider an element \(c\in\mathcal H\) on which all these
quantiles vanish. For each \(i\), the quantiles of \(Z_i\) at rational
levels agree on \(c\) with those of the constant zero, so
by~\eqref{eq:quantile-recovery} the conditional distribution functions
agree there as well. In particular,
on \(c\) we have
\[
 \CE(\chi_{\Bvalue{Z_i\leq 0}}\mid\mathcal H)=1,\qquad
 \CE(\chi_{\Bvalue{Z_i\leq-1/m}}\mid\mathcal H)=0
 \quad(m\geq1).
\]
Integrating the first equality over \(c\) gives \(Z_i\leq0\) on \(c\).
Integrating the second rules out \(Z_i<0\) there, since
\(\Bvalue{Z_i\leq-1/m}\) increases to \(\Bvalue{Z_i<0}\).
Conversely, if \(Z_i=0\) on \(c\), its conditional distribution on
\(c\) is the point mass at zero, since \(c\in\mathcal H\), and all its
quantiles therefore vanish there.

Thus for every \(c\in\mathcal H\),
\[
 c\wedge S=0
 \quad\Longleftrightarrow\quad c\wedge C=0
 \quad\Longleftrightarrow\quad \int_c U\,d\nu=0 .
\]
Since \(U\geq0\), the last condition says that \(c\) is disjoint from
\(\Bvalue{U>0}\). Hence \(S=\Bvalue{U>0}\). Taking \(c=S^c\) gives
\(C\leq S\), and taking \(c=d^c\) for any \(d\in\mathcal H\) containing
\(C\) gives \(S\leq d\).
\end{proof}

\begin{lemma}[Rational linear forms determine a finite measure]\label{lem:rational-projections}
Two finite Borel measures on \(\R^n\) agree if their images
under each rational linear form agree on the intervals \((-\infty,x]\)
for rational \(x\).
\end{lemma}
\begin{proof}
The intervals determine each finite image measure, by continuity from
above and below; the zero form gives the total mass.
For \(\xi\in\mathbb Q^n\), the image under \(z\mapsto\xi\cdot z\)
determines the integral of \(e^{i\xi\cdot z}\), so the Fourier transforms
of the two measures agree on \(\mathbb Q^n\), and by continuity on
\(\R^n\). Uniqueness of the Fourier transform for finite
measures gives the assertion, as in the Cram\'er--Wold theorem
\cite{CramerWold1936}.
\end{proof}

\subsection{Conditional independence and relative free products}
\label{subsec:conditional-independence}

\begin{definition}[Conditional independence]\label{def:conditional-independence}
Closed subalgebras \(\mathscr A,\mathscr B\) of \(\mathscr C\) containing
\(\mathcal H'\) are \emph{conditionally independent over \(\mathcal H'\)} if
\[
 \CE(UV\mid\mathcal H')=\CE(U\mid\mathcal H')\,\CE(V\mid\mathcal H')
\]
for all \(U\in L^\infty(\mathscr A)\) and \(V\in L^\infty(\mathscr B)\).
\end{definition}

\begin{lemma}[Adjoining a tuple to a conditioning algebra]\label{lem:adjoin-tuple}
The conditional distributions \(\Lambda(Z\mid\mathcal H)\) and
\(\Lambda(Z\mid\mathcal H')\) are equal if and only if every element of
\(L^\infty(\sigma(\mathcal H',Z))\) has the same conditional expectation
onto \(\mathcal H\) as onto \(\mathcal H'\).
\end{lemma}
\begin{proof}
Suppose the distributions are equal. For \(c\in\mathcal H'\) and Borel
\(D\), the indicator of \(c\wedge\Bvalue{Z\in D}\) then has the same
expectation onto \(\mathcal H\) and onto \(\mathcal H'\), by
Lemma~\ref{lem:ce-properties}(ii) with \(\psi=\chi_c\). These elements
are closed under finite meets and generate \(\sigma(\mathcal H',Z)\) as a \(\sigma\)-subalgebra. The elements of
\(\mathscr C\) whose indicators have equal expectations contain \(e\) and
are closed under relative complements of nested pairs, by linearity, and
under increasing countable joins, by Lemma~\ref{lem:ce-properties}(iv).
The monotone class theorem \cite[313G(b)]{Fremlin3_2012} puts every element
of \(\sigma(\mathcal H',Z)\) among them, and simple approximation gives the
assertion for \(L^\infty(\sigma(\mathcal H',Z))\). The converse is the
case of the indicators of \(\Bvalue{Z\in D}\).
\end{proof}

\begin{proposition}[Equal conditional distributions and conditional independence]\label{prop:distribution-independence}
The equality \(\Lambda(Z\mid\mathcal H)=\Lambda(Z\mid\mathcal H')\) holds
if and only if \(\sigma(\mathcal H',Z)\) and \(\mathcal H\) are
conditionally independent over \(\mathcal H'\).
\end{proposition}
\begin{proof}
Suppose the distributions are equal. For
\(U\in L^\infty(\sigma(\mathcal H',Z))\), Lemma~\ref{lem:adjoin-tuple} gives
\(\CE(U\mid\mathcal H)=\CE(U\mid\mathcal H')\), so for
\(V\in L^\infty(\mathcal H)\) we have
\(\CE(UV\mid\mathcal H)=V\,\CE(U\mid\mathcal H')\). Taking the expectation
onto \(\mathcal H'\) and taking out the \(\mathcal H'\)-measurable factor
\(\CE(U\mid\mathcal H')\) gives the factorization.

Conversely, apply the factorization to \(U=1_D(Z)\) and \(V=\chi_c\) with
\(c\in\mathcal H\), and integrate over \(e\). Using
\(\CE(U\mid\mathcal H')\) as a multiplier in the defining identity for the
expectation of \(\chi_c\) gives
\(\int_c1_D(Z)\,d\nu=\int_c\CE(1_D(Z)\mid\mathcal H')\,d\nu\). As \(c\)
varies over \(\mathcal H\), these are the defining identities for the
expectation of \(1_D(Z)\) onto \(\mathcal H\), so the distributions agree
on indicators, and hence on all bounded Borel functions.
\end{proof}

\begin{proposition}[Relative free product]\label{prop:abstract-relative-product}
There are a finite measure algebra \((\mathscr P,\eta)\) with
\(\eta(1)=\nu(e)\) and order-continuous measure-preserving Boolean
embeddings \(i_L,i_R:\mathscr C\to\mathscr P\) that agree on \(\mathcal H\),
such that
\begin{equation}\label{eq:RP}
 \int i_LF\,i_RG\,d\eta
 =\int \CE(F\mid\mathcal H)\,\CE(G\mid\mathcal H)\,d\nu
\end{equation}
for \(F,G\in L^\infty(\mathscr C)\). For \(F\in L^0(\mathscr C)\),
\(i_LF=i_RF\) if and only if \(F\) is \(\mathcal H\)-measurable.
If \(\mathscr C\) is atomless, then \(\mathscr P\) is atomless.
\end{proposition}
\begin{proof}
Put \(m=\nu(e)\). We recall the construction on finite partitions
(cf.~\cite[458N--458O]{Fremlin4_2013}). For two finite partitions of
\(e\) in \(\mathscr C\), form the Boolean algebra of unions of cells
\(c\times d\), one for each pair of parts. Give the cell mass
\[
 \int \CE(\chi_c\mid\mathcal H)\,\CE(\chi_d\mid\mathcal H)\,d\nu .
\]
By linearity in the indicators, the masses are additive under refinement
of either partition, so identifying unions on common refinements we
obtain a Boolean algebra of total mass \(m\).

Factor out the ideal of mass zero and complete for the distance given
by the mass of the symmetric difference. The Boolean operations and the
mass extend by uniform continuity, and the mass is strictly positive since
it is the distance to zero. For a disjoint sequence the partial
joins are Cauchy, since their masses increase to a finite limit. Their
limit is the join, by closedness of the order, and has mass the sum of
the masses. This gives a finite measure algebra \((\mathscr P,\eta)\).

The two coordinate maps preserve measure, hence countable joins by
continuity and arbitrary joins since each join in \(\mathscr C\) is a
countable subjoin. For \(c\in\mathcal H\) the two cells
\(c\times c^c\) and \(c^c\times c\) have mass zero, so the maps agree
on \(\mathcal H\). The cell formula gives~\eqref{eq:RP} on indicators
and hence, by uniform approximation, on bounded elements.

For \(F\in L^0(\mathscr C)\), the bounded injective function
\(\beta(t)=t/(1+|t|)\) satisfies, by~\eqref{eq:RP} and
Lemma~\ref{lem:ce-properties}(ii),
\begin{equation}\label{eq:relative-variance}
 \int(i_L\beta(F)-i_R\beta(F))^2\,d\eta
 =2\int\bigl(\beta(F)-\CE(\beta(F)\mid\mathcal H)\bigr)^2\,d\nu.
\end{equation}
If \(i_LF=i_RF\), then \(\beta(F)\), and hence \(F\), is
\(\mathcal H\)-measurable. The converse holds because the embeddings agree
on \(\mathcal H\) and therefore on the cuts of \(F\).

If \(\mathscr C\) is atomless, then for each \(n\geq1\) it has a
partition into \(n\) elements of measure \(m/n\), by successive
applications of \cite[331C]{Fremlin3_2012}. Their images under \(i_L\)
partition \(1\) in \(\mathscr P\), and an atom of \(\mathscr P\) lies below
one member of each such partition, so its measure is at most \(m/n\) for
every \(n\), which strict positivity rules out.
\end{proof}

\begin{proposition}[A conditionally independent copy]\label{prop:independent-copy}
In the relative free product over \(\mathcal H\), let \(\mathcal H^+\supseteq\mathcal H\)
be a closed subalgebra of \(\mathscr C\). For every tuple \(Z\) and every
bounded Borel \(L\),
\[
 \Lambda(i_LZ\mid i_R\mathcal H^+)(L)=i_R\bigl(\Lambda(Z\mid\mathcal H)(L)\bigr),
\]
where the conditional distribution on the left is taken in
\((\mathscr P,\eta)\). Equivalently,
\(i_L\sigma(\mathcal H,Z)\) and \(i_R\mathcal H^+\) are conditionally
independent over the common image of \(\mathcal H\).
\end{proposition}
\begin{proof}
Put \(g=\Lambda(Z\mid\mathcal H)(L)\). For \(d\in\mathcal H^+\),
\eqref{eq:RP} gives
\[
 \int_{i_Rd}L(i_LZ)\,d\eta=\int i_L(L(Z))\,i_R\chi_d\,d\eta
 =\int g\,\CE(\chi_d\mid\mathcal H)\,d\nu=\int_dg\,d\nu
 =\int_{i_Rd}i_Rg\,d\eta .
\]
The third equality uses the \(\mathcal H\)-measurability of \(g\), and the
last uses measure preservation by \(i_R\). Since \(i_Rg\) is
\(i_R\mathcal H^+\)-measurable, these identities determine the
conditional expectation. The equivalent form follows from
Proposition~\ref{prop:distribution-independence} in \((\mathscr P,\eta)\),
since the case \(\mathcal H^+=\mathcal H\) gives the same value over
\(i_R\mathcal H\).
\end{proof}

\subsection{Measurability of conditional distributions}
\label{subsec:distribution-algebra}

\begin{definition}[Subalgebra generated by conditional quantiles]\label{def:distribution-algebra}
Let \(Z\) be an \(n\)-tuple in \(L^0(\mathscr C)\), and let \(\mathcal L(Z\mid\mathcal H)\) be the closed subalgebra of
\(\mathcal H\) generated by the rational cuts of
\(Q_t(\tau(Z)\mid\mathcal H)\), for rational linear forms \(\tau\) and
rational \(t\in(0,1)\).
\end{definition}

\begin{theorem}[Measurability of a conditional distribution with respect to a subalgebra]\label{thm:distribution-algebra}
For a closed subalgebra \(\mathcal H'\subseteq\mathcal H\), the following
are equivalent.
\begin{enumerate}
\item The values of \(\Lambda(Z\mid\mathcal H)\) on bounded Borel functions are
      \(\mathcal H'\)-measurable. Equivalently,
      \(\Lambda(Z\mid\mathcal H)=\Lambda(Z\mid\mathcal H')\).
\item The algebras \(\sigma(\mathcal H',Z)\) and \(\mathcal H\) are
      conditionally independent over \(\mathcal H'\).
\item For every rational linear form \(\tau\) and every rational
      \(t\in(0,1)\), the quantile \(Q_t(\tau(Z)\mid\mathcal H)\) is
      \(\mathcal H'\)-measurable.
\item \(\mathcal L(Z\mid\mathcal H)\subseteq\mathcal H'\).
\end{enumerate}
In particular \(\mathcal L(Z\mid\mathcal H)\) is the smallest closed
subalgebra of \(\mathcal H\) with respect to which the values of the
conditional distribution are measurable. It is generated by the cuts of all values of
\(\Lambda(Z\mid\mathcal H)\). When \(n=1\), the identity form alone
suffices in \textup{(iii)} and in Definition~\ref{def:distribution-algebra}.
\end{theorem}
\begin{proof}
In (i), if a value \(\CE(L(Z)\mid\mathcal H)\) is \(\mathcal H'\)-measurable,
the tower rule (Lemma~\ref{lem:ce-properties}(iii)) identifies it with \(\CE(L(Z)\mid\mathcal H')\); conversely,
an expectation onto \(\mathcal H'\) is \(\mathcal H'\)-measurable.
Proposition~\ref{prop:distribution-independence} gives the equivalence of
(i) and (ii). The distribution function of \(\tau(Z)\) at \(x\) is the
value of \(\Lambda(Z\mid\mathcal H)\) at the indicator of
\(\{\tau\le x\}\), so (i) implies (iii) by~\eqref{eq:lower-quantile}, and
(iii) and (iv) are equivalent by the definition of
\(\mathcal L(Z\mid\mathcal H)\).

Suppose (iii). For each rational linear \(\tau\) and rational \(x\), the
recovery formula~\eqref{eq:quantile-recovery} expresses the cuts of the
distribution function \(F_{\mathcal H}(x)\) of \(\tau(Z)\) over
\(\mathcal H\) as joins of cuts of \(\mathcal H'\)-measurable quantiles. Hence \(F_{\mathcal H}(x)\) is \(\mathcal H'\)-measurable, and the tower rule
identifies it with the distribution function over \(\mathcal H'\). For
\(c\in\mathcal H\), consider the finite Borel measures
\[
 D\longmapsto\nu(c\wedge\Bvalue{Z\in D}),\qquad
 D\longmapsto\int_c\Lambda(Z\mid\mathcal H')(1_D)\,d\nu ;
\]
the second is countably additive by Lemma~\ref{lem:ce-properties}(iv)
applied to partial sums of disjoint indicators, which are bounded by one. On
each set \(\{\tau\le x\}\) the two measures are the integrals over \(c\) of
the two distribution functions just compared, so they agree there, and
they are equal by Lemma~\ref{lem:rational-projections}. As \(c\) varies over
\(\mathcal H\), this is the identity~\eqref{eq:abstract-distribution-integrals}
for the conditional distribution over \(\mathcal H\), which proves (i).
For \(n=1\), the distribution function of \(Z\) alone determines the two
measures.

Taking \(\mathcal H'=\mathcal L(Z\mid\mathcal H)\) gives (i) by (iv), so
every cut of every value of \(\Lambda(Z\mid\mathcal H)\) lies in
\(\mathcal L(Z\mid\mathcal H)\). Conversely, the closed subalgebra
generated by those cuts satisfies (i), and hence contains
\(\mathcal L(Z\mid\mathcal H)\).
\end{proof}

\section{Bands generated by parameters and definable closure}
\label{sec:dcl}

This section describes the band generated by a small real set \(A\) and,
in Theorem~\ref{thm:dcl}, the definable closure of \(A\).

\subsection{Supports and principal bands}

For a small real parameter set \(A\), put
\[
 s_A=\bigvee_{b\in A}\supp(b)
     =\bigvee_{u\in X_A}\supp(u).
\]
The second equality holds because lattice terms in elements of \(A\), and
norm limits of such terms, have support below \(\bigvee_{b\in A}\supp(b)\), by~\eqref{eq:modular-splitting}.

\begin{lemma}[The band generated by a parameter set]\label{lem:bands}
For every small parameter set \(A\),
\[
 X_A^{\perp\perp}=\{f:\supp(f)\leq s_A\},\qquad
 X_A^\perp=\{f:\supp(f)\wedge s_A=0\}.
\]
The maps \(P_Af=\chi_{s_A}f\) and \(P_A^\perp f=\chi_{s_A^c}f\)
are complementary contractive band projections, commute with lattice
operations, and satisfy \(\sigma P_A=P_{\sigma A}\sigma\) for
automorphisms \(\sigma\). Moreover \(P_Af,P_A^\perp f\in\dcl(Af)\).
\end{lemma}
\begin{proof}
A vector is disjoint from \(A\) if and only if its support is disjoint
from every \(\supp(b)\), \(b\in A\), and hence, since meets distribute over
arbitrary joins, from \(s_A\). This proves the second equality.
For the first, if \(f\in X_A^{\perp\perp}\), then \(\chi_{s_A^c}f\) is a
restriction of \(f\) lying in \(X_A^\perp\), hence disjoint from \(f\)
and therefore zero. Conversely, every vector
supported on \(s_A\) is disjoint from \(X_A^\perp\).

The assertions about the projections follow from restriction to the two
complementary supports. An automorphism \(\sigma\) sends the band of
\(A\) and its disjoint complement to the corresponding bands for
\(\sigma A\), so \(\sigma P_A=P_{\sigma A}\sigma\). In particular, an
automorphism fixing \(A\) and \(f\) fixes both parts of \(f\).
\end{proof}

\begin{lemma}[Positive sums with prescribed support]\label{lem:positive-sum}
Let \(Y\) be a closed sublattice of \(\M\).
\begin{enumerate}
\item For every sequence \((g_j)_{j\geq1}\) in \(Y\), the series
      \[
       b=\sum_{j\geq1}2^{-j}\frac{|g_j|}{1+\|g_j\|}
      \]
      converges in norm to a positive element of \(Y\), and
      \(\supp(b)=\bigvee_j\supp(g_j)\).
\item For every subset \(S\subseteq Y\) and every vector \(w\), there are
      countably many \(g_j\in S\) such that
      \[
       \supp(w)\wedge\bigvee_j\supp(g_j)
       =\supp(w)\wedge\bigvee_{g\in S}\supp(g).
      \]
\end{enumerate}
\end{lemma}
\begin{proof}
(i) The summands lie in \(Y_+\) and have norm at most \(2^{-j}\), so the
series converges in norm, and its sum lies in \(Y_+\) because \(Y\) is
norm closed. Each summand is below \(b\), so \(\supp(b)\) contains every
\(\supp(g_j)\); conversely, the vectors supported below
\(\bigvee_j\supp(g_j)\) form a norm-closed band that contains every
partial sum, and hence contains \(b\).

(ii) We may assume \(w\neq0\). On \(\supp(w)\), the measure
\(\nu=|w|^p\,d\mu\) is finite and strictly positive. For \(g\in S\) put
\(e_g=\supp(w)\wedge\supp(g)\), and let \(M\) be the supremum of
\(\nu\bigl(\bigvee_{g\in F}e_g\bigr)\) over finite \(F\subseteq S\). Choose
finite \(F_k\subseteq S\) with
\(\nu\bigl(\bigvee_{g\in F_k}e_g\bigr)>M-1/k\), and let \((g_j)\)
enumerate \(\bigcup_kF_k\); the join \(E=\bigvee_je_{g_j}\) has measure
\(M\). If \(\nu(e_g\setminus E)=\delta>0\) for some \(g\in S\), then
\(F_k\cup\{g\}\) has a join of measure greater than \(M-1/k+\delta\),
which exceeds \(M\) for large \(k\). Hence every \(e_g\) lies below
\(E\), and the stated equality follows because meets distribute over
arbitrary joins.
\end{proof}

\begin{lemma}[A principal band containing a finite tuple]\label{lem:principal-band-for-tuple}
Every finite tuple in \(X_A^{\perp\perp}\) lies in the principal
band of some \(a\in(X_A)_+\).
\end{lemma}
\begin{proof}
For the zero tuple, \(a=0\) suffices. Otherwise put
\(w=\sum_i|f_i|\). By Lemma~\ref{lem:bands}, \(\supp(w)\) lies below
\(s_A\), the join of the supports of the vectors of \(X_A\). Lemma~\ref{lem:positive-sum}(ii), with \(Y=S=X_A\), gives
\(b_j\in X_A\) whose supports have join at least \(\supp(w)\), and
Lemma~\ref{lem:positive-sum}(i) gives \(a\in(X_A)_+\) whose
support is this join.
\end{proof}

\subsection{Exponent and ratio conditions}
Let \(E\subseteq\R^m\times K\) be a Borel set such that
\((z,q)\in E\) if and only if \((\lambda z,q)\in E\) for each
\(\lambda>0\). For any nonzero positive element \(a\) we have
\[
 e_a\wedge\Bvalue{(\bar b,p)\in E}=e_a\wedge\Bvalue{(\bar b/a,p)\in E}.
\]
For \(m=0\), \(E\) ranges over all Borel subsets of \(K\).

\begin{definition}[Algebra of exponent and ratio conditions]\label{def:exponent-ratio-algebra}
The algebra of exponent and ratio conditions over \(A\) is the \(\sigma\)-subalgebra
\begin{equation}\label{eq:H-definition}
 \frakH_A=\sigma_{s_A}\{s_A\wedge\Bvalue{(\bar b,p)\in E}:
 \bar b\in X_A^m,\ m\geq0,\ E\text{ as above}\}.
\end{equation}
Here \(\sigma_{s_A}\) denotes closure under countable Boolean operations
in \(\frakA|s_A\). Write
\(\HH_A=\oc_{s_A}(\frakH_A)\) for the closed subalgebra
generated by \(\frakH_A\) inside \(\frakA|s_A\). For every \(\alpha\), \(s_A\wedge\Bvalue{p>\alpha}\in\frakH_A\).
\end{definition}

For \(e\leq s_A\), \(\frakH_A|e=\{c\wedge e:c\in\frakH_A\}\).

\begin{lemma}[Restrictions to supports and limits of ratios]\label{lem:restrictions-and-ratio-limits}
Let \(a\) be a nonzero positive element and put \(e=\supp(a)\),
\(d\nu_a=a^p\,d\mu\) on \(e\). Then \(\nu_a\) is finite and equivalent
to \(\mu|e\). If \(h_j\to h\) in norm, then \(h_j/a\to h/a\) in
\(\nu_a\)-measure, with an almost-everywhere convergent subsequence.
If \(a\in X_A\), then
\begin{equation}\label{eq:ratio-generation-base}
 \HH_A|e=\frakH_A|e
 =\sigma_e\bigl(p,\ b/a:\ b\in A\bigr),
\end{equation}
and every \(h/a\), \(h\in X_A\), is measurable there. This restricted
algebra is a closed subalgebra of \(\frakA|e\). The algebra \(\HH_A\)
consists of the joins in \(\frakA\) of subsets of \(\frakH_A\).
\end{lemma}
\begin{proof}
For \(\varepsilon>0\),
\begin{equation}\label{eq:ratio-limit}
 \nu_a\Bvalue{|h_j-h|/a>\varepsilon}
 \leq\max(\varepsilon^{-r},\varepsilon^{-s})\Theta(h_j-h)\longrightarrow0,
\end{equation}
and a subsequence for which the elements
\(\Bvalue{|h_j-h|/a>2^{-k}}\) have summable measures converges almost
everywhere.

Each cut of \(b/a\) on \(e\) is \(e\wedge\Bvalue{b-ta>0}\), a condition
invariant under simultaneous positive rescaling of \(b\) and \(a\)
(Section~\ref{subsec:modular-convergence}), so the right side
of~\eqref{eq:ratio-generation-base} lies in \(\frakH_A|e\). Conversely,
every \(h\in X_A\) is a norm limit of lattice terms over \(A\), whose
ratios to \(a\) are, by homogeneity, the same terms in the ratios \(b/a\) \((b\in A)\). By~\eqref{eq:ratio-limit}, \(h/a\) is therefore measurable over the right side, and so is every generator of \(\frakH_A|e\), which is a Borel
condition on such ratios and on \(p\).

Since \(\nu_a\) is a finite measure on \(\frakA|e\), this algebra is ccc
\cite[322F]{Fremlin3_2012}, so its \(\sigma\)-subalgebras are
order-closed \cite[316F(b)]{Fremlin3_2012} and hence closed
\cite[323H]{Fremlin3_2012}. Finally, the elements \(c\leq s_A\) whose
restriction to \(e\) lies in \(\frakH_A|e\) form a closed subalgebra of
\(\frakA|s_A\) containing \(\frakH_A\); it therefore contains \(\HH_A\),
which proves the first equality in~\eqref{eq:ratio-generation-base}.

Now let \(c\in\HH_A\). For each nonzero positive \(b\in X_A\),
the equality of the restricted algebras in~\eqref{eq:ratio-generation-base}
gives \(c\wedge e_b\in\frakH_A|e_b\). Since \(e_b\in\frakH_A\), this
restriction belongs to \(\frakH_A\) itself. The supports \(e_b\) have
join \(s_A\), so every element of \(\HH_A\) is a join of elements of
\(\frakH_A\):
\[
 c=c\wedge s_A
   =\bigvee_{b\in(X_A)_+\setminus\{0\}}(c\wedge e_b).
\]
The converse follows from closure of \(\HH_A\) under arbitrary joins.
\end{proof}

\begin{example}[A set of parameters generating a nonprincipal band]\label{ex:local}
Let \((e_i)_{i\in I}\) be a small uncountable family of pairwise
disjoint elements of \(\frakA\) of measure one, and put
\(A=\{\chi_{e_i}:i\in I\}\). For every Nakano vector \(f\),
\[
 \sum_{i\in I}\Theta(f\chi_{e_i})\leq\Theta(f)<\infty,
\]
so \(f\) has nonzero restriction to at most countably many \(e_i\).
Hence the band generated by \(A\) has no weak unit. Nor does this band
carry an equivalent \(\sigma\)-finite measure, since a \(\sigma\)-finite
measure algebra has no uncountable disjoint family of nonzero elements
\cite[322F]{Fremlin3_2012}.

To compare the two algebras, suppose that \(p\) is constant on \(s_A\).
Each vector in \(X_A\) is constant on each \(e_i\), being a norm limit
of finite linear combinations of the \(\chi_{e_i}\). Outside countably
many \(e_i\), all entries of a given finite tuple from \(X_A\) vanish,
so on all the remaining \(e_i\) a condition on this tuple and \(p\)
has the same truth value.

Thus each generator in Definition~\ref{def:exponent-ratio-algebra} is
a join of the \(e_i\) over a countable or cocountable set of indices.
Such joins form a \(\sigma\)-subalgebra, and each \(e_i\) belongs to
\(\frakH_A\), so these are exactly the elements of \(\frakH_A\).
The algebra \(\HH_A\) contains \(\bigvee_{i\in J}e_i\) even when both
\(J\) and \(I\setminus J\) are uncountable. The two algebras still agree
on the support of each positive element of \(X_A\) by
Lemma~\ref{lem:restrictions-and-ratio-limits}.
\end{example}

\subsection{Components and relative free products}
For a positive element \(a\), write \(P_a=P_{\{a\}}\) and \(P_a^\perp=P_{\{a\}}^\perp\). The \emph{components} of \(a\), the elements \(y\) with
\(0\leq y\leq a\) and \(y\wedge(a-y)=0\), are the products \(a\chi_c\)
with \(c\leq e_a\).

\begin{lemma}[Components under modular-preserving embeddings]\label{lem:support-transport}
Let \(J:M\to N\) be a modular-preserving lattice isometry between models
of \(\T\), and let \(a\in M_+\setminus\{0\}\). The components
\(a\chi_c\in M\), \(c\leq e_a\), form a finite measure algebra
\(\mathscr C_a(M)\), with measure \(\nu_a(c)=\Theta(a\chi_c)\).
The map \(J\) induces an order-continuous measure-preserving embedding
\(j:\mathscr C_a(M)\to\mathscr C_{Ja}(N)\). On these algebras,
\begin{equation}\label{eq:transport-ratios}
 JP_ax=P_{Ja}Jx,\qquad (Jx)/(Ja)=j(x/a),\qquad
 p_N|e_{Ja}=j(p_M|e_a).
\end{equation}
The induced map from \(L^0(\mathscr C_a(M))\) to
\(L^0(\mathscr C_{Ja}(N))\) commutes with finite-variable Borel calculus.
\end{lemma}
\begin{proof}
On the components of \(a\) the measure metric is
\(\Theta(a\chi_c-a\chi_d)\), and a Cauchy sequence for it converges in
norm to a component. Hence \(\mathscr C_a(M)\) is a measure algebra, and for a model containing \(M\) it is a complete, hence closed, subalgebra of the algebra of all components of \(a\).

The map \(J\) preserves components and their measure metric, and its image
is complete, hence closed, so the induced Boolean embedding \(j\) is
order-continuous. For \(x\geq0\), \(P_ax=\lim_k(x\wedge ka)\) in norm, and
applying \(J\) gives the first identity in~\eqref{eq:transport-ratios},
which extends to signed \(x\) by linearity. For rational \(t\), put
\(c=e_a\wedge\Bvalue{x/a>t}\). The vectors \(a\wedge k(x-ta)^+\)
converge to \(a\chi_c\) almost everywhere, with differences bounded by
\(a\), so they converge in norm by dominated convergence. In particular \(a\chi_c\in M\), and \(J\) sends it to the component of \(Ja\) on
\(\Bvalue{Jx/Ja>t}\). This gives the ratio identity
in~\eqref{eq:transport-ratios}, and Lemma~\ref{lem:boolean-transport}
gives commutation with Borel evaluation.

For the exponent, put \(q=p_N|e_{Ja}\) and \(t=j(p_M|e_a)\). Modular
preservation on \(\lambda a\chi_c\), for \(c\in\mathscr C_a(M)\) and
\(\lambda=2,4\), gives
\[
 \int_{j(c)}\lambda^q\,d\nu_{Ja}
 =\int_c\lambda^{p_M}\,d\nu_a
 =\int_{j(c)}\lambda^t\,d\nu_{Ja},
\]
and since \(t\) is \(j\mathscr C_a(M)\)-measurable, this says that
\(\CE(\lambda^q\mid j\mathscr C_a(M))=\lambda^t\) for \(\lambda=2,4\).
Proposition~\ref{prop:single-power} gives \(q=t\).
\end{proof}

To realize the relative free product of
Proposition~\ref{prop:abstract-relative-product} in a Nakano lattice, the
exponent on \(e_a\) must be measurable over the base algebra
\(\mathscr H\), so that the exponent has the same image under both embeddings. The band
\(P_a^\perp M\) is kept as a common summand.

\begin{proposition}[Realizing the relative free product in a Nakano lattice]\label{prop:relative-product}
Let \(M\models\T\), \(a\in M_+\setminus\{0\}\), and let
\(\mathscr H\) be a closed subalgebra of
\(\mathscr C=\mathscr C_a(M)\) on which \(p|e_a\) is measurable.
There is an atomless model \(N\models\T\) and elementary embeddings
\(J_L,J_R:M\to N\), with common image \(\alpha=J_La=J_Ra\) of \(a\), and a
finite measure algebra
\((\mathscr P,\eta)=(\mathscr C_\alpha(N),\nu_\alpha)\), of total mass
\(\Theta(a)\), such that:
\begin{enumerate}
\item the two embeddings agree on the whole complementary band
\(P_a^\perp M\), and on every \(x\) whose ratio \(x/a\) is
\(\mathscr H\)-measurable;
\item on the principal band, their Boolean embeddings \(i_L,i_R\)
are the embeddings of the relative free product of
Proposition~\ref{prop:abstract-relative-product} over \(\mathscr H\), with
\(\nu=\nu_a\); in particular they agree on \(\mathscr H\), preserve the
exponent, and satisfy~\eqref{eq:RP};
\item for \(F\in L^0(\mathscr C)\),
\(i_LF=i_RF\) if and only if \(F\in L^0(\mathscr H)\).
\end{enumerate}
\end{proposition}
\begin{proof}
Let \((\mathscr P,\eta,i_L,i_R)\) be the relative free product of
\((\mathscr C,\nu_a)\) with itself over \(\mathscr H\)
(Proposition~\ref{prop:abstract-relative-product}), of total mass
\(m=\Theta(a)\).

Division by \(a\) is a modular-preserving lattice isometry of the
principal band of \(M\) onto \(L^{p|e_a}(\mathscr C,\nu_a)\): if
\(F\in L^0(\mathscr C)\) has finite modular for \(\nu_a\), then \(aF\)
lies in the principal band and \(\int|aF|^p\,d\mu=\int|F|^p\,d\nu_a\).
By Lemma~\ref{lem:support-transport}, the intrinsic algebra
\(\mathscr C_a(M)\) may be used here. Since \(p|e_a\in L^0(\mathscr H)\),
\[
 q=i_L(p|e_a)=i_R(p|e_a).
\]
The model and embeddings are the direct sum of disjoint bands, with the
original exponent on the complement:
\begin{equation}\label{eq:product-model}
 N=L^{q(\cdot)}(\mathscr P,\eta)\oplus_\perp P_a^\perp M,
 \qquad J_i x=i_i(x/a)\oplus P_a^\perp x\quad(i=L,R).
\end{equation}
Writing \((\frakA_M,\mu_M)\) for the algebra of \(M\), we take
\(\mathscr P\times(\frakA_M|e_a^c)\) with coordinatewise Boolean
operations and measure \((c,d)\mapsto\eta(c)+\mu_M(d)\). Completeness
and semifiniteness hold in each coordinate, so the product is localizable.
For every \(x\in M\),
\begin{equation}\label{eq:product-modular}
 \Theta_N(J_ix)
 =\int|i_i(x/a)|^q\,d\eta+\Theta_M(P_a^\perp x)
 =\int_{e_a}|x/a|^p\,d\nu_a+\Theta_M(P_a^\perp x)=\Theta_M(x),
\end{equation}
and applying this to multiples and lattice terms shows that each \(J_i\)
preserves the modular and the norm.

Since \(M\) is atomless, so are \(\mathscr C\) and the measure algebra of
\(P_a^\perp M\), and \(\mathscr P\) is atomless by
Proposition~\ref{prop:abstract-relative-product}. The embeddings preserve
every cut of the exponent on \(e_a\), and together with the unchanged
complement these give essential range \(K\), so \(N\models\T\). Both
\(J_i\) are modular-preserving lattice isometries between models of
\(\T\), hence elementary (Section~\ref{subsec:types}).

The common image of \(a\) is \(1_{\mathscr P}\oplus0\), and
\(\nu_\alpha=\eta\). Formula~\eqref{eq:product-model} gives (i) and (ii),
and Proposition~\ref{prop:abstract-relative-product} gives (iii).
\end{proof}

\begin{lemma}[Extending an elementary embedding into the monster]\label{lem:return}
If \(M\preceq\M\) is small and \(J:M\to N\models\T\) is elementary,
then any small elementary submodel of \(N\) containing \(J(M)\) admits
an elementary embedding into \(\M\) extending \(J^{-1}\). One may first
enlarge that submodel to include any prescribed small set of elements of
\(N\).
\end{lemma}
\begin{proof}
Let \(S\preceq N\) be small and contain \(J(M)\). Starting from
\(J^{-1}\) on \(J(M)\), extend the elementary map along an enumeration of
\(S\), realizing at each step the type over the set already embedded,
which is small. This gives an elementary embedding of \(S\) into \(\M\)
that agrees with \(J^{-1}\) on \(J(M)\).

Given a small set of elements of \(N\), downward L\"owenheim--Skolem for
the countable signature \cite[Proposition~7.3]{BBHU08Author} gives an
elementary submodel of \(N\) containing it and the original submodel, with
a dense subset of some cardinality \(\mu<\kappa\). It has at most
\(\mu^{\aleph_0}<\kappa\) elements, so it is small, and the first
paragraph applies to it.
\end{proof}

\subsection{Definable vectors and measurable multiples}

\begin{proposition}[\texorpdfstring{Definable multiples by elements of \(L^\infty(\frakH_A)\)}{Definable multiples by bounded measurable elements}]\label{prop:definable-measurable-multiples}
Every vector in the norm-closed module
\[
 \mathcal D_A=\overline{\left\{\sum_{i=1}^m u_i\psi_i:
 u_i\in X_A,\ \psi_i\in L^\infty(\frakH_A)\right\}}^{\|\cdot\|}
\]
belongs to \(\dcl(A)\). If \(a\geq0\) and both \(\supp(a)\wedge\Bvalue{p>\alpha}\) and its relative complement in \(\supp(a)\) are nonzero,
then~\eqref{eq:motivating-cut} holds.
\end{proposition}
\begin{proof}
Let \(\sigma\in\Aut(\M/A)\), let \(u\in X_A\) be nonzero, let
\(\psi\in L^\infty(\frakH_A)\), and put \(a=|u|\in(X_A)_+\), so that
\(\sigma a=a\). Lemma~\ref{lem:support-transport}, applied to \(\sigma\),
gives a Boolean automorphism \(j\) of \(\frakA|e_a\) such that
\[
 \sigma P_a=P_a\sigma,\qquad (\sigma x)/a=j(x/a),\qquad j(p|e_a)=p|e_a.
\]
For \(b\in A\), the second identity and \(\sigma b=b\) give
\(j(b/a)=b/a\), so \(j\) fixes every cut of the exponent and of the
ratios \(b/a\) on \(e_a\). The elements fixed by a Boolean automorphism
form a \(\sigma\)-subalgebra, so by~\eqref{eq:ratio-generation-base} they
include \(\frakH_A|e_a\), and \(j\) fixes every element of
\(L^0(\frakH_A|e_a)\), in particular \(u/a\), \(\psi|e_a\) and their
product. The vector \(u\psi\) lies in the principal band of \(a\), and so
does \(\sigma(u\psi)\), since \(\sigma\) commutes with \(P_a\). Therefore
\[
 \sigma(u\psi)=a\,j\bigl((u/a)\psi\bigr)=a\,(u/a)\psi=u\psi.
\]
Finite sums and norm limits of fixed vectors are fixed, which proves the
inclusion. For the last assertion, \(e_a\wedge\Bvalue{p>\alpha}\) belongs
to \(\frakH_{\{a\}}\), so \(a\chi_{\Bvalue{p>\alpha}}\) is definable over \(a\). It does not belong to \(X_a=\R a\), since both
\(e_a\wedge\Bvalue{p>\alpha}\) and its relative complement in \(e_a\) are
nonzero.
\end{proof}

\begin{lemma}[Realizing a type in a disjoint band]\label{lem:disjoint-copy}
Given a small set \(S\subseteq\M\) and a finite tuple \(\bar h\),
there is \(\bar h'\equiv_\emptyset\bar h\) such that every coordinate
of \(\bar h'\) is disjoint from \(X_S^{\perp\perp}\). Moreover, for any small \(M\preceq\M\) containing \(S\), \(\bar h'\) can be chosen disjoint from \(X_M^{\perp\perp}\).
\end{lemma}
\begin{proof}
Let \(M_S\preceq\M\) be a small model containing \(S\), and \(M_h\preceq\M\) a small model containing \(\bar h\). The product of their measure algebras, with the
sum of the two measures and the given exponent on each factor, is atomless, and the exponent has essential range \(K\). The two inclusions of Nakano lattices preserve modulars and norms, so they are elementary. By
Lemma~\ref{lem:return}, a small model containing both copies embeds into
\(\M\) over the first copy, and the image of \(\bar h\) from the second
factor has the type of \(\bar h\) over the empty set and is disjoint from
\(M_S\).
\end{proof}

\begin{lemma}[Types and projections onto complementary bands]\label{lem:full-type}
For arbitrary small \(A\) and finite tuples \(\bar v,\bar w\) of the
same length,
\begin{equation}\label{eq:full-type}
 \bar v\equiv_A\bar w
 \quad\Longleftrightarrow\quad
 \bigl[P_A\bar v\equiv_A P_A\bar w\ \text{ and }\
 \tp(P_A^\perp\bar v/\emptyset)=\tp(P_A^\perp\bar w/\emptyset)\bigr].
\end{equation}
\end{lemma}
\begin{proof}
An automorphism over \(A\) taking \(\bar v\) to \(\bar w\) commutes with
\(P_A\), which proves necessity. Conversely, write \(\bar v=\bar f+\bar h\)
with \(\bar f=P_A\bar v\) and \(\bar h=P_A^\perp\bar v\). For every
lattice term \(t(\bar x,\bar b)\), \(\bar b\in A^{<\omega}\),
\begin{equation}\label{eq:term-splitting}
 t(\bar v,\bar b)=t(\bar f,\bar b)+t(\bar h,0),\qquad
 \Theta(t(\bar v,\bar b))
 =\Theta(t(\bar f,\bar b))+\Theta(t(\bar h,0)),
\end{equation}
since lattice terms vanish at the zero tuple, so that the two summands lie
in complementary bands. The type of \(\bar f\) over \(A\) and the type of
\(\bar h\) over the empty set determine the modulars of the summands, for
all terms and their dyadic multiples, and Lemma~\ref{lem:modular-types}
gives the type of \(\bar v\) over \(A\).
\end{proof}

\begin{theorem}[Definable closure from exponent and ratio conditions]\label{thm:dcl}
Let \(A\subseteq\M\) be small. A nonzero vector \(f\) belongs to
\(\dcl(A)\) if and only if \(f\) lies in the principal band of some
positive \(a\in X_A\) and \(f/a\) is \(\frakH_A|e_a\)-measurable.
In that case \(f/a'\) is \(\frakH_A|e_{a'}\)-measurable for every
nonzero positive \(a'\in\dcl(A)\). Moreover,
\begin{equation}\label{eq:dcl-module}
 \dcl(A)=\mathcal D_A
 =\overline{\left\{\sum_{i=1}^m u_i\psi_i:
 u_i\in X_A,\quad\psi_i\in L^\infty(\frakH_A),\quad m<\omega
 \right\}}^{\|\cdot\|}.
\end{equation}
\end{theorem}
\begin{proof}
\emph{Definable vectors lie in the band generated by \(A\).}
Let \(f\in\dcl(A)\), and write \(f=f_0+h\) with \(f_0=P_Af\)
and \(h=P_A^\perp f\). If \(h\ne0\), Lemma~\ref{lem:disjoint-copy} gives
\(h'\equiv_\emptyset h\) disjoint from \(A\) and from \(h\).
Then \(P_A(f_0+h')=f_0\), so \(f_0+h'\equiv_A f\) by
Lemma~\ref{lem:full-type}, contradicting \(f\in\dcl(A)\).

\emph{Measurability of the ratio.}
For \(f\ne0\), choose \(a\in(X_A)_+\) whose principal band contains
\(f\) (Lemma~\ref{lem:principal-band-for-tuple}). Let \(M\preceq\M\) be
small and contain \(A\) and \(f\), hence also \(a\). Put
\(\mathscr H=\frakH_A|e_a\). For each \(c\in\mathscr H\),
Proposition~\ref{prop:definable-measurable-multiples} gives
\(a\chi_c\in\dcl(A)\subseteq M\), so \(\mathscr H\subseteq\mathscr C_a(M)\).
By Lemma~\ref{lem:restrictions-and-ratio-limits}, \(\mathscr H\) is
closed and the exponent and the ratios \(b/a\), \(b\in A\), are
\(\mathscr H\)-measurable.

Proposition~\ref{prop:relative-product}, applied over \(\mathscr H\),
gives elementary embeddings \(J_L,J_R:M\to N\), which agree on \(A\) by
part~(i). By Lemma~\ref{lem:return}, a small \(N_*\preceq N\) containing
both copies admits an elementary embedding \(J_*:N_*\to\M\) extending
\(J_R^{-1}\), so \(J_*J_R\) is the identity on \(M\) and \(J_*J_L\)
fixes \(A\). Since \(f\in\dcl(A)\),
\[
 J_*J_L f=f=J_*J_R f .
\]
Since \(J_*\) is injective, \(J_Lf=J_Rf\), so the two copies of \(f/a\)
agree and \(f/a\) is \(\mathscr H\)-measurable by
Proposition~\ref{prop:relative-product}(iii).

\emph{Approximation by bounded measurable multiples.}
Let \(r_N\) be the truncation of \(f/a\) to \([-N,N]\), extended by
zero. Then \(ar_N\in\mathcal D_A\), and \(\Theta(f-ar_N)\to0\) by
dominated convergence with dominating function \(|f|^p\), so
\(f\in\mathcal D_A\); Proposition~\ref{prop:definable-measurable-multiples}
gives equality. The same truncation shows that measurability of \(f/a\)
suffices.

\emph{Ratios by other positive definable elements.}
Let \(a'\in\dcl(A)_+\setminus\{0\}\), and choose
\(b\in(X_A)_+\) whose principal band contains both \(a'\) and \(f\).
The preceding argument, applied to \(b\), shows that \(f/b\) and \(a'/b\)
are measurable over \(\frakH_A|e_b\), and their quotient on \(e_{a'}\) is
\(f/a'\).
\end{proof}

For nonzero positive \(a\in\dcl(A)\) we write
\(\mathcal H_A^a=\frakH_A|e_a\). By Theorem~\ref{thm:dcl}, the elements of
\(\dcl(A)\) in the principal band of \(a\) are the products \(ag\in\M\)
with \(g\in L^0(\mathcal H_A^a)\).

\begin{corollary}[Bands and algebras after adjoining definable vectors]\label{cor:algebras-after-definable-closure}
The space \(\dcl(A)\) is a closed sublattice and an
\(L^\infty(\frakH_A)\)-module, and
\[
 s_{\dcl(A)}=s_A,\qquad X_{\dcl(A)}^{\perp\perp}=X_A^{\perp\perp},
 \qquad \frakH_{\dcl(A)}=\frakH_A,\qquad \HH_{\dcl(A)}=\HH_A.
\]
If \(a\in\dcl(A)_+\), then \(e_a\in\frakH_A\) and
\(\mathcal H_A^a=\HH_A|e_a=\frakH_A|e_a\) is a closed subalgebra of
\(\frakA|e_a\).
\end{corollary}
\begin{proof}
The fixed-point description shows that \(\dcl(A)\) is a norm-closed vector
sublattice, and multiplication by elements of \(L^\infty(\frakH_A)\)
preserves \(\mathcal D_A\). Band equality follows from
\(A\subseteq\dcl(A)\subseteq X_A^{\perp\perp}\).
For a tuple \(\bar f\) from \(\dcl(A)\), choose \(b\in(X_A)_+\) whose
principal band contains \(\bar f\). Each \(f_i/b\) is
\(\frakH_A|e_b\)-measurable, so \(\supp(\bar f)\in\frakH_A\), and for each
Borel set \(E\) invariant under positive rescaling of the vector
coordinates, the restriction of \(\Bvalue{(\bar f,p)\in E}\) to
\(\supp(\bar f)\) is a Borel condition on these ratios and \(p\), hence in
\(\frakH_A\). Off \(\supp(\bar f)\) the condition reduces to
\(p\in\{q:(0,q)\in E\}\), whose restriction to \(s_A\) is in \(\frakH_A\).
Hence \(\frakH_{\dcl(A)}\subseteq\frakH_A\), and the reverse inclusion
follows from \(A\subseteq\dcl(A)\). Theorem~\ref{thm:dcl}, applied to
\(a\), gives \(e_a\in\frakH_A\), and the argument of
Lemma~\ref{lem:restrictions-and-ratio-limits}, with \(\nu_a\), gives the
last statement.
\end{proof}

\section{Types and conditional distributions}
\label{sec:conditional-distributions}

Theorem~\ref{thm:types-and-conditional-distributions} shows that the type
over \(A\) of a finite tuple in the band generated by \(A\) is determined by
the joint conditional distribution of its ratio to a positive element of
\(\dcl(A)\) whose principal band contains the tuple. Conditional distributions describe types in atomless \(L^p\)-lattices in the same way \cite[Sections~3--4]{BBH11Author}. The positive element must be definable
over \(A\) (Example~\ref{ex:positive-element-outside-closure}). When the
band generated by \(A\) has no weak unit (Example~\ref{ex:local}),
different tuples need different positive elements, and
Section~\ref{subsec:change-of-positive-element} shows that the
corresponding distributions determine one another on common supports.

\paragraph{Standing notation.}
Throughout this section \(A\) is a small real parameter set. For a
nonzero positive \(a\in\dcl(A)\), the algebra
\(\mathcal H_A^a=\frakH_A|e_a=\HH_A|e_a\) is a closed subalgebra of
\(\frakA|e_a\) (Corollary~\ref{cor:algebras-after-definable-closure}).
Since \(A\cup\{a\}\) has the same algebra as \(A\),
\eqref{eq:ratio-generation-base} applied to \(A\cup\{a\}\) gives
\[
 \mathcal H_A^a=\sigma_{e_a}(p|e_a,\ b/a:\ b\in A),
\]
the ratio \(a/a\) being constant on \(e_a\). If \(e\in\HH_A\) and
\(e\leq e_a\), then \(e\in\frakH_A\), and on \(e\) we use \(\frakH_A|e\)
and \(\nu_a|e\). For \(B\supseteq A\), \(a\) belongs to \(\dcl(B)\), and
\(\mathcal H_A^a\subseteq\mathcal H_B^a\).

If \(s_A\ne0\), every finite tuple in the band generated by \(A\) lies
in the principal band of a nonzero positive element of \(X_A\)
(Lemma~\ref{lem:principal-band-for-tuple}). If \(s_A=0\), that band is
\(\{0\}\). When \(P_A\bar v=0\), and in particular when \(s_A=0\), a
condition on the conditional distribution of \(P_A\bar v\) is taken to
hold, and no positive element is chosen.

\subsection{The conditional distribution}
\label{subsec:conditional-distribution}

\begin{definition}[Conditional distribution]\label{def:conditional-distribution}
For a finite tuple \(\bar u\in\M^n\) and a nonzero positive
\(a\in\dcl(A)\), put \(Z=\bar u/a\) on \(e_a\).
The \emph{conditional distribution} of \(\bar u\) over \(A\) on \(e_a\) is the map
\[
 \Lambda_A^a(\bar u)(L)=\CE_{\nu_a}\bigl(L(Z)\mid\mathcal H_A^a\bigr)
\]
from bounded Borel functions \(L\) on \(\R^n\) to
\(L^\infty(\mathcal H_A^a)\). On indicators it is characterized by
\begin{equation}\label{eq:conditional-distribution-integrals}
 \int_c\Lambda_A^a(\bar u)(1_D)\,d\nu_a
 =\nu_a\bigl(c\wedge\Bvalue{Z\in D}\bigr)
 \quad(c\in\mathcal H_A^a,\ D\in\mathcal B(\R^n)).
\end{equation}
\end{definition}

In the notation of Section~\ref{sec:conditioning}, \(\Lambda_A^a(\bar u)\) is
the conditional distribution \(\Lambda(\bar u/a\mid\mathcal H_A^a)\) of
Definition~\ref{def:abstract-distribution} under \(\nu_a\).

In Example~\ref{ex:weighted-bernoulli}, \(\Lambda_{\{a\}}^a(a\chi_E)(1_{\{1\}})=q_E\).
For a concrete example choose a dense sequence \((q_j)_{j\geq1}\) in
\(K\), allowing repetitions, and put
\[
 \lambda_K=\sum_{j\geq1}2^{-j}\delta_{q_j}.
\]
This probability has support \(K\), including when \(r=s\). Take the product \(\mu\) of \(\lambda_K\) and
Lebesgue measure on \([0,1]^2\), with coordinates \((q,x,y)\).
Put \(p(q,x,y)=q\) and \(a(q,x,y)=(2x)^{1/q}\), so that
\(d\nu_a=2x\,d\mu\) and \(\Theta(a)=1\).

Suppose now that \(r<s\).
For \(r<\beta<s\), put
\begin{equation}\label{eq:weighted-components}
 d=\Bvalue{p>\beta},\qquad c=a\chi_d,\qquad
 u=c\chi_{\Bvalue{x\leq1/\sqrt{2}}},\qquad
 v=c\chi_{\Bvalue{y\leq1/2}}.
\end{equation}
On \(d\) the conditional probabilities given \(p\) that \(u/a=1\)
and \(v/a=1\) are \(1/\sqrt{2}\) and \(1/2\), respectively, under
\(\mu\). Under \(\nu_a\) they are both \(1/2\), since
\(\int_0^{1/\sqrt{2}}2x\,dx=1/2\) and \(y\) is still uniform and
independent of \((q,x)\). Off \(d\) both ratios vanish. Thus for
\(A=\{a\}\),
\[
 \Lambda_A^a(u)(1_{\{1\}})=\Lambda_A^a(v)(1_{\{1\}})
 =\tfrac12\chi_d.
\]
We identify this Nakano lattice with an elementary submodel of \(\M\).
By Lemma~\ref{lem:conditional-distribution-transport} the conditional
distributions agree with those computed in \(\M\), and by
Example~\ref{ex:exponent-cut}, \(c\in\dcl(a)\setminus X_a\).

\begin{example}[Joint and marginal conditional distributions]\label{ex:joint}
In the same product, allowing also \(r=s\), take the constant vector
\(a=1\), \(A=\{a\}\) and \(\xi=\chi_{\Bvalue{y\leq 1/2}}\).
Given \(p\), both \(\xi\) and \(1-\xi\) have the fair Bernoulli
distribution, so \((\xi,\xi)\) and \((\xi,1-\xi)\) have the same coordinatewise
conditional distributions over \(A\). The joint distribution of the
first assigns mass one to the diagonal and that of the second mass zero.
The differences of their coordinates have norms zero and one.
Placed in a band disjoint from the parameters, these
tuples show that Lemma~\ref{lem:full-type} needs the joint type of the
projection onto \(X_A^\perp\).
\end{example}

\subsection{Types in the band generated by the parameters}

Suppose \(u\) lies in the principal band of \(a\) and \(b\in A\). Since
\(u-b\) is \(a(u/a-b/a)\) on \(e_a\) and \(-b\) off \(e_a\),
\[
 \Theta(u-b)
 =\int_{e_a}|u/a-b/a|^p\,d\nu_a+\int_{e_a^c}|b|^p\,d\mu.
\]
By Lemma~\ref{lem:measurable-arguments}, the first integral is determined
by the conditional distribution of \(u\), since \(p\) and \(b/a\) are
\(\mathcal H_A^a\)-measurable, and the second depends only on \(b\).
Proposition~\ref{prop:modular-integrals-from-distribution} makes the same
calculation for every Borel integrand that scales like the modular under
positive dilations.

\begin{proposition}[Modular integrals from the conditional distribution]\label{prop:modular-integrals-from-distribution}
Let \(\bar u\in(X_A^{\perp\perp})^n\) and let \(a\) be a nonzero positive
element of \(\dcl(A)\) whose principal band contains \(\bar u\).
Let \(\varphi:(\R^n\times K)\times\R^m\to[0,\infty)\) be Borel and satisfy
\[
 \varphi((\lambda z,q),\lambda b)=\lambda^q\varphi((z,q),b)
 \qquad(\lambda>0).
\]
Put \(e=e_a\). For every \(\bar b\in A^m\) and \(c\in\frakH_A\),
the following equality holds in \([0,\infty]\):
\begin{align}
 \int_c\varphi((\bar u,p),\bar b)\,d\mu
 ={}&\int_{c\wedge e}
 \varphi((\bar u/a,p),\bar b/a)\,d\nu_a
 \notag\\
 &+\int_{c\wedge e^c}\varphi((0,p),\bar b)\,d\mu.
 \label{eq:reconstruction}
\end{align}
The first term is determined by \(\Lambda_A^a(\bar u)\) and the elements
\(p\) and \(\bar b/a\) of \(L^0(\mathcal H_A^a)\).
\end{proposition}
\begin{proof}
On \(e\), the scaling identity with \(\lambda=a\) gives
\[
 \varphi((\bar u,p),\bar b)
 =a^p\varphi((\bar u/a,p),\bar b/a),
\]
and since \(d\nu_a=a^p\,d\mu\), the integral over \(c\wedge e\) is the first term of~\eqref{eq:reconstruction}. Since the exponent and the ratios
\(\bar b/a\) are \(\mathcal H_A^a\)-measurable,
Lemma~\ref{lem:measurable-arguments}, with these additional arguments,
shows that the conditional distribution determines this term. On \(e^c\)
the tuple vanishes, which gives the second term; all integrands are
nonnegative, so monotone convergence justifies each step even if a term is
infinite. Off \(s_A\) the tuple and the parameters vanish, and the scaling
identity gives \(\varphi((0,q),0)=2^q\varphi((0,q),0)\), hence
\(\varphi((0,q),0)=0\), so there is no contribution outside \(s_A\).
\end{proof}

For a model \(M\) of \(\T\), a small \(C\subseteq M\) and \(a\in(X_C)_+\setminus\{0\}\), the algebra \(\mathcal H_C^a\) and the conditional distributions \(\Lambda_C^a\) are defined as above, with \(\mathscr C_a(M)\) in place of \(\frakA|e_a\).

\begin{lemma}[Conditional distributions under elementary embeddings]\label{lem:conditional-distribution-transport}
Let \(J:M\to N\) and \(j\) be as in Lemma~\ref{lem:support-transport}.
If \(C\subseteq M\) is small and \(a\in(X_C)_+\setminus\{0\}\), then
\(j(\mathcal H_C^a)=\mathcal H_{J(C)}^{Ja}\). For every finite tuple
\(\bar u\in M^n\) and bounded Borel \(L\),
\[
 j\bigl(\Lambda_C^a(\bar u)(L)\bigr)
 =\Lambda_{J(C)}^{Ja}(J\bar u)(L).
\]
In particular, for \(M\preceq\M\), these objects computed in \(M\) and in \(\M\) agree.
\end{lemma}
\begin{proof}
By~\eqref{eq:transport-ratios}, \(j\) sends the exponent and the ratios
\(b/a\), \(b\in C\), to the exponent and the ratios \((Jb)/(Ja)\), so
the image \(j(\mathcal H_C^a)\), which is closed since \(j\) preserves
joins, contains the generators of \(\mathcal H_{J(C)}^{Ja}\). Conversely, the elements \(c\) of \(\mathscr C_a(M)\) with
\(j(c)\in\mathcal H_{J(C)}^{Ja}\) form a closed subalgebra containing
the generators of \(\mathcal H_C^a\). This proves the equality of the
two algebras.

For a Borel set \(D\subseteq\R^n\), put \(g=\Lambda_C^a(\bar u)(1_D)\).
Then \(jg\) is \(\mathcal H_{J(C)}^{Ja}\)-measurable. The map \(j\)
preserves the integrals of simple elements over each \(c\in\mathscr C_a(M)\) and its image \(j(c)\)
by measure preservation, and hence those of bounded elements by uniform
approximation. For every \(c\in\mathcal H_C^a\),
\eqref{eq:conditional-distribution-integrals} and
Lemma~\ref{lem:support-transport} give
\[
 \begin{aligned}
 \int_{j(c)}jg\,d\nu_{Ja}
   &=\int_c g\,d\nu_a\\
   &=\nu_a\bigl(c\wedge\Bvalue{\bar u/a\in D}\bigr)\\
   &=\nu_{Ja}\bigl(j(c)\wedge\Bvalue{(J\bar u)/(Ja)\in D}\bigr).
 \end{aligned}
\]
Since every element of \(\mathcal H_{J(C)}^{Ja}\) has the form \(j(c)\),
these identities determine \(jg\) as
\(\Lambda_{J(C)}^{Ja}(J\bar u)(1_D)\). Linearity and uniform
approximation by simple functions give the assertion for bounded Borel
\(L\).

For the inclusion \(M\preceq\M\), we identify \(c\) with the support
of the same component \(a\chi_c\) in \(\M\), and under this
identification the two computations agree. Both \(a\chi_c\) for \(c\in\mathcal H_C^a\)
and \(a\Lambda_C^a(\bar u)(L)\), extended by zero off \(e_a\), belong
to \(\dcl(C)\subseteq M\) by Theorem~\ref{thm:dcl}.
\end{proof}

\begin{theorem}[Conditional distributions and types in the band generated by the parameters]\label{thm:types-and-conditional-distributions}
Let \(A\subseteq\M\) be any small real parameter set and
\(\bar u,\bar v\in(X_A^{\perp\perp})^n\). Then \(\bar u\equiv_A\bar v\)
if and only if \(\Lambda_A^a(\bar u)=\Lambda_A^a(\bar v)\) for every
nonzero positive \(a\in\dcl(A)\). If \(s_A\ne0\), equality for some
positive \(a\in\dcl(A)\) whose principal band contains both tuples
suffices, and such an \(a\) can be chosen in \(X_A\).
\end{theorem}
\begin{proof}
When \(s_A=0\), both tuples are zero. Otherwise,
Lemma~\ref{lem:principal-band-for-tuple}, applied to the concatenated
tuple, gives a positive element of \(X_A\) whose principal band contains both tuples. If both tuples are zero, any nonzero positive element of
\(X_A\) will do.

If \(\bar u\equiv_A\bar v\), strong homogeneity gives an automorphism
\(\sigma\) over \(A\) taking \(\bar u\) to \(\bar v\). Let \(a\) be a
nonzero positive element of \(\dcl(A)\), put \(C=A\cup\{a\}\), and let
\(j\) be the Boolean automorphism of \(\frakA|e_a\) induced by \(\sigma\)
(Lemma~\ref{lem:support-transport}). Since \(\sigma\) fixes \(C\)
pointwise and \(\frakH_C=\frakH_A\)
(Corollary~\ref{cor:algebras-after-definable-closure}), so that
\(\Lambda_C^a=\Lambda_A^a\), Lemma~\ref{lem:conditional-distribution-transport}
gives, for bounded Borel \(L\),
\[
 j\bigl(\Lambda_A^a(\bar u)(L)\bigr)=\Lambda_A^a(\bar v)(L).
\]
The element \(g=\Lambda_A^a(\bar u)(L)\) lies in
\(L^\infty(\frakH_A|e_a)\), so \(ag\), extended by zero off \(e_a\),
belongs to \(\dcl(A)\) by Theorem~\ref{thm:dcl}, and \(\sigma\) fixes it.
The ratio identity in~\eqref{eq:transport-ratios} gives
\(j(g)=\sigma(ag)/a=g\), so
\(\Lambda_A^a(\bar u)(L)=\Lambda_A^a(\bar v)(L)\) for every \(L\).

Conversely, suppose the distributions are equal for a positive
\(a\in\dcl(A)\) whose principal band contains both tuples. For a lattice
term \(t(\bar x,\bar b)\), apply~\eqref{eq:reconstruction} with \(c=s_A\)
and \(\varphi((z,q),y)=|T_t(z,y)|^q\), where \(T_t\) is given by
Lemma~\ref{lem:term-evaluation}. The integrals on \(e_a\) agree because
the distributions are equal, and the integrals off \(e_a\) depend only on
the parameters, since both tuples vanish there. Off \(s_A\) the tuples and the parameters vanish, and so does the integrand, by the proof of Proposition~\ref{prop:modular-integrals-from-distribution}. Hence all modulars of lattice terms agree, and Lemma~\ref{lem:modular-types} gives
\(\bar u\equiv_A\bar v\).
\end{proof}

For an arbitrary finite tuple \(\bar w\), it follows from
Lemma~\ref{lem:full-type} that \(\tp(\bar w/A)\) is determined by
the conditional distribution of \(P_A\bar w\) over \(A\) on a support
\(e_a\) containing \(\supp(P_A\bar w)\), with \(a\in\dcl(A)\) nonzero
and positive, and the joint type of \(P_A^\perp\bar w\) over the empty set.
When \(P_A\bar w=0\), only the latter type is needed.

The restriction to positive elements of \(\dcl(A)\) in
Theorem~\ref{thm:types-and-conditional-distributions} cannot be dropped,
even at constant exponent.

\begin{example}[A positive element outside definable closure]\label{ex:positive-element-outside-closure}
In an atomless constant-exponent probability lattice, let \(A=\{1\}\),
let \(u,v\) be indicators of complementary halves, and put \(a=1+u\).
Then \(u\equiv_Av\), but under \(\nu_a\) the distributions of \(u/a\) and
\(v/a\) differ, even over the trivial algebra: their nonzero values are
\(1/2\) and \(1\), respectively. Here \(a\notin\dcl(A)\).
\end{example}

\subsection{Changing the positive element}
\label{subsec:change-of-positive-element}

On the common support of two positive elements \(a\) and \(a'\), replacing \(a\) by
\(a'\) multiplies \(\nu_a\) by \(t^p\) and divides the ratio by \(t\),
where \(t=a'/a\); both factors are measurable over the conditioning
algebra.

\begin{proposition}[Change of positive element]\label{prop:change-of-positive-element}
Let \(\bar u\) be a finite tuple, let \(a,a'\) be nonzero positive elements of \(\dcl(A)\), and put
\(d=e_a\wedge e_{a'}\). In \textup{(i)} and \textup{(ii)}, suppose
\(d\ne0\), write \(t=a'/a\) on \(d\), and let \(\mathscr G\) be
\(\frakH_A|d\) or \(\frakH_B|d\) for a small \(B\supseteq A\).
\begin{enumerate}
\item The element \(t\) is \(\frakH_A|d\)-measurable,
\(\Bvalue{t>0}=d\), and
\begin{equation}\label{eq:weight-change}
 d\nu_{a'}=t^p\,d\nu_a\quad\text{on }d.
\end{equation}
For every \(F\in L^\infty(\frakA|d)\),
\(\CE_{\nu_{a'}|d}(F\mid\mathscr G)=\CE_{\nu_a|d}(F\mid\mathscr G)\).
\item For each bounded Borel \(L\), the two conditional distributions are
related on \(d\) by
\begin{equation}\label{eq:change-of-positive-element}
 \Lambda_A^{a'}(\bar u)(L)|d
 =\CE_{\nu_a|d}\bigl(L((\bar u/a)/t)\mid\frakH_A|d\bigr),
\end{equation}
and the right side is determined by \(\Lambda_A^a(\bar u)|d\) and \(t\).
\item If \(\bar u\) lies in the principal band of \(a\), then
\(\Lambda_A^{a'}(\bar u)(L)=L(0)\) on \(e_{a'}\wedge e_a^c\) for every
bounded Borel \(L\).
\end{enumerate}
Assertions \textup{(ii)} and \textup{(iii)} also hold with \(A\)
replaced by \(B\).
\end{proposition}
\begin{proof}
(i) By Theorem~\ref{thm:dcl}, \(t\) is measurable over \(\frakH_A|d\), and
\(\Bvalue{t>0}=d\) because \(a\) and \(a'\) are both nonzero on \(d\).
Equation~\eqref{eq:weight-change} is the identity \((a')^p=t^pa^p\), so
\(\nu_a|d\) and \(\nu_{a'}|d\) have the same null elements and
\(\int_dt^p\,d\nu_a=\nu_{a'}(d)<\infty\). The density \(t^p\) is
\(\mathscr G\)-measurable, since \(\frakH_A|d\subseteq\frakH_B|d\), and
Proposition~\ref{prop:ce-change-transport}(i), applied on \(d\) with
\(g=t^p\), gives the equality of conditional expectations.

(ii) On \(d\), the ratio \(\bar u/a'\) is \((\bar u/a)/t\). Since \(d\)
belongs to both conditioning algebras, conditional expectations restrict
to \(d\), and (i) identifies the expectations under \(\nu_a|d\) and
\(\nu_{a'}|d\), which proves~\eqref{eq:change-of-positive-element}.
Lemma~\ref{lem:measurable-arguments}, with the additional argument \(t\)
and the integrand \(L(z/t)\), shows that the restricted distribution and
\(t\) determine the right side. Over \(B\) the same argument uses (i) with
\(\mathscr G=\frakH_B|d\).

(iii) The tuple vanishes off \(e_a\), so \(L(\bar u/a')=L(0)\) on
\(e_{a'}\wedge e_a^c\). This element belongs to both conditioning algebras
on \(e_{a'}\), since \(e_a\in\frakH_A\), so the conditional expectations
over \(A\) and over \(B\) are also \(L(0)\) there.
\end{proof}

On a triple overlap the factors \(a'/a\) and \(a''/a'\) multiply to
\(a''/a\), so successive changes of positive element agree with the
direct change.

By (i), for nonzero \(e\in\frakH_A\) with \(e\leq e_a\) and
\(c\leq e\), the conditional probability
\(\CE_{\nu_a|e}(\chi_c\mid\frakH_A|e)\) does not depend on the choice of
\(a\) with \(e\leq e_a\), and it commutes with restriction to smaller
nonzero elements of \(\frakH_A\). Conditional probabilities on the band
generated by \(A\) are thus defined without a finite or \(\sigma\)-finite
measure on \(s_A\), which need not exist (Example~\ref{ex:local}).

\subsection{Conditional distributions in definable closure}

\begin{theorem}[The algebra after adjoining a tuple]\label{thm:generation}
Let \(A\) be small, let \(\bar u\) be a finite tuple, let \(a\) be a
nonzero positive element of \(\dcl(A)\), and put \(e=e_a\). Then
\begin{equation}\label{eq:generation}
 \HH_{A\bar u}|e=\frakH_{A\bar u}|e
 =\sigma_e(\frakH_A|e,\ \bar u/a),
\end{equation}
where \(\bar u/a\) is computed on \(e\). This algebra is a closed subalgebra of
\(\frakA|e\). For \(h,g\in\dcl(A\bar u)\), the ratio \(h/a\) is
measurable over it, and so is \(h/g\) on \(e\wedge\Bvalue{g\neq0}\).
\end{theorem}
\begin{proof}
Adjoining \(a\) to \(A\) or to \(A\bar u\) leaves the respective
algebras unchanged by Corollary~\ref{cor:algebras-after-definable-closure},
and with \(a\) in both parameter sets,
Lemma~\ref{lem:restrictions-and-ratio-limits} describes their
restrictions to \(e\) by the exponent and the ratios to \(a\). The new
generators on passing from \(Aa\) to \(Aa\bar u\) are the cuts of
\(\bar u/a\), which gives~\eqref{eq:generation} and, by the same lemma,
closedness.

By Theorem~\ref{thm:dcl}, applied to \(A\bar u\) and the positive element \(a\in\dcl(A\bar u)\), \(h/a\) and \(g/a\) are measurable over \(\frakH_{A\bar u}|e\), and their quotient on
\(e\wedge\Bvalue{g\neq0}\) is \(h/g\).
\end{proof}

By Proposition~\ref{prop:distribution-independence} and
Theorem~\ref{thm:generation}, equality of the conditional distributions of
\(\bar u\) over \(A\) and over \(B\) on \(e_a\) says that, under \(\nu_a\),
the algebras \(\frakH_{A\bar u}|e_a\) and \(\frakH_B|e_a\) are
conditionally independent over \(\frakH_A|e_a\).

\begin{proposition}[Conditional distributions of a tuple and its definable closure]\label{prop:hull-distributions}
Let \(A\subseteq B\) be small real parameter sets, let
\(\bar u\in(X_A^{\perp\perp})^n\), and let \(a\) be a nonzero positive
element of \(\dcl(A)\) whose principal band contains \(\bar u\). The
following conditions are equivalent:
\begin{enumerate}
\item \(\Lambda_B^a(\bar u)=\Lambda_A^a(\bar u)\).
\item Every \(F\in L^\infty(\frakH_{A\bar u}|e_a)\) satisfies
  \(\CE_{\nu_a}(F\mid\frakH_B|e_a)=\CE_{\nu_a}(F\mid\frakH_A|e_a)\).
\item For every nonzero positive \(c\in\dcl(A)\) and every finite tuple
  \(\bar h\) from \(\dcl(A\bar u)\),
  \(\Lambda_B^c(\bar h)=\Lambda_A^c(\bar h)\).
\end{enumerate}
If \(\bar u=0\), condition \textup{(iii)} holds.
\end{proposition}
\begin{proof}
By Lemma~\ref{lem:adjoin-tuple}, if a tuple \(Z\) has the same
conditional distribution over closed subalgebras
\(\mathscr H\subseteq\mathscr D\), then
\begin{equation}\label{eq:generated-expectations}
 \CE(F\mid\mathscr D)=\CE(F\mid\mathscr H)
 \quad\text{for all bounded }F\in
 L^\infty\bigl(\sigma(\mathscr H,Z)\bigr).
\end{equation}

\emph{(i) implies (ii).} Apply~\eqref{eq:generated-expectations} under
\(\nu_a\) with \(Z=\bar u/a\), \(\mathscr H=\frakH_A|e_a\) and
\(\mathscr D=\frakH_B|e_a\); Theorem~\ref{thm:generation} identifies
\(\sigma(\mathscr H,Z)\) with \(\frakH_{A\bar u}|e_a\).

\emph{(ii) implies (i).} For bounded Borel \(L\), \(L(\bar u/a)\) is
\(\frakH_{A\bar u}|e_a\)-measurable.

\emph{(i) implies (iii).} Let \(c\) be a nonzero positive element of
\(\dcl(A)\). We first compare the conditional distributions of \(\bar u\)
on \(e_c\). Put \(d=e_a\wedge e_c\). If \(d\ne0\), set \(t=c/a\) on \(d\);
by Proposition~\ref{prop:change-of-positive-element}(ii), the two
distributions on \(d\) are the conditional expectations of
\(L((\bar u/a)/t)\) under \(\nu_a|d\) onto \(\frakH_A|d\) and onto
\(\frakH_B|d\). This element is bounded and, since \(t\) is
\(\frakH_A|d\)-measurable and \(d\in\frakH_A\), measurable over
\(\frakH_{A\bar u}|d\), so by (ii), restricted to the element \(d\) of both conditioning algebras, the two expectations are equal. On
\(e_c\wedge e_a^c\) both distributions are \(L\mapsto L(0)\), by
Proposition~\ref{prop:change-of-positive-element}(iii). Hence
\(\Lambda_B^c(\bar u)=\Lambda_A^c(\bar u)\).

Now let \(\bar h\) be a finite tuple from \(\dcl(A\bar u)\), and apply
\eqref{eq:generated-expectations} under \(\nu_c\) with \(Z=\bar u/c\) on
\(e_c\), \(\mathscr H=\frakH_A|e_c\) and \(\mathscr D=\frakH_B|e_c\).
By Theorem~\ref{thm:generation}, \(\bar h/c\) is measurable over
\(\sigma(\mathscr H,Z)=\frakH_{A\bar u}|e_c\), so \(L(\bar h/c)\) has the
same conditional expectation onto both algebras for every bounded Borel
\(L\), which is (iii).

\emph{(iii) implies (i).} Take \(c=a\) and \(\bar h=\bar u\).

If \(\bar u=0\), then \(\dcl(A\bar u)=\dcl(A)\), and by
Theorem~\ref{thm:dcl} every ratio \(\bar h/c\) is
\(\frakH_A|e_c\)-measurable, so both conditional expectations of
\(L(\bar h/c)\) equal \(L(\bar h/c)\).
\end{proof}

\section{Relative free products and extensions of types}
\label{sec:extensions}

This section constructs, for small real sets \(A\subseteq B\), the
extension of a type over \(A\) that Section~\ref{sec:nondividing} shows to
be its unique nondividing extension to \(B\).

\subsection{Extensions with a prescribed conditional distribution}

Consider Example~\ref{ex:weighted-bernoulli} at constant exponent, with
\(\nu_a(E)=\tfrac12\Theta(a)\). Put \(u=a\chi_E\), \(A=\{a\}\) and
\(B=\{a,u\}\). Over \(A\) the conditional probability that \(u/a=1\)
is \(1/2\), but over \(B\) it is \(\chi_E\), since \(u\) itself is now a
parameter.

The atoms of \(\mathcal H_B^a\) are \(E\) and \(e_a\setminus E\).
Another component \(v=a\chi_F\) has the original Bernoulli distribution
over \(B\), in which the conditional probability that \(v/a=1\) is
\(1/2\) on both atoms, precisely when \(F\) occupies half of each of
them, that is, when
\[
 \nu_a(F\wedge E)=\nu_a(F\wedge(e_a\setminus E))
   =\tfrac14\Theta(a).
\]
Then \(v\equiv_A u\) by Theorem~\ref{thm:types-and-conditional-distributions},
although \(v\ne u\).

For the variable exponent in~\eqref{eq:weighted-components}, put
\(A=\{a\}\) and \(B=\{a,u\}\). Since the two Bernoulli distributions
over \(A\) agree, \(u\equiv_Av\) by
Theorem~\ref{thm:types-and-conditional-distributions}. Over \(B\),
\[
 \Lambda_B^a(u)(1_{\{1\}})=u/a,\qquad
 \Lambda_B^a(v)(1_{\{1\}})=\tfrac12\chi_d.
\]
Indeed, \(u/a\) is \(\mathcal H_B^a\)-measurable, and \(y\) is
independent of \(\mathcal H_B^a=\sigma_{e_a}(p,u/a)\) under \(\nu_a\).
Thus \(\Lambda_B^a(v)=\Lambda_A^a(u)\). In
Theorem~\ref{thm:prescribed-distribution-extension} we construct such a
copy, by a relative free product, for an arbitrary joint conditional
distribution.

\begin{theorem}[An extension with a prescribed conditional distribution]\label{thm:prescribed-distribution-extension}
Let \(A\subseteq B\subseteq\M\) be small and
\(\bar u\in(X_A^{\perp\perp})^n\). If \(\bar u\ne0\), fix a nonzero
positive \(a\in X_A\) whose principal band contains \(\bar u\).
There is a tuple \(\bar v\) such that
\begin{equation}\label{eq:prescribed-distribution-extension}
 \bar v\equiv_A\bar u,\qquad
 \supp(\bar v)\leq e_a,\qquad
 \Lambda_B^a(\bar v)=\Lambda_A^a(\bar u),
\end{equation}
and on \(e_a\) the algebra generated by \(\mathcal H_A^a\) and
\(\bar v/a\) is conditionally independent of \(\mathcal H_B^a\) over
\(\mathcal H_A^a\). If \(\bar u=0\), take \(\bar v=0\) and omit
the conditions involving \(a\).
\end{theorem}
\begin{proof}
Suppose \(\bar u\ne0\). As in the proof of Theorem~\ref{thm:dcl},
we use two copies of a small model that agree on \(A\). We take the
tuple from the left copy and the parameters in \(B\) from the right.

\emph{The two copies.}
Choose a small \(M\preceq\M\) containing \(B\) and \(\bar u\), and put
\[
 \mathscr H=\mathcal H_A^a,\qquad
 \mathscr D=\mathcal H_B^a,\qquad
 \mathscr C=\mathscr C_a(M).
\]
For \(d\in\mathscr D\), the component \(a\chi_d\) belongs to
\(\dcl(B)\subseteq M\), so \(\mathscr H\subseteq\mathscr D\subseteq
\mathscr C\), and both conditioning algebras are closed by
Corollary~\ref{cor:algebras-after-definable-closure}.

Since \(p|e_a\) is \(\mathscr H\)-measurable,
Proposition~\ref{prop:relative-product} gives elementary embeddings
\(J_L,J_R:M\to N\) with common image \(\alpha\) of \(a\).
They agree on \(A\), since \(b/a\) is \(\mathscr H\)-measurable for
\(b\in A\) and the embeddings agree off the principal band of \(a\).
On \(e_\alpha\) their Boolean embeddings \(i_L,i_R\) give the relative
free product of \((\mathscr C,\nu_a)\) with itself over \(\mathscr H\).

\emph{The distribution of the left tuple over the right parameters.}
Put \(\bar w=J_L\bar u\). By~\eqref{eq:product-model}, \(\bar w\) lies
in the principal band of \(\alpha\) and \(\bar w/\alpha=i_L(\bar u/a)\).
By Lemma~\ref{lem:conditional-distribution-transport} applied to \(J_R\),
\begin{equation}\label{eq:right-algebra}
 \mathcal H_{J_R(B)}^\alpha=i_R\mathscr D.
\end{equation}
Thus we are conditioning \(i_L(\bar u/a)\) on \(i_R\mathscr D\).
For a bounded Borel function \(L\), put \(g=\Lambda_A^a(\bar u)(L)\).
Proposition~\ref{prop:independent-copy} with \(\mathcal H^+=\mathscr D\)
gives
\begin{equation}\label{eq:relative-product-distribution}
 \Lambda_{J_R(B)}^\alpha(\bar w)(L)
 =\CE_{\nu_\alpha}\bigl(L(i_L(\bar u/a))\mid i_R\mathscr D\bigr)
 =i_R g.
\end{equation}

\emph{Returning to the original parameters.}
By Lemma~\ref{lem:return}, a small \(N_*\preceq N\) containing both
copies admits an elementary embedding \(J_*:N_*\to\M\) extending
\(J_R^{-1}\). Put \(\bar v=J_*\bar w\). Since \(J_*J_R\) is the identity
on \(M\), \(J_*J_L\) fixes \(A\) and \(\bar v\equiv_A\bar u\).
Also \(J_*\alpha=a\), so \(\bar v\) lies in the principal band of \(a\)
by~\eqref{eq:transport-ratios}.

Since \(g\) is bounded and \(\mathscr H\)-measurable,
\(ag\in\dcl(A)\subseteq M\), and
\[
 J_*(\alpha\,i_Rg)=J_*J_R(ag)=ag ,
\]
so \(J_*\) carries the ratio \(i_Rg\) back to \(g\). By
Lemma~\ref{lem:conditional-distribution-transport}, the distribution
in~\eqref{eq:relative-product-distribution} is the same in \(N_*\)
as in \(N\), and \(J_*\) sends it to the distribution over \(B\).
This gives \(\Lambda_B^a(\bar v)(L)=g=\Lambda_A^a(\bar u)(L)\).

Finally, \(\bar v\equiv_A\bar u\) gives
\(\Lambda_A^a(\bar v)=\Lambda_A^a(\bar u)\) by
Theorem~\ref{thm:types-and-conditional-distributions}.
Thus \(\bar v/a\) has the same conditional distribution over
\(\mathscr H\) and over \(\mathscr D\), which is equivalent to the
stated conditional independence by Proposition~\ref{prop:distribution-independence}.
\end{proof}

\begin{corollary}[Uniqueness of the type with prescribed conditional distribution]\label{cor:prescribed-distribution-uniqueness}
Let \(A\subseteq B\) be small real parameter sets and let
\(0\ne a\in(X_A)_+\). Two finite tuples of the same length in the principal band of \(a\)
with the same conditional distribution over \(B\) on \(e_a\) have the same type
over \(B\).
In particular the type obtained in Theorem~\ref{thm:prescribed-distribution-extension}
is independent of the choice of \(a\) and of the elementary model
used in its construction.
\end{corollary}
\begin{proof}
Since \(a\in X_B\), the first assertion follows from
Theorem~\ref{thm:types-and-conditional-distributions} over \(B\). Let
\(a\) and \(a'\) be two choices of the positive element in
Theorem~\ref{thm:prescribed-distribution-extension}, and let \(\bar v\) be
the tuple constructed with \(a'\). An automorphism over \(A\) taking
\(\bar u\) to \(\bar v\) fixes \(a\) and \(a'\), so \(\bar v\) lies in both
principal bands, and
Theorem~\ref{thm:types-and-conditional-distributions} gives
\[
 \Lambda_B^{a'}(\bar v)=\Lambda_A^{a'}(\bar u)=\Lambda_A^{a'}(\bar v).
\]
Condition~(iii) of Proposition~\ref{prop:hull-distributions}, with
\(c=a\) and \(\bar h=\bar v\), then gives
\(\Lambda_B^a(\bar v)=\Lambda_A^a(\bar v)=\Lambda_A^a(\bar u)\). Hence
\(\bar v\) also satisfies~\eqref{eq:prescribed-distribution-extension} for
\(a\), and the first assertion shows that the constructions with \(a\) and
\(a'\) give the same type over \(B\); the same assertion compares the
types constructed in different models.
\end{proof}

\subsection{Extensions of arbitrary finite-tuple types}

For an arbitrary tuple \(\bar v\) we apply
Theorem~\ref{thm:prescribed-distribution-extension} to \(P_A\bar v\)
and realize the joint type of \(P_A^\perp\bar v\) over the empty set
in \(X_B^\perp\) (Lemma~\ref{lem:disjoint-copy}).

\begin{definition}[Preserving the band projection and conditional distribution]\label{def:band-and-distribution-extension}
Let \(\pi=\tp(\bar v/A)\), \(A\subseteq B\) small. A \(B\)-type
extending \(\pi\) \emph{preserves the band projection and conditional distribution
over \(A\)} if its realizations \(\bar w\) satisfy
\begin{equation}\label{eq:band-and-distribution-conditions}
 P_B\bar w=P_A\bar w,
 \qquad
 \Lambda_B^a(P_A\bar w)=\Lambda_A^a(P_A\bar v),
\end{equation}
where, for \(P_A\bar v\ne0\), \(a\in(X_A)_+\) has principal band containing
\(P_A\bar v\). If \(P_A\bar v=0\), the second condition is omitted.
\end{definition}

Since \(P_BP_A=P_A\), the first equality says that
\(P_A^\perp\bar w\in(X_B^\perp)^n\). For the second,
\(P_A\bar w\equiv_A P_A\bar v\) by Lemma~\ref{lem:full-type}, so
\(\Lambda_A^a(P_A\bar w)=\Lambda_A^a(P_A\bar v)\) by
Theorem~\ref{thm:types-and-conditional-distributions}, and hence, by
Proposition~\ref{prop:hull-distributions}, the second equality does
not depend on the choice of \(a\). Both conditions depend
only on \(\tp(\bar w/B)\), by invariance under automorphisms over \(B\).

\begin{theorem}[Extensions preserving the band projection and conditional distribution]\label{thm:band-and-distribution-extension}
Every finite-tuple type \(\pi\) over every small real set \(A\) has a
unique extension \(E_A^B(\pi)\) to each small \(B\supseteq A\)
satisfying~\eqref{eq:band-and-distribution-conditions}.
\end{theorem}
\begin{proof}
\emph{Existence.}
Realize \(\pi\) by \(\bar v\), and put \(\bar f=P_A\bar v\) and
\(\bar h=P_A^\perp\bar v\). If \(\bar f\ne0\), choose \(a\) as
in~\eqref{eq:band-and-distribution-conditions};
Theorem~\ref{thm:prescribed-distribution-extension} gives
\(\bar f'\equiv_A\bar f\) in the principal band of \(a\) with the
prescribed conditional distribution over \(B\). If \(\bar f=0\), put
\(\bar f'=0\). Lemma~\ref{lem:disjoint-copy}, applied to \(\bar h\) over a
small model containing \(B\bar f'\), gives \(\bar h'\equiv_\emptyset\bar h\)
disjoint from that model. Put \(\bar w=\bar f'+\bar h'\). Since \(\bar f'\)
lies in the band generated by \(A\) and \(\bar h'\perp X_B^{\perp\perp}\),
\[
 P_A\bar w=P_B\bar w=\bar f',\qquad
 P_A^\perp\bar w=P_B^\perp\bar w=\bar h'.
\]
Lemma~\ref{lem:full-type} gives \(\bar w\equiv_A\bar v\),
and~\eqref{eq:band-and-distribution-conditions} holds.

\emph{Uniqueness.}
Let \(\bar w_1,\bar w_2\) realize two extensions satisfying
\eqref{eq:band-and-distribution-conditions}, so that
\(P_B\bar w_i=P_A\bar w_i\) for \(i=1,2\). If these projections are
nonzero, their common conditional distribution on \(e_a\) determines their
type over \(B\) (Corollary~\ref{cor:prescribed-distribution-uniqueness}),
and if they are zero their types over \(B\) agree trivially. Also
\(P_B^\perp\bar w_i=P_A^\perp\bar w_i\), and the type of
\(P_A^\perp\bar w_i\) over the empty set is determined by \(\pi\), so
Lemma~\ref{lem:full-type}, applied over \(B\), gives equality of the two
extensions.
\end{proof}

\subsection{Coherence and equivariance}
The passage to a global invariant type requires compatibility of
these extensions with restriction and with automorphisms.

\begin{proposition}[Restriction to an intermediate parameter set]\label{prop:coherence}
For small \(A\subseteq B\subseteq C\) and \(\pi\in S_n(A)\),
\begin{equation}\label{eq:coherence}
 E_A^C(\pi)|_B=E_A^B(\pi).
\end{equation}
If small elementary models \(M_1,M_2\) contain \(B\), their extensions defined by~\eqref{eq:band-and-distribution-conditions} restrict to the same type over \(B\).
\end{proposition}
\begin{proof}
Let \(\bar w\models E_A^C(\pi)\). Then \(P_A^\perp\bar w\) lies in
\(X_C^\perp\), hence in \(X_B^\perp\). If \(P_A\bar w\ne0\), choose \(a\)
as in~\eqref{eq:band-and-distribution-conditions}, so that
\(\mathcal H_A^a\subseteq\mathcal H_B^a\subseteq\mathcal H_C^a\). For each
bounded Borel \(L\), the tower rule gives the value of the conditional
distribution over \(B\) as the conditional expectation onto
\(\mathcal H_B^a\) of its value over \(C\), which is already
\(\mathcal H_A^a\)-measurable and is therefore unchanged. Thus the
restriction to \(B\) satisfies~\eqref{eq:band-and-distribution-conditions},
and uniqueness gives~\eqref{eq:coherence}. For the last assertion, take
\(C=M_1\cup M_2\) and restrict twice.
\end{proof}

\begin{proposition}[Equivariance of the extensions]\label{prop:equivariance}
For every \(\sigma\in\Aut(\M)\),
\begin{equation}\label{eq:equivariance}
 \sigma\bigl(E_A^B(\pi)\bigr)
 =E_{\sigma A}^{\sigma B}(\sigma\pi).
\end{equation}
\end{proposition}
\begin{proof}
Let \(\bar w\models E_A^B(\pi)\). By Lemma~\ref{lem:bands}, \(\sigma\)
sends the band generated by \(A\) and its disjoint complement to the
corresponding bands for \(\sigma A\), and likewise for \(B\). When
\(P_A\bar w\ne0\), choose \(a\) as
in~\eqref{eq:band-and-distribution-conditions}.
Lemmas~\ref{lem:support-transport}
and~\ref{lem:conditional-distribution-transport}, applied to the
restriction of \(\sigma\) to a small model containing \(B\) and \(\bar w\),
show that the conditional distributions on \(e_{\sigma a}\) over
\(\sigma A\) and \(\sigma B\) are the images under the induced map on
\(L^0\) of those on \(e_a\) over \(A\) and \(B\). Thus
\(\sigma(E_A^B(\pi))\) satisfies~\eqref{eq:band-and-distribution-conditions}
over \(\sigma A\subseteq\sigma B\) and extends \(\sigma\pi\), and
uniqueness gives~\eqref{eq:equivariance}.
\end{proof}

\section{Invariant extensions and nondividing}
\label{sec:nondividing}

We show that the extension \(E_A^B(\pi)\) of Section~\ref{sec:extensions}
is the unique extension of \(\pi\) to \(B\) that does not divide over \(A\).

\subsection{Global invariant extensions}
\begin{proposition}[A global invariant extension]\label{prop:global}
For every finite-tuple type \(\pi\in S_n(A)\),
\begin{equation}\label{eq:global-extension}
 E_A(\pi)=\bigcup\{E_A^B(\pi): A\subseteq B\subseteq\M, B\text{ small}\}
\end{equation}
is a consistent complete type over \(\M\), and is fixed by
\(\Aut(\M/A)\).
\end{proposition}
\begin{proof}
Since \(\M\) is set-sized, \eqref{eq:global-extension} is a set of
conditions in a fixed finite tuple of bounded sorts. By
Proposition~\ref{prop:coherence}, \(E_A^B(\pi)\) and \(E_A^{B'}(\pi)\) are
restrictions of \(E_A^{B\cup B'}(\pi)\), so every finite set of conditions
in~\eqref{eq:global-extension} belongs to a single \(E_A^B(\pi)\) and is
realized in \(\M\), also jointly with any finite part of the elementary diagram of \(\M\). By compactness, \eqref{eq:global-extension} is
consistent with that diagram. Each formula has finitely many parameters,
and the types \(E_A^B(\pi)\) agree on common restrictions, so
\(E_A(\pi)\) assigns exactly one value to every formula with parameters in
\(\M\) and is complete.

If \(\sigma\) fixes \(A\), then \(\sigma\pi=\pi\), and by Proposition~\ref{prop:equivariance}, \(\sigma\) sends \(E_A^B(\pi)\) to \(E_A^{\sigma B}(\pi)\). As \(B\) runs through the small supersets of
\(A\), so does \(\sigma B\), so \(E_A(\pi)\) is \(A\)-invariant.
\end{proof}

\subsection{Global types and metric imaginaries}
Let \(T\) be a complete continuous theory and \(U\) a set-sized saturated
and strongly homogeneous monster. When types over \(U\) must be realized,
we use a larger monster in which \(U\) is small. A \emph{global} type is a complete type over \(U\).

We use the metric imaginary expansion \(U^{\mathrm{eq}}\) of \cite[Definition~1.1]{Ben18}. Its new sorts are the completions of the quotients of finite or countable products of real sorts by parameter-free definable pseudometrics, and it contains canonical parameters of definable predicates. Elementary embeddings and automorphisms extend uniquely
to these sorts; see also \cite[\S5]{BU10Author} and \cite[\S1]{Stable}.
Dividing and the notation \(\nd\) are as in
Section~\ref{subsec:dividing-stability}, for the theory \(T\) and also for
imaginary parameters.

\subsection{Nonforking and stationarity}
\label{subsec:stable-nonforking}
Assume \(T\) is stable and choose the monster \(U\) so that
\(D=\acl^{\mathrm{eq}}(A)\) is small in \(U^{\mathrm{eq}}\).
A global type over \(U^{\mathrm{eq}}\) is \emph{nonforking over \(A\)}
when it is invariant under automorphisms fixing \(D\) pointwise. The
invariant-type criterion \cite[Lemma~1.3 and Corollary~2.3]{Stable}
gives the equivalent formulation by definability over \(D\), as in
\cite[Definition~8.8]{BU10Author}. A type over a small
set \(B\supseteq A\) is nonforking over \(A\) when it has a global
nonforking extension. Over \(D\) every complete type has a unique
global nonforking extension
\cite[Proposition~8.7 and Corollary~8.9]{BU10Author}.

Since automorphisms over \(A\) may permute the elements of \(D\), invariance over \(A\) is stronger than invariance over \(D\). Real global types are compared with nonforking through their extensions to \(U^{\mathrm{eq}}\), given by Lemma~\ref{lem:imaginary-extension}.

\begin{lemma}[Real global types and imaginaries]\label{lem:imaginary-extension}
A complete global type \(Q\) in real variables has a unique extension
\(Q^{\mathrm{eq}}\) to \(U^{\mathrm{eq}}\). The assignment
\(Q\mapsto Q^{\mathrm{eq}}\) commutes with automorphisms. In particular \(A\)-invariance of \(Q\)
implies \(A\)-invariance of \(Q^{\mathrm{eq}}\).
\end{lemma}
\begin{proof}
A realization of \(Q\) in an elementary extension assigns values to the
imaginary formulas. Two realizations of \(Q\), placed in a homogeneous
monster in which \(U\) is small, are interchanged by an automorphism over
\(U\), which fixes every imaginary coded in \(U\) and, by continuity, every
point of the metric completion of such codes. It therefore fixes
\(U^{\mathrm{eq}}\), so the two evaluations agree and determine a unique
type. Equivariance follows by extending automorphisms to the imaginary
sorts.
\end{proof}

A global type over the real monster \(U\) is nonforking over \(A\) when
its extension to \(U^{\mathrm{eq}}\) is nonforking over \(A\).

\begin{lemma}[Global invariance implies nondividing]\label{lem:invariant-nd}
In any continuous theory, each restriction of a global \(A\)-invariant
complete type to a small parameter set is nondividing over \(A\).
\end{lemma}
\begin{proof}
Let \(Q\) be such a type, let \(A\subseteq B\) be small, and let
\((B_i)\) be an \(A\)-indiscernible sequence of copies of \(B\) in \(U\).
Homogeneity gives \(\sigma_i\in\Aut(U/A)\) taking its first enumeration
to the \(i\)-th, and invariance gives
\[
 \bigcup_i\sigma_i(Q|B)\subseteq Q,
\]
so that union is consistent. A sequence in a larger extension has a small
type over \(B\) and can be transferred to \(U\) by saturation. The same
proof applies in the imaginary sorts to an invariant imaginary type.
\end{proof}

\begin{lemma}[Nonforking and nondividing]\label{lem:nf-nd}
In a stable continuous theory, a complete finite-tuple type over a small
set is nonforking over \(A\) if and only if it is nondividing over \(A\).
Every such type nondividing over \(A\) has a global extension nonforking over \(A\).
\end{lemma}
\begin{proof}
Let \(\pi\) be a complete type over \(B\supseteq A\). In the compact
space of global types over \(U^{\mathrm{eq}}\), the types invariant over
\(D\) form a closed set \(\mathcal I\). Indeed, for every formula
\(\varphi(x,y)\), parameter \(b\) and automorphism \(\sigma\) over
\(D\), the equality of the values of \(\varphi(x,b)\) and
\(\varphi(x,\sigma b)\) is a closed condition on types.

Suppose \(\pi\) does not divide over \(A\). Any finite conjunction of
closed conditions in \(\pi\) is a single closed condition, by taking
the maximum of their nonnegative error terms, and it too does not divide
over \(A\): a witnessing indiscernible sequence of the finitely
many parameters could be enlarged to one of copies of \(B\). Extend
each tuple to a conjugate enumeration of \(B\) over \(A\), then use
Ramsey's theorem and compactness to obtain an indiscernible sequence
preserving the finite types of the original parameter sequence. By
homogeneity we may take the first enumeration to be \(B\), and the
resulting sequence would witness dividing of \(\pi\).

In a stable theory a nondividing closed condition has a global nonforking
extension \cite[Propositions~2.11 and~4.3]{Stable}. Thus the closed
subsets of \(\mathcal I\) specified by the conditions of \(\pi\) have
the finite intersection property, and their intersection gives the
required global extension.

Conversely, if \(\pi\) extends to a member of \(\mathcal I\), no finite
conjunction of its conditions divides over \(A\), by the same criterion
for stable formulas. If an indiscernible sequence witnessed dividing of
\(\pi\), compactness would give an inconsistent finite family of conditions
from the copies of \(\pi\), and taking their conjunction back in the
first copy would give a dividing condition in \(\pi\).
\end{proof}

\begin{theorem}[Stationarity from a global \(A\)-invariant extension]\label{thm:bridge}
Let \(T\) be a stable continuous theory, \(A\) a small real set, and
\(\pi\in S_n(A)\) a type in real variables. Suppose \(\pi\) has an
\(A\)-invariant extension \(Q\) over the real monster \(U\). Then \(Q\)
is the unique nonforking extension of \(\pi\) over \(U\). For every small
real \(B\supseteq A\), \(Q|B\) is the only extension of \(\pi\) to \(B\)
that does not divide over \(A\). Moreover, with
\(D=\acl^{\mathrm{eq}}(A)\), the type \(Q^{\mathrm{eq}}|D\) is the only
extension of \(\pi\) to \(D\).
\end{theorem}
\begin{proof}
By Lemma~\ref{lem:imaginary-extension}, \(Q^{\mathrm{eq}}\) is
\(A\)-invariant, hence \(D\)-invariant, since the pointwise stabilizer
of \(D\) is a subgroup of that of \(A\). Thus \(Q\) is nonforking over
\(A\), and its restrictions do not divide over \(A\) by
Lemma~\ref{lem:invariant-nd}.

Put \(\pi_D=Q^{\mathrm{eq}}|D\). The group \(\Aut(U/A)\) acts transitively
on the complete extensions of \(\pi\) to \(D\), since any two of them have
real realizations in \(U\), and an automorphism over \(A\) sending one
realization to the other preserves \(D\) setwise. The type \(\pi_D\) is
fixed by every automorphism over \(A\), because \(Q^{\mathrm{eq}}\) is
\(A\)-invariant, and a transitive action with a fixed point has a single
point, so \(\pi_D\) is the unique extension of \(\pi\) to \(D\).

Finally, let \(R\) be a nonforking extension of \(\pi\) over
\(U^{\mathrm{eq}}\). Then \(R|D=\pi_D\), so \(R\) and \(Q^{\mathrm{eq}}\)
are global nonforking extensions of \(\pi_D\), and they coincide because
\(\acl^{\mathrm{eq}}(D)=D\). Restricting to \(U\) gives uniqueness of the
nonforking extension over \(U\). If \(q\in S_n(B)\) extends \(\pi\) and
does not divide over \(A\), Lemma~\ref{lem:nf-nd} gives such an \(R\)
extending \(q\), and therefore \(q=Q|B\).
\end{proof}

The hypothesis of invariance over \(A\), rather than over \(\acl^{\mathrm{eq}}(A)\), matters even in a finite stable theory. In a two-element discrete metric structure in the equality language, with no named elements, the unique one-variable type over the empty set has two global extensions, both nonforking and interchanged by the nontrivial automorphism; each is invariant over \(\acl^{\mathrm{eq}}(\emptyset)\), and neither is invariant over the empty set. In the Nakano theory, \(E_A(\pi)\) is invariant over \(A\) for every real finite-tuple type \(\pi\), including algebraic types, so Theorem~\ref{thm:bridge} applies.

\subsection{Nondividing of finite tuples}

\begin{theorem}[Nondividing of finite tuples]\label{thm:finite-nondividing}
Let \(A\subseteq B\) be small real parameter sets in \(\T\), let
\(\bar v\) be a finite tuple and put \(\bar u=P_A\bar v\). Then
\begin{equation}\label{eq:main-finite}
 \bar v\nd_A B\quad\Longleftrightarrow\quad
 P_B\bar v=P_A\bar v
 \quad\text{and}\quad
 \Lambda_B^a(\bar u)=\Lambda_A^a(\bar u),
\end{equation}
where, for \(\bar u\ne0\), \(a\) is any nonzero positive element of
\(\dcl(A)\) whose principal band contains \(\bar u\). Equality of the
conditional distributions for one such \(a\) suffices. When \(\bar u=0\),
the second condition is omitted. For every real finite-tuple type
\(\pi\) over \(A\), the unique nondividing extension to \(B\) is
\(E_A^B(\pi)\).
\end{theorem}
\begin{proof}
For \(\pi=\tp(\bar v/A)\), Theorem~\ref{thm:band-and-distribution-extension}
and Propositions~\ref{prop:coherence}, \ref{prop:equivariance} and
\ref{prop:global} give a complete global \(A\)-invariant extension
\(E_A(\pi)\). Since \(\T\) is stable
(Section~\ref{subsec:dividing-stability}), Theorem~\ref{thm:bridge}
identifies its restriction to \(B\), which is \(E_A^B(\pi)\), as the unique
extension of \(\pi\) to \(B\) that does not divide over \(A\).

If \(\bar u=0\), Definition~\ref{def:band-and-distribution-extension}
gives just the projection equality. Otherwise choose a positive
\(a\in X_A\) whose principal band contains \(\bar u\)
(Lemma~\ref{lem:principal-band-for-tuple}). By the same definition,
\(\bar v\) realizes \(E_A^B(\pi)\) if and only if the two equalities
in~\eqref{eq:main-finite} hold for this \(a\). By
Proposition~\ref{prop:hull-distributions}(iii), with
\(\bar h=\bar u\), equality of the conditional distributions for one
positive \(a\in\dcl(A)\) whose principal band contains \(\bar u\)
implies equality on the support of every nonzero positive element of
\(\dcl(A)\).
\end{proof}

In particular, taking \(a\in X_A\) gives Theorem~\ref{thm:intro-main}.
For the components in~\eqref{eq:weighted-components}, with
\(A=\{a\}\) and \(B=\{a,u\}\), the projections of both \(u\) and \(v\)
are unchanged. By the calculation in Section~\ref{sec:extensions},
\(\tp(v/B)\) does not divide over \(A\), whereas \(\tp(u/B)\) does.

Now take a nonzero \(h\perp a\) (Lemma~\ref{lem:disjoint-copy})
and put \(B'=B\cup\{h\}\). Since \(h/a=0\) on \(e_a\), we have
\(\mathcal H_{B'}^a=\mathcal H_B^a\), so
\(\Lambda_{B'}^a(v)=\Lambda_A^a(v)\). But
\[
 P_A(v+h)=v,\qquad P_{B'}(v+h)=v+h,
\]
and \(\tp(v+h/B')\) divides over \(A\).

Nondividing is the same in the Banach-lattice language. Indeed, the modular is a uniform limit, on the relevant balls, of formulas in that language \cite[Theorem~3.1 and Corollary~3.2]{Ben09}, so equality of complete types, indiscernibility, and consistency of the unions in the definition of dividing are the same in the two languages.

\begin{example}[Disjointness from the band generated by the larger base]\label{ex:disjoint-from-larger-band}
For \(A=\varnothing\), \(P_A=0\) and the criterion of
Theorem~\ref{thm:finite-nondividing} is \(\bar v\perp X_B\). In
particular, the type over \(B\) of a nonzero tuple in the band generated by
\(B\) divides over the empty set, and the nondividing extension of its type
over the empty set has a realization disjoint from \(X_B\).
\end{example}

\section{Arbitrary parameter sets}
\label{sec:sets}

In a stable theory nondividing has finite character
\cite[Theorem~14.12(4)]{BBHU08Author}: \(X\nd_A Z\) if and only if
\(\bar v\nd_A Z\) for every finite tuple \(\bar v\) from \(X\). Nondividing
of small sets therefore reduces to Theorem~\ref{thm:finite-nondividing} for
finite tuples, and adjoining real definable closures on either side
preserves nondividing (Lemma~\ref{lem:ordinary-dcl}).

\begin{lemma}[Nondividing and definable closure]\label{lem:ordinary-dcl}
In a stable continuous theory, nondividing satisfies
\[
 X\nd_A Z
 \quad\Longleftrightarrow\quad
 \dcl(AX)\nd_A\dcl(AZ)
\]
for small real sets.
\end{lemma}
\begin{proof}
Put \(H=\dcl(AX)\) and \(C=\dcl(AZ)\), and enumerate these sets,
retaining the original coordinates of \(X\) and \(Z\). Suppose
\(X\nd_A Z\). Let \((C_i)_{i<\omega}\) be an \(A\)-indiscernible sequence
of copies of \(C\), with \(C_0=C\), let \(Z_i\) be its designated
\(Z\)-coordinates, and let \(\sigma_i\) be automorphisms over \(A\) taking \(C\) to \(C_i\). Then \(C_i=\dcl(AZ_i)\), enumerated as the image of
the enumeration of \(C\).

Nondividing gives a common realization \(X'\), in an elementary extension
if necessary, of the copies of \(\tp(X/AZ)\) over the sets \(AZ_i\). In a
sufficiently homogeneous larger monster there are automorphisms
\(\tau_i\) over \(A\) taking \((X,Z)\) to \((X',Z_i)\). Each \(\tau_i\)
agrees with \(\sigma_i\) on \(C\), since they agree on \(AZ\) and each
element of \(C\) is the unique realization of its type over \(AZ\). All \(\tau_i\) send the enumeration of \(H\) to the same enumeration \(H'\) of
\(\dcl(AX')\), since they agree on \(AX\). Hence \(H'\) realizes the copies
of \(\tp(H/AC)\) over all the sets \(AC_i\), and their union is consistent.
The converse follows from finite character and transitivity
\cite[Theorem~14.12(3)--(4)]{BBHU08Author}, which give monotonicity in the variables and in the parameters.
\end{proof}

\begin{theorem}[Nondividing of small sets]\label{thm:arbitrary-sets}
For arbitrary small real sets \(X,A,Z\) in \(\T\), the relation
\(X\nd_A Z\) holds if and only if every finite tuple \(\bar v\) from
\(\dcl(AX)\), with \(\bar u=P_A\bar v\), satisfies
\begin{equation}\label{eq:set-criterion}
 P_{AZ}\bar v=P_A\bar v
 \quad\text{and}\quad
 \Lambda_{AZ}^a(\bar u)=\Lambda_A^a(\bar u),
\end{equation}
where, if \(\bar u\ne0\), \(a\) is any nonzero positive element of
\(\dcl(A)\) whose principal band contains \(\bar u\). If \(\bar u=0\)
only the projection equality is required. Equivalently, it suffices
to apply the criterion of Theorem~\ref{thm:finite-nondividing} to every
finite tuple from \(X\), over the larger base \(AZ\).
\end{theorem}
\begin{proof}
By Lemma~\ref{lem:ordinary-dcl}, the left side is equivalent to
\(\dcl(AX)\nd_A\dcl(AZ)\), and by finite character this holds if and only if
\(\bar v\nd_A\dcl(AZ)\) for every finite tuple \(\bar v\) from
\(\dcl(AX)\). For each such tuple, Theorem~\ref{thm:finite-nondividing}
equates nondividing with the two conditions of that theorem for
\(A\subseteq\dcl(AZ)\), and since \(\dcl(AZ)\) and \(AZ\) have the same
band and the same algebra \(\frakH_{AZ}\)
(Corollary~\ref{cor:algebras-after-definable-closure}), these are the
conditions~\eqref{eq:set-criterion}. Finite character, applied directly to \(X\nd_A Z\), proves the last
assertion; the positive element is chosen separately for each
finite tuple.
\end{proof}

\begin{corollary}[Nondividing and conditional independence of parameter algebras]\label{cor:symmetric-nondividing}
For small real sets \(X,A,Z\) in \(\T\), \(X\nd_A Z\) if and only if
\begin{enumerate}
\item \(s_{AX}\wedge s_{AZ}=s_A\), and
\item for every nonzero positive \(a\in\dcl(A)\), the algebras
\(\mathcal H_{AX}^a\) and \(\mathcal H_{AZ}^a\) are conditionally
independent over \(\mathcal H_A^a\) under \(\nu_a\).
\end{enumerate}
\end{corollary}
\begin{proof}
For \(x\in X\), the equality \(P_{AZ}x=P_Ax\) says that \(\supp(x)\)
is disjoint from \(s_{AZ}\wedge s_A^c\). Taking the join over \(x\in X\)
gives the equivalence of these equalities with (i).

Suppose \(X\nd_A Z\), and fix \(a\) as in (ii). For
\(d\in\mathcal H_{AX}^a\), the component \(h=a\chi_d\) belongs to
\(\dcl(AX)\) by Theorem~\ref{thm:dcl} and
Corollary~\ref{cor:algebras-after-definable-closure}. Since \(P_Ah=h\),
Theorem~\ref{thm:arbitrary-sets} gives
\(\Lambda_{AZ}^a(h)=\Lambda_A^a(h)\), trivially so if \(h=0\).
Taking the mass at \(1\) gives
\[
 \CE_{\nu_a}(\chi_d\mid\mathcal H_{AZ}^a)
 =\CE_{\nu_a}(\chi_d\mid\mathcal H_A^a).
\]
Approximating by simple functions gives the same equality with
\(U\in L^\infty(\mathcal H_{AX}^a)\) in place of \(\chi_d\).
Multiplying by \(V\in L^\infty(\mathcal H_{AZ}^a)\) and taking the
conditional expectation over \(\mathcal H_A^a\) gives (ii) by the
tower rule.

Conversely, assume (i) and (ii) and let \(\bar x\) be a finite tuple
from \(X\). By (i), \(P_{AZ}\bar x=P_A\bar x=\bar u\), say.
If \(\bar u\ne0\), choose \(a\in(X_A)_+\) whose principal band
contains \(\bar u\). On \(e_a\), \(\bar u/a=\bar x/a\), so
\(\sigma_{e_a}(\mathcal H_A^a,\bar u/a)\subseteq\mathcal H_{AX}^a\).
By (ii) and Proposition~\ref{prop:distribution-independence},
\(\Lambda_{AZ}^a(\bar u)=\Lambda_A^a(\bar u)\).
Thus \(X\nd_A Z\) by Theorem~\ref{thm:arbitrary-sets}.
\end{proof}

For atomless \(L^p\)-lattices, see
\cite[Corollary~4.9, Lemma~4.10 and Theorem~4.12]{BBH11Author}.

\section{Conditional slices and canonical bases}
\label{sec:canonical-bases}

A conditional distribution is determined by its quantiles at rational
levels (Lemma~\ref{lem:quantiles}). Multiplying the quantiles of the ratio
of a vector to a positive element \(a\in\dcl(A)\) by \(a\) gives lattice
vectors, the conditional slices, which do not depend on \(a\). We use lower
quantiles, which increase with the level; the slices of
\cite[Section~5]{BBH11Author} decrease and determine the same
distributions.

\subsection{Conditional slices}

Let \(A\) be a small real set and \(f\in\M\), and put \(u=P_Af\).
When \(u\ne0\), take a positive \(a\in\dcl(A)\) whose principal band
contains \(u\); such an element can be chosen in \(X_A\)
(Lemma~\ref{lem:principal-band-for-tuple}). The conditional distribution
function of \(u/a\) under \(\nu_a\) over \(\mathcal H_A^a\) is
\(F(x)=\Lambda_A^a(u)(1_{(-\infty,x]})\). Write \(Q_t^a\) for the lower
conditional quantile of \(u/a\) at level \(t\)
(Lemma~\ref{lem:quantiles}). The \emph{conditional slice} at \(0<t<1\) is
\begin{equation}\label{eq:conditional-slice}
 S_t(f/A)=aQ_t^a\quad\text{on }e_a,
 \qquad S_t(f/A)=0\quad\text{off }e_a,
\end{equation}
and \(S_t(f/A)=0\) if \(u=0\). In Example~\ref{ex:weighted-bernoulli},
\(F(0)=1-q_E\), and the slice at \(t\) is \(a\chi_{\Bvalue{q_E>1-t}}\) on
\(e_a\), since the quantile is \(1\) exactly where \(F(0)<t\).

\begin{proposition}[Conditional slices are definable vectors]\label{prop:slice-vector}
The vector in \eqref{eq:conditional-slice} belongs to \(\dcl(A)\)
and is independent of the choice of the positive element \(a\). It satisfies
\begin{equation}\label{eq:slice-bounds}
 \Theta(S_t(f/A))\leq\delta_t^{-1}\Theta(P_Af),
 \qquad
 \|S_t(f/A)\|\leq\delta_t^{-1/r}\|P_Af\|.
\end{equation}
\end{proposition}
\begin{proof}
We may assume \(u\ne0\). The quantile \(q_t=Q_t^a\) and the exponent \(p\)
are \(\mathcal H_A^a\)-measurable, so~\eqref{eq:quantile-scaling-moment},
with \(q=p\), gives
\[
 \int_{e_a}|aq_t|^p\,d\mu
 =\int_{e_a}|q_t|^p\,d\nu_a
 \leq\delta_t^{-1}\int_{e_a}|u/a|^p\,d\nu_a
 =\delta_t^{-1}\Theta(u),
\]
and \(aq_t\), extended by zero, is a Nakano vector. The products of \(a\)
with the truncations of \(q_t\) to \([-N,N]\) belong to \(\dcl(A)\) by
Theorem~\ref{thm:dcl} and Corollary~\ref{cor:algebras-after-definable-closure},
and they converge to \(aq_t\) in modular, hence in norm, by dominated
convergence, so \(aq_t\in\dcl(A)\).

Let \(a'\in\dcl(A)_+\) be another positive element whose principal
band contains \(u\), and put \(d=e_a\wedge e_{a'}\), which contains
\(\supp(u)\ne0\). Put \(h=a'/a\) on \(d\). By~\eqref{eq:weight-change},
\(\nu_{a'}|d\) is \(\nu_a|d\) multiplied by the \(\frakH_A|d\)-measurable
density \(h^p\). Since \(d\) belongs to both conditioning algebras,
the distribution functions and their quantiles restrict to \(d\).
By the change of measure in Lemma~\ref{lem:quantiles}, \(Q_t^{a'}|d\)
is the quantile of \((u/a)/h\) under \(\nu_a|d\), which is
\(Q_t^a/h\) by~\eqref{eq:quantile-scaling-moment}.
Hence \(a'Q_t^{a'}=aQ_t^a\) on \(d\). On either exclusive support \(u\)
vanishes, and so does the quantile of its ratio.

For the norm bound, since slices scale with \(u\), we may assume
\(\|u\|=1\), so that \(\Theta(u)\leq1\). Then, by~\eqref{eq:scaling} and the
modular bound,
\(\Theta(\delta_t^{1/r}S_t(f/A))\leq\delta_t\Theta(S_t(f/A))\leq1\), so
\(\|S_t(f/A)\|\leq\delta_t^{-1/r}\).
\end{proof}

The constant \(\delta_t^{-1/r}\) depends only on \(t\) and \(r\), so for
fixed \(t\) the slices of the vectors of a fixed ball lie in one ball sort,
uniformly in the base and the positive element.

\begin{proposition}[Conditional slices under automorphisms]\label{prop:slice-transport}
For \(\sigma\in\Aut(\M)\),
\begin{equation}\label{eq:slice-transport}
 \sigma S_t(f/A)=S_t(\sigma f/\sigma A).
\end{equation}
Slices are unchanged on replacing \(A\) by \(\dcl(A)\), and depend
only on \(\tp(f/A)\).
\end{proposition}
\begin{proof}
Band projections commute with automorphisms by Lemma~\ref{lem:bands}, so
if \(P_Af=0\) both slices in~\eqref{eq:slice-transport} are zero.
Otherwise choose a positive \(a\in X_A\) whose principal band contains
\(P_Af\). Applying Lemma~\ref{lem:support-transport} to \(\sigma\)
and \(\sigma^{-1}\) gives a measure-preserving Boolean isomorphism
\(j:\mathscr C_a(\M)\to\mathscr C_{\sigma a}(\M)\).
By Lemma~\ref{lem:conditional-distribution-transport}, \(j\) carries
the conditional distribution function of \(P_Af/a\) over
\(\mathcal H_A^a\) to that of \(P_{\sigma A}(\sigma f)/\sigma a\) over
\(\mathcal H_{\sigma A}^{\sigma a}\). By~\eqref{eq:lower-quantile},
\(j(Q_t^a)\) is therefore the lower conditional quantile of this
last ratio at level \(t\). The ratio identity in~\eqref{eq:transport-ratios}
gives
\(\sigma(aQ_t^a)=(\sigma a)j(Q_t^a)\), with the products extended by zero
off \(e_a\) and \(e_{\sigma a}\), and independence of the positive element
gives~\eqref{eq:slice-transport}.

By Corollary~\ref{cor:algebras-after-definable-closure}, \(A\) and
\(\dcl(A)\) generate the same band and have the same algebra \(\frakH_A\),
so they have the same slices. If \(f\equiv_A g\), an automorphism over
\(A\) sends \(f\) to \(g\) and fixes \(S_t(f/A)\in\dcl(A)\),
and~\eqref{eq:slice-transport} gives equality of the slices.
\end{proof}

Let \(\mathcal T_n\) be the countable set of lattice terms in \(n\)
variables without parameters, built from zero, addition, multiplication by
rationals, absolute value and the lattice operations. They are positively
homogeneous, vanish at zero, commute with band projections, and include the
coordinates and the rational linear forms. Put
\begin{equation}\label{eq:slice-family}
 \mathcal S_A(\bar v)
 =\{S_t(\tau(\bar v)/A):
       \tau\in\mathcal T_n,\ t\in\mathbb Q\cap(0,1)\};
\end{equation}
by Propositions~\ref{prop:slice-vector} and~\ref{prop:slice-transport},
this countable family lies in \(\dcl(A)\) and depends only on
\(\tp(\bar v/A)\). Let \(\mathcal R_A(\bar v)\) be its subfamily in which
\(\tau\) ranges over the rational linear forms.

\subsection{Slices and nonforking}

Return to the constant-exponent example at the beginning of
Section~\ref{sec:extensions}, with \(u=a\chi_E\) and \(v=a\chi_F\). Over \(A=\{a\}\) both
ratios \(u/a\) and \(v/a\) have the Bernoulli distribution with
parameter \(1/2\). Thus
\[
 S_t(u/A)=S_t(v/A)=
 \begin{cases}
  0 & 0<t\leq 1/2,\\
  a & 1/2<t<1.
 \end{cases}
\]
The join of the supports of the slices of \(u\) is \(e_a\), strictly
larger than the support \(E\) of \(u\).

Over \(B=\{a,u\}\), the ratio \(u/a\) is \(\mathcal H_B^a\)-measurable, so \(S_t(u/B)=u\)
at every level. The conditional distribution of \(v/a\) is unchanged, since \(F\)
occupies half of each of \(E\) and \(e_a\setminus E\), and hence
\(S_t(v/B)=S_t(v/A)\) at every level.

\begin{theorem}[Nonforking and conditional slices]\label{thm:slice-criterion}
Let \(C\subseteq B\) be small real parameter sets and
\(\bar v\in\M^n\). The following conditions are equivalent:
\begin{enumerate}
\item The type \(\tp(\bar v/B)\) does not fork over \(C\).
\item For every \(\tau\in\mathcal T_n\) and rational \(0<t<1\),
      \(S_t(\tau(\bar v)/B)=S_t(\tau(\bar v)/C)\).
\item The family \(\mathcal S_B(\bar v)\) is contained in \(\dcl(C)\).
\end{enumerate}
The same equivalences hold when \(\tau\) in \textup{(ii)} ranges only
over the rational linear forms and \(\mathcal S_B(\bar v)\) in
\textup{(iii)} is replaced by \(\mathcal R_B(\bar v)\).
For \(n=1\), it suffices in the last two conditions to use the
identity term.
\end{theorem}
\begin{proof}
Put \(\bar u=P_B\bar v\). By Theorem~\ref{thm:finite-nondividing}
and Lemma~\ref{lem:nf-nd}, (i) holds if and only if the projection
and its conditional distribution are unchanged on passing from \(C\)
to \(B\). If \(\bar u=0\), then \(P_C\bar v=P_C\bar u=0\), so
(i) holds and all slices are zero.

We may therefore assume \(\bar u\ne0\). Suppose (i) holds and choose
\(a\in(X_C)_+\) whose principal band contains \(\bar u\). For any
\(\tau\in\mathcal T_n\), the band projections commute with \(\tau\)
and \(\tau\) is positively homogeneous, so
\[
 P_B\tau(\bar v)=\tau(\bar u)=P_C\tau(\bar v),\qquad
 \tau(\bar u)/a=\tau(\bar u/a).
\]
The conditional distributions of \(\bar u/a\) over \(\mathcal H_B^a\)
and \(\mathcal H_C^a\) agree. Composing bounded Borel functions with
\(\tau\) shows that the conditional distributions, and hence the
conditional quantiles, of \(\tau(\bar u/a)\) agree as well, and
multiplication by \(a\) gives (ii). By Proposition~\ref{prop:slice-vector}, the slices over \(C\)
belong to \(\dcl(C)\), proving (iii).

Conversely, suppose only that \(\mathcal R_B(\bar v)\subseteq\dcl(C)\).
We compare the projections using the coordinate slices, and the joint
distributions using rational linear forms. In
Example~\ref{ex:joint}, for instance, \(x_1-x_2\) distinguishes two
tuples with identical coordinate distributions.

\emph{Equality of the projections.}
Choose \(a_0\in(X_B)_+\) whose principal band contains \(\bar u\)
(Lemma~\ref{lem:principal-band-for-tuple}). On \(e_{a_0}\) the slice
\(S_t(v_i/B)\) is \(a_0\) times the conditional quantile of \(u_i/a_0\)
over \(\mathcal H_B^{a_0}\), so the slice and the quantile have the same
support. By Lemma~\ref{lem:quantile-support}, the join of these supports
contains \(\supp(\bar u)\). Each coordinate slice belongs to \(\dcl(C)\),
so Theorem~\ref{thm:dcl} gives the other inclusion in
\[
 \supp(\bar u)\ \leq\
 \bigvee_{i=1}^n\ \bigvee_{t\in\mathbb Q\cap(0,1)}\supp S_t(v_i/B)
 \ \leq\ s_C .
\]
Thus \(P_C\bar u=\bar u\). Since \(C\subseteq B\), we have
\(s_C\leq s_B\) and \(P_CP_B=P_C\), so
\begin{equation}\label{eq:slices-recover-support}
 P_C\bar v=P_C(P_B\bar v)=P_C\bar u=\bar u=P_B\bar v.
\end{equation}

\emph{Equality of the conditional distributions.}
Since \(\bar u\) now lies in the band generated by \(C\),
Lemma~\ref{lem:principal-band-for-tuple} gives a positive \(a\in X_C\)
whose principal band contains \(\bar u\). By
Proposition~\ref{prop:slice-vector} the slices over \(B\) can be
computed with this \(a\), so for each rational linear form \(\tau\) and
rational \(0<t<1\) we obtain, on \(e_a\),
\[
 Q_t\bigl(\tau(\bar u/a)\mid\mathcal H_B^a\bigr)
 =\frac{S_t(\tau(\bar v)/B)}{a}.
\]
Both numerator and denominator belong to \(\dcl(C)\), so the ratio is
\(\mathcal H_C^a\)-measurable by Theorem~\ref{thm:dcl}, and
Theorem~\ref{thm:distribution-algebra} gives
\(\Lambda_B^a(\bar u)=\Lambda_C^a(\bar u)\). Together with
\eqref{eq:slices-recover-support} this proves (i).

By Proposition~\ref{prop:slice-vector}, (ii) for rational linear forms
already gives \(\mathcal R_B(\bar v)\subseteq\dcl(C)\). For \(n=1\),
the first step uses only the identity slices, and the one-variable case
of Theorem~\ref{thm:distribution-algebra} shows that they suffice for
the second step as well.
\end{proof}

The first step shows that the projections agree whenever the supports
of the coordinate slices over \(B\) lie below \(s_C\). Conversely, if
the projections agree and are nonzero, the slices can be computed with
a positive element of \(X_C\) whose principal band contains the common
projection, so they vanish off the support of that element, hence off
\(s_C\). If the projection is zero, so are the slices.

\subsection{Real canonical bases}

For a stationary type \(\pi\), let \(\pi^*\) denote its unique
global nonforking extension. Following \cite[Definition~6.1]{BBH11Author},
a real family \(E\) is a \emph{canonical base} for \(\pi\) if
\begin{equation}\label{eq:canonical-stabilizer}
 \sigma\pi^*=\pi^*
 \quad\Longleftrightarrow\quad
 \sigma e=e\text{ for every }e\in E
 \qquad(\sigma\in\Aut(\M)).
\end{equation}
By Theorem~\ref{thm:finite-nondividing}, finite real types over small real
bases are stationary.

\begin{theorem}[Canonical bases from conditional slices]\label{thm:real-canonical-bases}
For \(\pi=\tp(\bar v/A)\), the family
\(\mathcal S_A(\bar v)\) is a countable real canonical base. So is its
subfamily \(\mathcal R_A(\bar v)\), which has the same
definable closure.
For a one-variable type the identity slices
\(\{S_t(v/A):t\in\mathbb Q\cap(0,1)\}\) suffice.
\end{theorem}
\begin{proof}
Put \(A_0=\dcl(A)\) and \(C=\dcl(\mathcal S_A(\bar v))\subseteq A_0\).
Theorem~\ref{thm:slice-criterion} gives \(\bar v\nd_C A_0\). Let \(R\) be
the unique global nonforking extension of \(\tp(\bar v/C)\), so that
\(R|A_0=\tp(\bar v/A_0)\). By Proposition~\ref{prop:global}, \(R\) is
\(C\)-invariant, and every automorphism fixing \(A\) fixes
\(C\subseteq\dcl(A)\), so \(R\) is \(A\)-invariant, and
Theorem~\ref{thm:bridge} identifies \(R\) with \(\pi^*\). Hence an
automorphism fixing all the slices fixes \(C\) pointwise and fixes
\(\pi^*\).

Conversely, suppose \(\sigma\pi^*=\pi^*\). Let \(B=\dcl(A\cup\sigma A)\),
and realize \(\pi^*|B\) by \(\bar w\). Since \(\sigma\pi^*\) is nonforking
over \(\sigma A\) and equals \(\pi^*\), the restriction to \(B\) is
nonforking over both \(A\) and \(\sigma A\), and
Theorem~\ref{thm:slice-criterion}, dependence on the type and
Proposition~\ref{prop:slice-transport} give
\[
 S_t(\tau(\bar v)/A)
 =S_t(\tau(\bar w)/B)
 =S_t(\tau(\sigma\bar v)/\sigma A)
 =\sigma S_t(\tau(\bar v)/A).
\]
Thus \(\sigma\) fixes every slice.

For the subfamily, put \(C'=\dcl(\mathcal R_A(\bar v))\subseteq C\).
By Proposition~\ref{prop:slice-transport}, the slices of rational linear
forms over \(A_0\) are those over \(A\), so the form of
Theorem~\ref{thm:slice-criterion}(iii) for rational linear forms holds for
\(C'\subseteq A_0\), and \(\bar v\nd_{C'}A_0\). The implication from (i)
to (iii) of that theorem then puts \(\mathcal S_A(\bar v)\) in \(C'\), so
\(C'=C\). The one-variable assertion follows from the corresponding clause
of Theorem~\ref{thm:slice-criterion}.
\end{proof}

\begin{corollary}[Least definably closed real nonforking base]\label{cor:minimal-real-base}
Put \(C=\dcl(\mathcal S_A(\bar v))\).
For any small real \(D\subseteq\dcl(A)\),
\[
 \bar v\nd_D\dcl(A)
 \quad\Longleftrightarrow\quad C\subseteq\dcl(D).
\]
In particular, \(C\) is the smallest definably closed real subset of
\(\dcl(A)\) over which the type does not fork.
\end{corollary}
\begin{proof}
By Theorem~\ref{thm:slice-criterion} over \(\dcl(A)\) and
Proposition~\ref{prop:slice-transport}, \(\bar v\nd_D\dcl(A)\) if and only
if the slice family lies in \(\dcl(D)\), and taking the definable closure
of that family gives the equivalence.
\end{proof}

Suppose \(\bar u=P_A\bar v\ne0\). To describe this least base \(C\)
on a single finite measure algebra, we need a positive element of \(C\)
whose principal band contains \(\bar u\). The coordinate slices
\(S_t(v_i/A)\) at rational levels belong to \(C\), and their supports
cover \(\supp(\bar u)\), as in the proof of
Theorem~\ref{thm:slice-criterion}. Enumerate these slices as
\((g_j)_{j\geq1}\), with repetitions allowed, and put
\begin{equation}\label{eq:positive-sum-of-slices}
 b=\sum_{j\geq1}2^{-j}\frac{|g_j|}{1+\|g_j\|}.
\end{equation}
By Lemma~\ref{lem:positive-sum}(i), \(b\in C_+\) and
\(e_b=\bigvee_j\supp(g_j)\).

\begin{proposition}[The least real base on one measure algebra]\label{prop:least-base-one-algebra}
Suppose \(\bar u=P_A\bar v\ne0\), and let \(b\) be given by
\eqref{eq:positive-sum-of-slices}. For any nonzero positive
\(a\in\dcl(A)\) whose principal band contains \(\bar u\), \(e_b\)
is the least element of \(\mathcal H_A^a\)
containing \(\supp(\bar u)\). On \((\frakA|e_b,\nu_b)\), let
\(\mathcal L_b=\mathcal L(\bar u/b\mid\mathcal H_A^b)\) be the closed
subalgebra generated by the conditional distribution of \(\bar u/b\) over
\(\mathcal H_A^b\), and let \(\mathcal G=\sigma_{e_b}(p|e_b,\mathcal L_b)\)
be the algebra generated by the cuts of the exponent and by
\(\mathcal L_b\). Then the base \(C\) of
Corollary~\ref{cor:minimal-real-base} is
\[
 C=\dcl(\mathcal R_A(\bar v))
 =\left\{bh:\ h\in L^0(\mathcal G),\quad
     \int_{e_b}|h|^p\,d\nu_b<\infty\right\},
\]
with each product extended by zero off \(e_b\).
\end{proposition}
\begin{proof}
On \(e_a\), the \(g_j\) are \(a\) times the conditional quantiles
of the coordinates of \(\bar u/a\) over \(\mathcal H_A^a\) at rational
levels. Multiplication by \(a\) preserves their supports on \(e_a\),
so Lemma~\ref{lem:quantile-support} gives the
assertion about \(e_b\). In particular \(b\ne0\).

By Theorem~\ref{thm:real-canonical-bases}, \(C=\dcl(\mathcal R_A(\bar v))\).
The vector \(b\) belongs to the closed sublattice generated by
\(\mathcal R_A(\bar v)\), since each \(g_j\) is a member of this family.
For a rational linear form \(\tau\), the projection
\(P_A\tau(\bar v)=\tau(\bar u)\) lies in the principal band of \(b\).
Computing the slice with \(b\) in~\eqref{eq:conditional-slice} gives
\[
 \frac{S_t(\tau(\bar v)/A)}{b}
   =Q_t\bigl(\tau(\bar u/b)\mid\mathcal H_A^b\bigr)
 \quad\text{on }e_b,
\]
and the slice vanishes off \(e_b\). Hence the supports of the slices in
\(\mathcal R_A(\bar v)\) have join \(e_b\), and their ratios to \(b\)
generate \(\mathcal L_b\) by Definition~\ref{def:distribution-algebra}.
Adjoining the cuts of \(p\) gives
\(\frakH_{\mathcal R_A(\bar v)}|e_b=\mathcal G\) by
Lemma~\ref{lem:restrictions-and-ratio-limits}. Theorem~\ref{thm:dcl}
now gives the stated description of \(C\).
\end{proof}

Let \(\operatorname{Cb}(\pi)\) denote the canonical base of \(\pi\) in
\(\M^{\mathrm{eq}}\), consisting of the canonical parameters of the
definable predicates \(d_{\pi^*}\varphi(\bar y)\), where
\(\varphi(\bar x,\bar y)\) ranges over formulas with \(\bar x\) the
object variables of \(\pi\) and \(\bar y\) the parameter variables. An
automorphism fixes these parameters if and only if it preserves every
definition \(d_{\pi^*}\varphi\), that is, if and only if it fixes
\(\pi^*\), and by Theorem~\ref{thm:real-canonical-bases} the slice family
has the same stabilizer. By the fixed-point characterization of definable
closure in the imaginary expansion,
\begin{equation}\label{eq:canonical-interdefinability}
 \dcl^{\mathrm{eq}}(\operatorname{Cb}(\pi))
 =\dcl^{\mathrm{eq}}(\mathcal S_A(\bar v)).
\end{equation}
Lemma~\ref{lem:imaginary-extension} identifies the stabilizer of the real
global type with that of its extension to \(\M^{\mathrm{eq}}\).

For a model \(M\), each \(S_t(f/M)\) belongs to \(M\)
by Proposition~\ref{prop:slice-vector}. Take the product
\((K,\lambda_K)\times[0,1]^2\) and \(a\) as in
Section~\ref{sec:conditional-distributions}, now allowing \(K\) to be
a singleton. Let
\(M\) consist of the functions of \((q,x)\) alone. This is an
elementary submodel, since the inclusion preserves the modular.
For \(0<\alpha<1\) put \(w_\alpha=a\chi_{\Bvalue{y\leq\alpha}}\).
Under \(\nu_a\) the coordinate \(y\) is uniform and independent of
\(\mathcal H_M^a\), so the conditional mass of \(w_\alpha/a\) at
zero is \(1-\alpha\). For \(0<\varepsilon<t<1\) we obtain
\[
 S_t(w_{1-t}/M)=0,\qquad S_t(w_{1-t+\varepsilon}/M)=a,\qquad
 \Theta(w_{1-t+\varepsilon}-w_{1-t})=\varepsilon.
\]
Thus \(w_{1-t+\varepsilon}\to w_{1-t}\) in norm, but the slices
remain at distance one. In particular, even for a fixed model the map
\(f\mapsto S_t(f/M)\) can be discontinuous, so it cannot be a
coordinate of a uniform canonical base \cite[Lemma~1.7]{Ben12}.

For the same vectors, if \(Q_\alpha\) denotes the lower conditional
quantile of \(w_\alpha/a\) as a function of the level, then
\(\int_0^t Q_\alpha(z)^p\,dz=(t-1+\alpha)^+\), which is continuous
in \(\alpha\).

For fixed \(A\), the slices depend on \(\bar v\) only through
\(P_A\bar v\), and they are all zero if \(P_A\bar v=0\). By
Lemma~\ref{lem:full-type}, \(\tp(\bar v/A)\) is determined by the type of
\(P_A\bar v\) over \(A\) and the type of \(P_A^\perp\bar v\) over the empty set. The latter has a global nonforking extension
fixed by every automorphism, so it contributes no parameters to the
canonical base. For instance, zero and a nonzero vector disjoint from
\(A\) have different types over \(A\) and the same slices. For uniform
canonical bases in \(L^p\)-lattices see \cite[Corollary~3.19]{Ben12}.

\begin{lemma}[Canonical bases for small tuples]\label{lem:small-tuple-cb}
Let \(M\preceq\M\) be small and let
\(\bar v=(v_i)_{i\in I}\) be a small real tuple, with each coordinate
in a specified ball sort. Then
\[
 C=\bigcup_{\substack{F\subseteq I\\F\text{ finite}}}
       \mathcal S_M(\bar v_F)
\]
is a real canonical base for \(\tp(\bar v/M)\), and \(C\subseteq M\).
\end{lemma}
\begin{proof}
By stability, \(\tp(\bar v/M)\) has a global nonforking extension \(q\).
For every finite \(F\), its restriction \(q_F\) is the unique global
nonforking extension of \(\tp(\bar v_F/M)\)
(Theorem~\ref{thm:finite-nondividing}), and since every formula involves
finitely many object variables, these restrictions determine \(q\), which
is therefore unique. Automorphisms act on parameters and fix coordinate
indices, so Theorem~\ref{thm:real-canonical-bases} gives
\[
 \sigma q=q
 \quad\Longleftrightarrow\quad
 \sigma q_F=q_F\text{ for every finite }F
 \quad\Longleftrightarrow\quad
 \sigma c=c\text{ for every }c\in C.
\]
Thus \(C\) is a real canonical base, contained in \(\dcl(M)=M\). By
Lemma~\ref{lem:imaginary-extension}, \(q\) and its extension to
\(\M^{\mathrm{eq}}\) have the same stabilizer, so \(C\) is interdefinable
with the imaginary canonical base of \(\tp(\bar v/M)\).
\end{proof}

\subsection{Definable closure of one positive element}
\label{subsec:exponent-bases}

For a single positive parameter \(a\), the ratio \(a/a\) is constant on
\(e_a\), so \(\mathcal H_{\{a\}}^a=\sigma_{e_a}(p)\), and by
Theorem~\ref{thm:dcl} every vector definable over \(a\) is \(a\) times a
function of \(p\).

Fix a nonzero positive element \(a\), put \(e=e_a\), and let
\[
 \lambda_a=p_*\nu_a,\qquad
 \lambda_a(E)=\int_{e\wedge\Bvalue{p\in E}}a^p\,d\mu
 \quad(E\subseteq K\text{ Borel}),
\]
a finite Borel measure of mass \(\Theta(a)\). We use its completion and
identify sets and functions modulo \(\lambda_a\)-null sets. Write
\(q:K\to K\) for the identity function.

\begin{proposition}[Definable closure of a positive element]
\label{prop:positive-generator}
The map
\[
 J_a:L^{q(\cdot)}(K,\lambda_a)\longrightarrow\M,\qquad
 J_ah=a\,h(p),
\]
extended by zero off \(e\), is a modular-preserving lattice isometry
onto \(D=\dcl(a)\). Moreover, \(D\preceq\M\) if and only if
\(\lambda_a\) is atomless and its topological support is \(K\).
In that case \(D\) is the least elementary submodel containing \(a\).
\end{proposition}
\begin{proof}
By Lemma~\ref{lem:restrictions-and-ratio-limits},
\(\frakH_{\{a\}}|e=\sigma_e(p)\), so by Theorem~\ref{thm:dcl} a vector
belongs to \(D\) if and only if it lies in the principal band of \(a\) and
its ratio to \(a\) is \(\sigma_e(p)\)-measurable. Every such ratio is
\(h(p)\) for a Borel function \(h\), since its simple approximants are, and
the identity
\[
 \Theta(a\,h(p))
 =\int_e |h(p)|^p\,d\nu_a
 =\int_K |h(t)|^t\,d\lambda_a(t)
\]
shows that \(h\) and \(a\,h(p)\) have finite modular simultaneously, with
the same modular. Applied to multiples, it gives equality of the Luxemburg
norms, and pointwise operations give the lattice isomorphism.

In this description of \(D\), atomlessness is precisely atomlessness of
\(\lambda_a\), and the essential range of \(q\) is the topological
support of \(\lambda_a\). Thus the two conditions are equivalent to
\(D\models\T\) by \cite[Facts~2.5--2.7]{Ben09}. When they hold, the inclusion of \(D\) in \(\M\)
preserves the modular and is elementary by quantifier elimination;
conversely, an elementary submodel satisfies them. Every elementary
submodel containing \(a\) contains \(\dcl(a)\).
\end{proof}

The measure \(\lambda_a\) has an atom at every value that \(p\) takes on a nonzero element below \(e\), since \(\nu_a\) is equivalent to \(\mu|e\).

For measurable \(E\subseteq K\), let \(a_E=a\chi_{\Bvalue{p\in E}}\)
and \(D_E=\dcl(a_E)\), using a Borel representative of \(E\); if
\(\lambda_a(E)=0\), these are \(0\) and \(\{0\}\). Given
\(\bar f\in\M^n\), put \(\bar u=P_a\bar f\) and
\(h=\Lambda_{\{a\}}^a(\bar u)(1_{\R^n\setminus\{0\}})\), and define
\(E_{\bar f}\subseteq K\), modulo \(\lambda_a\)-null sets, by
\begin{equation}\label{eq:E-f}
 e\wedge\Bvalue{p\in E_{\bar f}}=\Bvalue{h>0}
 \quad\text{in }\frakA|e ;
\end{equation}
such a set exists because the right side belongs to \(\sigma_e(p)\). Since
\(h\) is the conditional probability of \(\supp(\bar u)\) given
\(\sigma_e(p)\) under \(\nu_a\), Lemma~\ref{lem:quantile-support} shows that
\(\Bvalue{h>0}\) is the least element of \(\sigma_e(p)\) containing
\(\supp(\bar u)\). If \(\bar u=0\), then \(h=0\) and
\(E_{\bar f}=\varnothing\).

\begin{proposition}[Canonical bases over a positive element]
\label{prop:positive-base-regions}
The map \(E\mapsto D_E\) is an order isomorphism from the measure
algebra of \((K,\lambda_a)\) onto the real definably closed subsets
of \(D=\dcl(a)\), ordered by inclusion. For every finite tuple
\(\bar f\),
\begin{equation}\label{eq:positive-base-closure}
 \dcl(\mathcal S_{\{a\}}(\bar f))=D_{E_{\bar f}}.
\end{equation}
In particular, \(\operatorname{Cb}(\tp(\bar f/\{a\}))\) is interdefinable
with \(a_{E_{\bar f}}\), and for every measurable \(F\subseteq K\),
\begin{equation}\label{eq:positive-base-nonforking}
 \bar f\nd_{D_F}D
 \quad\Longleftrightarrow\quad
 \lambda_a(E_{\bar f}\setminus F)=0.
\end{equation}
\end{proposition}
\begin{proof}
Proposition~\ref{prop:positive-generator}, together with the zero
case, gives
\begin{equation}\label{eq:positive-base-band}
 D_E=\{a\,h(p)\in D:h=0\text{ a.e.\ on }K\setminus E\},
\end{equation}
so \(D_E\subseteq D_F\) if and only if \(\lambda_a(E\setminus F)=0\).

Let \(C=\dcl(C)\subseteq D\) be nonzero; it is a norm-closed vector
sublattice contained in the principal band of \(a\).
Lemma~\ref{lem:positive-sum}(ii), with \(Y=S=C\) and \(w=a\), gives
countably many \(c_j\in C\) whose supports have the same join as the
supports of all elements of \(C\), and by Lemma~\ref{lem:positive-sum}(i)
the positive sum
\[
 b=\sum_{j\geq1}2^{-j}\frac{|c_j|}{1+\|c_j\|}\in C
\]
has this join as its support. Write \(b=a\,g(p)\) with \(g\geq0\), and put
\(E=\{g>0\}\). On \(e_b\), \(a_E/b=1/g(p)\), so
Theorem~\ref{thm:dcl} gives \(a_E\in\dcl(b)\subseteq C\), and hence
\(D_E\subseteq C\). Every vector in \(C\) lies in the principal band of
\(b\), so~\eqref{eq:positive-base-band} gives the reverse inclusion. For
\(C=\{0\}\), take \(E=\varnothing\). This proves the order isomorphism.

For the slices, recall that \(h\) is the conditional probability of
\(\supp(\bar u)\) under \(\nu_a\) given \(\sigma_e(p)\). On the element
\(c=\Bvalue{h=0}\) of that algebra,
\(\nu_a(c\wedge\supp(\bar u))=\int_c h\,d\nu_a=0\), so \(\bar u\) and every
lattice term in its coordinates vanish on \(c\). The conditional distribution of each term ratio is therefore the point mass at zero on \(c\), and all the slices vanish there. Conversely, Lemma~\ref{lem:quantile-support},
under \(\nu_a\) over \(\sigma_e(p)\), shows that the supports of the
coordinate slices at rational levels have join \(\Bvalue{h>0}\). Hence the
supports of all the slices have join \(e\wedge\Bvalue{p\in E_{\bar f}}\),
and the order isomorphism identifies the definable closure of the slice
family with \(D_{E_{\bar f}}\).
Equation~\eqref{eq:canonical-interdefinability} gives the assertion
about canonical bases, and Corollary~\ref{cor:minimal-real-base}
gives~\eqref{eq:positive-base-nonforking}.
\end{proof}

Thus these definably closed subsets form a complete Boolean algebra:
intersection gives meet, definable closure of a union gives join, and
relative complement sends \(D_E\) to \(D_{K\setminus E}\). The
classification is up to interdefinability: different conditional
distributions can have the same set \(E_{\bar f}\).

For the components in~\eqref{eq:weighted-components}, put \(A=\{a\}\)
and \(B=\{a,u\}\). The mass at \(1\) of \(u/a\) over \(A\) and
of \(v/a\) over \(B\) is \(\tfrac12\chi_d\) in both cases
(Section~\ref{sec:extensions}), so
\[
 S_{3/4}(u/A)=S_{3/4}(v/B)=c,\qquad S_{3/4}(u/B)=u.
\]
The least base for \(\tp(u/A)\) is \(\dcl(c)\). Replacing
\(1/\sqrt{2}\) in the definition of \(u\) by \(0<\alpha<1\)
gives conditional mass \(\alpha^2\chi_d\) at \(1\), so the types
are pairwise distinct and all have this same least base.

\begin{example}[An atomless model generated by one positive element]
\label{ex:diffuse-positive-base}
Suppose \(r<s\). This time let \(\lambda\) be normalized Lebesgue
measure on \(K\), so that the exponent distribution itself is atomless. Consider
\[
 M_0=L^{q(\cdot)}(K,\lambda),\qquad
 N=L^{p(\cdot)}(K\times[0,1],\lambda\otimes m),
 \qquad q(t)=t,\quad p(t,z)=t,
\]
where \(m\) is Lebesgue measure. Both are models of \(\T\), and the
inclusion sending \(h(t)\) to the same function on the product is
elementary. Embed \(N\) elementarily in \(\M\), and let \(a=1\in M_0\);
Proposition~\ref{prop:positive-generator} gives \(\dcl(a)=M_0\).

For measurable \(E\subseteq K\) with \(\lambda(E)>0\), put
\[
 f_E=\chi_{c_E},\qquad c_E=[E\times[0,1/2]].
\]
Its conditional distribution over \(\{a\}\), equivalently over \(M_0\),
sends \(L\) to \(\tfrac12(L(0)+L(1))\) on \(\Bvalue{p\in E}\) and to
\(L(0)\) on the complementary element. Hence \(S_{3/4}(f_E/\{a\})=a_E\),
and Proposition~\ref{prop:positive-base-regions} identifies \(D_E\) as its
least real definably closed nonforking base.

The type is nonalgebraic. Adjoining countably many independent
\([0,1]\)-coordinates gives an elementary extension containing copies
\(f_{E,j}\) with the same conditional distribution over \(M_0\), and for
\(i\ne j\),
\[
 \Theta(f_{E,i}-f_{E,j})=\frac{\lambda(E)}2,\qquad
 \|f_{E,i}-f_{E,j}\|\geq
       \left(\frac{\lambda(E)}2\right)^{1/r}>0,
\]
where the norm estimate follows from~\eqref{eq:scaling}, since the
differences have norm at most one. These uniformly separated realizations
rule out compactness of the set of realizations, so the type is not algebraic.

Taking \(E=K\) gives a nonalgebraic one-variable type over a single
positive element whose least real definably closed nonforking base is the atomless elementary model \(M_0\). As \(E\) varies, these bases form
an atomless Boolean algebra isomorphic to the measure algebra of
\((K,\lambda)\), with the zero type corresponding to the null element. A
proper \(D_E\) is an elementary model of \(\T\) if and only if
\(\lambda|E\) has full topological support.
\end{example}

For constant exponent \(p_0\), the measure \(\lambda_a\) is
\(\Theta(a)\delta_{p_0}\), so \(\dcl(a)=\R a\), as also follows from
\cite[Fact~3.11]{BBH11Author}, and the only real definably closed subsets
of \(\dcl(a)\), hence the only possible definable closures of least
nonforking bases, are \(\{0\}\) and \(\R a\). In the constant-exponent
theory two vectors can already definably generate an atomless model, for
example \(1\) and \(t\) in \(L^{p_0}([0,1])\).

\section{Elimination of imaginaries}
\label{sec:imaginaries}

We use the metric imaginary expansion of Section~\ref{sec:nondividing},
which includes the completions of quotients by definable pseudometrics on
countable products of real ball sorts. For an imaginary \(e\), a real
family \(C\), of any small cardinality, is a \emph{weak code} if
\begin{equation}\label{eq:weak-code}
 C\subseteq\acl^{\mathrm{eq}}(e),
 \qquad e\in\dcl^{\mathrm{eq}}(C),
\end{equation}
with algebraicity as in \cite[Definitions~1.3 and~1.5]{Ben18}. The theory has \emph{weak
elimination of metric imaginaries} if every imaginary has a weak code, and
\emph{full elimination} if every imaginary has a code \(C\) with
\(C\subseteq\dcl^{\mathrm{eq}}(e)\).

\subsection{Weak elimination}

\begin{theorem}[Weak elimination of metric imaginaries]\label{thm:weak-ei}
For every model \(M\models\T\) and every \(e\in M^{\mathrm{eq}}\),
there is a real family \(C\subseteq M\) satisfying
\eqref{eq:weak-code}. Thus \(\T\) has weak elimination of metric
imaginaries.
\end{theorem}
\begin{proof}
The theory \(\T\) is stable, also when \(r=1\). We follow the proof of
Ben Yaacov's criterion \cite[Fact~1.6]{Ben18}, which needs canonical bases
only for types of small real tuples over models. The imaginary \(e\) lies
in the metric imaginary expansion of a separable elementary submodel of
\(M\), so we may assume that \(M\) is small and \(M\preceq\M\). By
extension for nonforking in the stable theory of \(\M^{\mathrm{eq}}\),
choose a small \(M_1\preceq\M\), with an enumeration realizing the type of
an enumeration of \(M\) over \(e\), such that
\(\tp(M_1/M^{\mathrm{eq}})\) does not fork
over \(e\). Let \(Q\) be the global nonforking extension of
\(\tp(M_1/M)\) in this enumeration, and let \(C\subseteq M\) be the
real canonical base given by Lemma~\ref{lem:small-tuple-cb}.
As in Lemma~\ref{lem:imaginary-extension}, the type over \(M\)
determines the type over \(M^{\mathrm{eq}}\), so \(Q^{\mathrm{eq}}\)
extends
\(\tp(M_1/M^{\mathrm{eq}})\). By transitivity it does not fork over
\(e\), so it is invariant over \(\acl^{\mathrm{eq}}(e)\).
Every automorphism fixing this set pointwise therefore fixes \(Q\)
and hence each member of \(C\), so \(C\subseteq\acl^{\mathrm{eq}}(e)\).

An automorphism over \(e\) taking \(M\) to \(M_1\) gives
\(e\in M_1^{\mathrm{eq}}\). Let \(\delta\) be the pseudometric defining
the sort of \(e\), and choose tuples \(\bar b^j\) from \(M_1\) whose
quotient images satisfy \(d_\delta([\bar b^j]_\delta,e)\leq 2^{-j}\)
for \(j\geq1\). Write \(\bar x^j\) for the corresponding coordinates
of the enumeration. Since \(e\in M^{\mathrm{eq}}\), the conditions
\[
 d_\delta([\bar x^j]_\delta,e)\leq 2^{-j}\qquad(j\geq1)
\]
belong to \(Q^{\mathrm{eq}}\). For countable products the distance
predicate is a uniform limit of predicates in finitely many coordinates.

If \(\sigma\) fixes \(C\) pointwise, it fixes \(Q\) by
Lemma~\ref{lem:small-tuple-cb}, and hence \(Q^{\mathrm{eq}}\) by
Lemma~\ref{lem:imaginary-extension}. Thus the same conditions with
\(\sigma e\) in place of \(e\) belong to \(Q^{\mathrm{eq}}\).
Realizing this type in a larger monster gives
\(d_\delta(e,\sigma e)\leq 2^{1-j}\) for every \(j\), so \(\sigma e=e\)
and \(e\in\dcl^{\mathrm{eq}}(C)\).
\end{proof}

\subsection{An unordered pair of complementary components}

The unordered-pair sort is defined on the unit ball \(B\) with the metric
\(d(x,y)=\frac12\|x-y\|\), and \(B^2\) has the maximum metric
\(d_\infty\). The parameter-free definable pseudometric
\begin{equation}\label{eq:unordered-pair-metric}
 \delta(x,y)=\min_{\pi\in S_2}d_\infty(x,\pi y)
\end{equation}
identifies exactly a pair and its coordinate transposition. Indeed, the
coordinate permutations act isometrically, and if \(\pi,\rho\) attain the
minima for \((x,y)\) and \((y,z)\), then
\[
 \delta(x,z)\leq d_\infty(x,\pi\rho z)
 \leq d_\infty(x,\pi y)+d_\infty(y,\rho z)
 =\delta(x,y)+\delta(y,z);
\]
symmetry follows by replacing each permutation by its inverse, and the
identity permutation gives \(\delta(x,x)=0\). The completed quotient
is a metric imaginary sort, and we write \(\{u,v\}\) for the image of
\((u,v)\) in it.

\begin{proposition}[Failure of full elimination]\label{prop:no-full-ei}
There are disjoint nonzero positive elements \(u,v\) in the unit
ball, with \(a=u+v\) also in that ball, such that
\(e=\{u,v\}\) satisfies
\begin{equation}\label{eq:no-real-code}
 \dcl^{\mathrm{eq}}(e)\cap\M=\dcl(a),
 \qquad e\notin\dcl^{\mathrm{eq}}(a).
\end{equation}
Consequently \(\T\) fails full elimination of metric imaginaries,
even with infinite real codes allowed. Full elimination also fails after \(a\) is named. Each of \(u,v\) has exactly
two conjugates over \(e\), so \((u,v)\) is a finite weak code.
\end{proposition}
\begin{proof}
Take the probability \(\lambda_K=\sum_{j\geq1}2^{-j}\delta_{q_j}\)
of Section~\ref{sec:conditional-distributions}, where \((q_j)\) is dense
in \(K\). This includes the unit point mass when \(K\) is a singleton.
Let \(b\) assign
mass \(1/2\) to each point of \(\{0,1\}\), and let \(m\) be Lebesgue
measure on \([0,1]\). On the product space
\[
 (\Omega,\mu)=(K,\lambda_K)\times(\{0,1\},b)^2\times([0,1],m),
 \qquad p(q,i,j,t)=q,
\]
which is atomless because of the last factor, \(p\) has essential range
\(K\), so \(M=L^{p(\cdot)}(\Omega,\mu)\) is a model of \(\T\), and we place
an elementary copy of it in \(\M\). In its measure algebra put
\(E=[\{i=1\}]\) and \(F=[\{j=1\}]\), and let
\[
 a=\chi_1,\qquad u=\chi_E,\qquad v=\chi_{E^c},\qquad w=\chi_F,
\]
where \(1\) is the top element. Since \(\Theta(a)=1\), the vector \(a\)
has norm one, and \(u,v,w,a-w\) lie in the order interval \([0,a]\).

The transformations
\[
 (q,i,j,t)\longmapsto(q,1-i,j,t),
 \qquad
 (q,i,j,t)\longmapsto(q,j,i,t)
\]
preserve the measure and the exponent, so their pullbacks are
automorphisms of \(M\); they extend to automorphisms \(\tau,\rho\) of the
monster with
\[
 \tau u=v,\quad \tau v=u,\quad \tau a=a;
 \qquad
 \rho a=a,\quad \rho u=w,\quad \rho v=a-w.
\]

In the measure algebra of \(M\),
Lemma~\ref{lem:restrictions-and-ratio-limits} gives
\(\frakH_{\{a\}}=\sigma(p)\) and \(\frakH_{\{u,v\}}=\sigma(p,\chi_E)\), so
Theorem~\ref{thm:dcl} gives
\begin{equation}\label{eq:unordered-pair-dcl}
 \begin{aligned}
 \dcl(a)&=\{\gamma(p)a\in M:\gamma\text{ measurable}\},\\
 \dcl(u,v)&=\{\alpha(p)u+\beta(p)v\in M:
                         \alpha,\beta\text{ measurable}\}.
 \end{aligned}
\end{equation}
These are also the definable closures in \(\M\), since the definable
closure of parameters from an elementary submodel lies in that submodel,
and the embedding of \(M\) preserves the exponent and the ratios
(Lemma~\ref{lem:support-transport}).

Let \(G_e\) be the stabilizer of \(e\). An automorphism belongs to
\(G_e\) if and only if it fixes the ordered pair \((u,v)\) or interchanges
its coordinates, so it fixes \(a\), and
\(\dcl(a)\subseteq\dcl^{\mathrm{eq}}(e)\cap\M\). Conversely, a real vector
\(h\) fixed by \(G_e\) is fixed by the pointwise stabilizer of \(u\) and
\(v\), so it has the second form in~\eqref{eq:unordered-pair-dcl}. The
automorphism \(\tau\in G_e\) interchanges its two coefficients, and since
each value of \(i\) has conditional probability \(1/2\) at every \(q\),
the equality \(\tau h=h\) forces \(\alpha=\beta\) almost everywhere for
\(\lambda_K\). Hence \(h\in\dcl(a)\), which proves the first equality
in~\eqref{eq:no-real-code}.

The automorphism \(\rho\) fixes \(a\) and sends \(e\) to \(\{w,a-w\}\).
Each of \(E\mathbin{\triangle}F\) and \(E\mathbin{\triangle}F^c\) has
measure \(1/2\), so \(w\) is neither \(u\) nor \(v\), the two unordered
pairs have positive distance in~\eqref{eq:unordered-pair-metric}, and
their images in the completion are distinct. Thus \(\rho\) moves \(e\),
which proves the second assertion in~\eqref{eq:no-real-code}.

If a real family \(C\), of any cardinality, were interdefinable with
\(e\), every member of \(C\) would belong to \(\dcl(a)\), and transitivity
would give \(e\in\dcl^{\mathrm{eq}}(a)\), a contradiction. Since
\(a\in\dcl^{\mathrm{eq}}(e)\), naming \(a\) preserves the obstruction.

Finally, the orbit of \(u\) or of \(v\) over \(e\) is contained in
\(\{u,v\}\), and \(\tau\) interchanges them, so both are algebraic over
\(e\), and the quotient map gives \(e\in\dcl^{\mathrm{eq}}(u,v)\). This
proves the assertion about weak codes.
\end{proof}

The distinction
between weak and full elimination in constant-exponent \(L^p\)-lattices is
noted in \cite[Introduction]{Ben12}; Proposition~\ref{prop:no-full-ei}
gives an explicit witness for every exponent interval considered here.

\appendix
\section{Borel evaluation and reconstruction of types}
\label{sec:borel-evaluation}

We give the details of the Boolean calculus used in Section~\ref{sec:nakano-measure-algebras},
then recover types from modulars and identify the models obtained from
localizable measure algebras.

\subsection{\texorpdfstring{Borel evaluation and induced maps on \(L^0\)}{Borel evaluation and induced maps on L0}}

\begin{lemma}[Joint Borel values and evaluation]\label{lem:joint-borel-values}
Let \((\mathfrak C,\nu)\) be a measure algebra. For each
\(\bar f\in L^0(\mathfrak C)^n\) there is a unique \(\sigma\)-complete
Boolean homomorphism
\(\beta_{\bar f}:\mathcal B(\R^n)\to\mathfrak C\)
whose value on a rational open box is the meet of the corresponding
one-variable Borel values. We write \(\Bvalue{\bar f\in E}\) for
\(\beta_{\bar f}(E)\). If \(Y\subseteq\R^n\) is Borel,
\(\beta_{\bar f}(Y)=1\), and \(h:Y\to\R\) is Borel, there is a
unique element \(h(\bar f)\) of \(L^0(\mathfrak C)\) whose Boolean
value at a Borel set \(D\subseteq\R\) is \(\beta_{\bar f}(h^{-1}D)\).
These evaluations commute with composition. The same assertions hold
for countable tuples, with boxes restricting only finitely many coordinates.
\end{lemma}
\begin{proof}
Start with the half-spaces \(x_i>q\), \(q\) rational, assigning them
\(\Bvalue{f_i>q}\). In a Borel expression interpret complements by
Boolean complements and countable unions by joins. We show that any
expression for the empty set has value zero.

Suppose its value is \(d\ne0\). Starting at \(d\), construct a decreasing
sequence of nonzero elements. There are only countably many subexpressions
and coordinate cuts. For each of their values \(b\), require a term of the
sequence to lie below \(b\) or below \(b^c\). For every join
\(b=\bigvee_j b_j\) used in the expression, require a term to lie below
\(b^c\) or below some \(b_j\). Include also the joins
\[
 \Bvalue{f_i>q}=\bigvee_{u\in\mathbb Q,\,u>q}\Bvalue{f_i>u},
 \qquad
 1=\bigvee_q\Bvalue{f_i>q}=\bigvee_q\Bvalue{f_i>q}^c .
\]
Meet these requirements in turn. If the current element meets a join
nontrivially, it meets some summand nontrivially, so we can pass to that
intersection. Otherwise it already lies below the complement.

Call a value true if some term lies below it. The decisions persist
under refinement and respect all the indicated complements and joins.
For each \(i\) the true cuts give a nonempty proper initial segment of
\(\mathbb Q\) without a greatest member. Its supremum \(x_i\) satisfies
\(x_i>q\) exactly for the true cuts. Induction on subexpressions now
puts \((x_i)_i\) in the empty set. Thus expressions for the same set
agree by applying the result to their symmetric difference. This defines
the homomorphism, unique since the half-spaces generate the Borel sets.

The rational cuts \(\beta_{\bar f}(h^{-1}((q,\infty)))\) satisfy the
conditions of Section~\ref{subsec:algebra-nakano}, because
\(\beta_{\bar f}\) preserves countable operations and \(\beta_{\bar f}(Y)=1\). They define \(h(\bar f)\), whose Borel values are
as stated by uniqueness of the one-variable Borel evaluation. For Borel
\(F:Y\to Z\) and \(G:Z\to\R\), both \(G(F(\bar f))\) and
\((G\circ F)(\bar f)\) have the cut \(\beta_{\bar f}(F^{-1}G^{-1}D)\) at
\(D\), which proves composition and shows that extending a function off a
Borel subspace has no effect.
\end{proof}

\begin{lemma}[\texorpdfstring{Maps of \(L^0\) induced by Boolean homomorphisms}{Maps of L0 induced by Boolean homomorphisms}]\label{lem:boolean-transport}
Let \(j:\mathfrak C\to\mathfrak D\) be an order-continuous Boolean
homomorphism preserving the top elements, and let
\(j_0:L^0(\mathfrak C)\to L^0(\mathfrak D)\) be the induced map. Then
\[
 j\Bvalue{\bar f\in E}=\Bvalue{j_0\bar f\in E},\qquad
 j_0(h(\bar f))=h(j_0\bar f)
\]
for finite tuples, Borel sets, and real-valued Borel functions on the
relevant Borel subspaces. The map \(j_0\) is a unital lattice and
\(f\)-algebra homomorphism, and an order-continuous automorphism of
\(L^0\) when \(j\) is a Boolean automorphism.
\end{lemma}
\begin{proof}
The cuts \(\Bvalue{j_0 f>q}=j\Bvalue{f>q}\) define \(j_0 f\) since
\(j\) preserves countable Boolean operations. The two homomorphisms on
\(\mathcal B(\R^n)\) agree on rational boxes, hence everywhere by
Lemma~\ref{lem:joint-borel-values}, and comparing the cuts at \(h^{-1}D\)
proves the identity for functions. For a function defined on a Borel
subspace, its extension off that subspace has no effect, since the tuple
has Boolean value zero there. An automorphism and its inverse induce
inverse order isomorphisms of \(L^0\), which preserve all existing
suprema and infima.
\end{proof}

\subsection{Lattice terms and complete types}

\begin{proof}[Proof of Lemma~\ref{lem:term-evaluation}]
The coordinate projections and the zero function are continuous and
positively homogeneous, and addition, signed scalar multiplication,
maximum, minimum and absolute value preserve these properties. Induction on
the term gives \(T_t\), and Lemma~\ref{lem:joint-borel-values} identifies
its evaluation with the formal lattice term. The Borel function
\((z,q)\mapsto|z|^q\) gives the homogeneity of \(\varphi_t\), and the
evaluated term belongs to the Nakano lattice, so its modular is finite.
\end{proof}

\begin{proof}[Proof of Lemma~\ref{lem:modular-types}]
For a vector \(h\), put \(S_h=\{t>0:\Theta(th)\leq1\}\), a downward closed
set with \(\|h\|=(\sup S_h)^{-1}\). If \(h\ne0\), then \(\Theta(h)>0\) by
strict positivity of the measure, and~\eqref{eq:scaling} shows that \(S_h\)
is nonempty and bounded above, so density of the positive dyadics gives
\(\sup S_h=\sup(S_h\cap\mathbb D)\). If \(h=0\), both suprema are infinite.
This proves~\eqref{eq:dyadic-norm}.

Erasing the ball inclusions from a term of the many-ball language with
dyadic scalars gives a formal lattice term with the same value. The
hypothesis therefore gives equality of the modulars of all positive dyadic
multiples of \(t_1(\bar x,\bar b)-t_2(\bar x,\bar b)\),
and~\eqref{eq:dyadic-norm} gives equality of the norms of these
differences, hence of the metric atomic formulas, after the fixed
rescaling of the ball sorts. Taking \(t_2=0\) gives the norm predicates,
and the modular atomic formulas agree by hypothesis, so all
quantifier-free formulas with dyadic scalars agree.

For a rational number \(\alpha\), choose signed dyadic \(\alpha_j\to\alpha\);
on a ball of radius \(R\),
\[
 \sup_{\|f\|\leq R}\|\alpha_jf-\alpha f\|
 \leq R|\alpha_j-\alpha|\longrightarrow0.
\]
The values of a term and of its dyadic approximants lie in a fixed ball on
the given input sorts, so by this estimate and uniform continuity of the
operations the approximants converge to the term uniformly. The norm,
distance and modular values agree on the two tuples for the approximants,
and hence for the term, and the fixed rescaling of each atom gives equality
of the quantifier-free types. Quantifier elimination in the modular
language \cite[Theorem~3.9.4]{Poi06}, with the translations in
\cite[\S2.1, Lemma~2.10, Theorem~A.9]{Ben09}, gives equality of the
complete types. Each formula uses finitely many parameters from \(A\), so
the argument applies over arbitrary \(A\).
\end{proof}

\subsection{Models over localizable measure algebras}
\label{subsec:algebra-models}

Let \(X=L^{p(\cdot)}(\frakA,\mu)\) with \((\frakA,\mu)\) atomless
and localizable and \(\essran(p)=K\). To prove \(X\models\T\) we verify
\(\Sigma_{\mathrm{Nak},K}\) \cite[Definition~5.13 and
Theorem~11.1]{ExplicitNakanoAxioms}. Proposition~\ref{prop:nakano-representation}
gives a Banach lattice with complete ball sorts. Its proof, disjoint
additivity of \(\Theta_p\) and the power bounds~\eqref{eq:scaling}
give the Orlicz-lattice conditions.

Put \(\rho_f(D)=\Theta_p(f\chi_{\Bvalue{p\in D}})\) for Borel \(D\subseteq K\).
Since \(\Theta_p(e^t f)=\int_K e^{tq}\,d\rho_f(q)\), H\"older's inequality
gives convexity of \(t\mapsto\log\max\{\Theta_p(e^t f),\delta\}\)
for every \(\delta>0\), including when \(f=0\).

For \(f\in B_n\), partition \(K\) into the prescribed number of intervals
\(I_j\) of length at most \(\ell\) \cite[Definition~5.12]{ExplicitNakanoAxioms}
and put \(f_j=|f|\chi_{\Bvalue{p\in I_j}}\).
At each prescribed scale \(\lambda\),
\cite[Lemma~6.1]{ExplicitNakanoAxioms} applied to \(\rho_{f_j}\)
on \(\overline{I_j}\) bounds
\(\log(\Theta_p(\lambda f_j)\Theta_p(\lambda^{-1}f_j)/\Theta_p(f_j)^2)\)
by \(\ell^2(\log\lambda)^2/4\) for \(f_j\ne0\). Since
\(\sum_j\Theta_p(f_j)=\Theta_p(f)\leq M_n\), the sum weighted by
\(\Theta_p(f_j)\) is at most \(\varepsilon\) by the choice of \(\ell\).

For each rational interval \((a,b)\) meeting \(K\), semifiniteness gives
\(c\leq\Bvalue{a<p<b}\) of finite positive measure. Then
\(\chi_c/\|\chi_c\|\) witnesses the power bounds for \([a,b]\) at every scale.

For \(f\ne0\), \(\nu_{|f|}\) is finite and strictly positive on the
atomless algebra \(\frakA|\supp(f)\). For \(0<\tau<1\), split \(|f|\)
at an element \(c\) of \(\nu_{|f|}\)-measure \(\tau\Theta_p(f)\)
\cite[331C]{Fremlin3_2012}. For \(f=0\) use two zeros.
The estimates for restricted suprema \cite[proof of
Lemma~5.2]{ExplicitNakanoAxioms} apply here too. They use only the
lattice operations, the bounds of Sections~\ref{subsec:types}
and~\ref{subsec:modular-convergence}, these decompositions of \(|f|\)
and restriction to \(\Bvalue{|f|\leq|g|}\) and its complement.

\section*{AI declaration}
The author developed the main ideas of this paper over several years while
extending the results of his doctoral thesis. In 2024 he began working with
Nakano lattices over measure algebras, and by 2025 he had obtained most of
the results presented here.

In a subsequent audit of the manuscript, GPT-5.4 identified several small gaps
in the proofs. The author used GPT-5.4 and GPT-5.5 for further mathematical
exploration, assistance with proof details, and manuscript preparation.
ChatGPT Astra assisted with later editing. The author used GPT-6.2 Sol to
help formalize the paper's results in Lean, which checked the resulting
formal proofs. Claude Opus 5.5 (Anthropic) revised the exposition
under the author's direction, bringing the terminology into line with
model theory, Banach lattices and Fremlin's measure theory and replacing
several standard lemmas by citations. The author has reviewed the statements and proofs in the
manuscript and takes full responsibility for its mathematical content.

\bibliographystyle{plainurl}
\bibliography{bibliography}

\begin{thebibliography}{10}

\bibitem{Ben09}
I.~Ben~Yaacov.
\newblock Modular functionals and perturbations of {Nakano} spaces.
\newblock {\em Journal of Logic and Analysis}, 1(1):1--42, 2009.
\newblock URL: \url{https://math.hawaii.edu/home/jla/11-42-1-PB.pdf}, \href
  {https://doi.org/10.4115/jla.2009.1.1} {\path{doi:10.4115/jla.2009.1.1}}.

\bibitem{Stable}
I.~Ben~Yaacov.
\newblock Stability and stable groups in continuous logic.
\newblock {\em Journal of Symbolic Logic}, 75(3):1111--1136, 2010.
\newblock Numbering follows the author version, revision 986 (29 September
  2009), \url{https://math.univ-lyon1.fr/~begnac/articles/StabGrps.pdf}.

\bibitem{Ben12}
I.~Ben~Yaacov.
\newblock On uniform canonical bases in {$L_p$} lattices and other metric
  structures.
\newblock {\em Journal of Logic and Analysis}, 4(12):1--30, 2012.
\newblock \href {https://doi.org/10.4115/jla.2012.4.12}
  {\path{doi:10.4115/jla.2012.4.12}}.

\bibitem{Ben18}
I.~Ben~Yaacov.
\newblock On a {Roelcke}-precompact {Polish} group that cannot act transitively
  on a complete metric space.
\newblock {\em Israel Journal of Mathematics}, 224(1):105--132, 2018.
\newblock Numbering follows the author version, revision 2881 (12 April 2016).
\newblock URL: \url{https://math.univ-lyon1.fr/~begnac/articles/NoTrans.pdf},
  \href {https://doi.org/10.1007/s11856-018-1638-8}
  {\path{doi:10.1007/s11856-018-1638-8}}.

\bibitem{BBH11Author}
I.~Ben~Yaacov, A.~Berenstein, and C.~W. Henson.
\newblock Model-theoretic independence in the {Banach} lattices {$L^p(\mu)$}.
\newblock {\em Israel Journal of Mathematics}, 183:285--320, 2011.
\newblock Numbering follows the author version dated 28 July 2009.
\newblock URL: \url{https://arxiv.org/abs/0907.5273v1}, \href
  {https://doi.org/10.1007/s11856-011-0050-4}
  {\path{doi:10.1007/s11856-011-0050-4}}.

\bibitem{BBHU08Author}
I.~Ben~Yaacov, A.~Berenstein, C.~W. Henson, and A.~Usvyatsov.
\newblock Model theory for metric structures.
\newblock In Z.~Chatzidakis, D.~Macpherson, A.~Pillay, and A.~Wilkie, editors,
  {\em Model theory with applications to algebra and analysis, vol. 2}, volume
  350 of {\em London Mathematical Society Lecture Note Series}, pages 315--427.
  Cambridge University Press, Cambridge, 2008.
\newblock Numbered references follow the authors' online version.
\newblock URL: \url{https://math.univ-lyon1.fr/~begnac/articles/mtfms.pdf},
  \href {https://doi.org/10.1017/CBO9780511735219.011}
  {\path{doi:10.1017/CBO9780511735219.011}}.

\bibitem{BU10Author}
I.~Ben~Yaacov and A.~Usvyatsov.
\newblock Continuous first order logic and local stability.
\newblock {\em Transactions of the American Mathematical Society},
  362(10):5213--5259, 2010.
\newblock Numbering follows the author version, revision 599 (2 June 2008),
  \url{https://math.univ-lyon1.fr/~begnac/articles/cfo.pdf}.
\newblock \href {https://doi.org/10.1090/S0002-9947-10-04837-3}
  {\path{doi:10.1090/S0002-9947-10-04837-3}}.

\bibitem{CramerWold1936}
H.~Cram{\'e}r and H.~Wold.
\newblock Some theorems on distribution functions.
\newblock {\em Journal of the London Mathematical Society}, 11(4):290--294,
  1936.
\newblock \href {https://doi.org/10.1112/jlms/s1-11.4.290}
  {\path{doi:10.1112/jlms/s1-11.4.290}}.

\bibitem{Fremlin2}
D.~H. Fremlin.
\newblock {\em Measure theory, volume 2: broad foundations}.
\newblock Torres Fremlin, 2010.
\newblock URL:
  \url{https://www1.essex.ac.uk/maths/people/fremlin/mt2.2016/index.htm}.

\bibitem{Fremlin3_2012}
D.~H. Fremlin.
\newblock {\em Measure theory, volume 3: measure algebras}.
\newblock Torres Fremlin, second edition, 2012.

\bibitem{Fremlin4_2013}
D.~H. Fremlin.
\newblock {\em Measure theory, volume 4: topological measure spaces}.
\newblock Torres Fremlin, Colchester, 2013.
\newblock URL:
  \url{https://www1.essex.ac.uk/maths/people/fremlin/mt4.2013/index.htm}.

\bibitem{ExplicitNakanoAxioms}
P.~Poitevin.
\newblock Explicit axioms for atomless {Nakano} lattices.
\newblock Submitted to the Journal of Logic and Analysis. Lean formalization:
  \url{https://github.com/poitevin/atomless-nakano-lean}.

\bibitem{Poi06}
P.~Poitevin.
\newblock {\em Model theory of {Nakano} spaces}.
\newblock PhD thesis, University of Illinois at Urbana-Champaign, 2006.

\bibitem{PoiKernelsLean2026}
P.~Poitevin.
\newblock {Lean} companion to {Independence and canonical bases in atomless
  Nakano lattices}.
\newblock {GitHub} release v0.1.1,
  \url{https://github.com/poitevin/conditional-kernels-lean/releases/tag/v0.1.1},
  2026.

\bibitem{Pom00}
M.~Pomper.
\newblock {\em Types over {Banach} spaces}.
\newblock PhD thesis, University of Illinois at Urbana-Champaign, 2000.

\end{thebibliography}
\end{document}